\documentclass[english, a4paper, 10pt,reqno]{amsart}
\usepackage{amsmath}
\usepackage{amsfonts}
\usepackage{graphicx}
\usepackage{datetime}
\usepackage{accents}
\usepackage{mathtools}
\usepackage{mathrsfs}
\usepackage{url}
\usepackage{geometry}
\usepackage{graphicx}
\usepackage{xpatch}
\usepackage{amsthm}
\usepackage{microtype}
\usepackage{amssymb}
\usepackage[english]{babel}
\usepackage[utf8]{inputenc}
\usepackage[T1]{fontenc}
\usepackage{lmodern}
\usepackage{csquotes}
\usepackage{enumitem}
\setlist[enumerate,1]{label=(\alph*)}
\usepackage{esint}
\usepackage{bbm}
\usepackage{verbatim}
\usepackage[backend=biber,style=numeric,isbn=false,url=false,maxbibnames=5,maxalphanames=5,bibencoding=utf8]{biblatex}
\usepackage{tikz}
\usepackage{pgfplots}
\usepackage{subcaption}
\usepackage{caption}
\usepackage{float}
\usepackage[colorlinks=true, linktocpage=true, linkcolor=red!70!black, citecolor=green!50!black, urlcolor=blue!50!black]{hyperref}

\numberwithin{equation}{section}

\usepgfplotslibrary{colormaps}
\pgfplotsset{compat=1.18}
\usetikzlibrary{decorations.pathreplacing}

\DeclareSourcemap{
    \maps[datatype=bibtex]{
        \map[overwrite]{
            \step[fieldsource=fjournal, fieldtarget=journaltitle]
        }
    }
}
\AtEveryBibitem{
    \clearfield{note}
    \clearfield{issn}
    \clearfield{language}
    \clearlist{language}
}

\theoremstyle{plain} 
\newtheorem{thm}{Theorem}[section]

\theoremstyle{definition} 
\newtheorem{defi}[thm]{Definition} 

\theoremstyle{plain} 
\newtheorem{lemma}[thm]{Lemma} 

\theoremstyle{plain}
\newtheorem{prop}[thm]{Proposition} 

\theoremstyle{remark} 
\newtheorem{rem}[thm]{Remark}

\theoremstyle{plain}
\newtheorem{cor}[thm]{Corollary} 

\theoremstyle{definition} 
\newtheorem{ex}[thm]{Example}

\theoremstyle{remark}

\newcommand{\R}{\mathbb{R}}
\newcommand{\N}{\mathbb{N}}

\renewcommand{\L}{\mathcal{L}}

\newcommand{\loc}{\mathrm{loc}}
\newcommand{\ball}{{\ball_R(x_0)}}

\newcommand{\indicator}{\mathbbm{1}}

\renewcommand{\d}{\mathrm{d}}
\newcommand{\dx}{\,\d x}
\newcommand{\dy}{\,\d y}
\newcommand{\dz}{\d z}

\newcommand{\dt}{\d t}

\newcommand{\C}{\mathbf{C}}
\newcommand{\set}[2]{\{#1\:\vert\: #2\}}
\newcommand{\bigset}[2]{\left\{#1\:\middle\vert\: #2\right\}}
\newcommand{\Rd}{\R^d}
\newcommand{\intd}{\int_{\Rd}}
\newcommand{\pv}{\text{p.v.}}
\newcommand{\sobo}{\mathrm{W}}
\newcommand{\V}{\mathrm{V}}
\newcommand{\BV}{\mathrm{BV}}
\newcommand{\lebe}{\mathrm{L}}
\renewcommand{\ball}{\mathrm{B}}
\newcommand{\hold}{\mathrm{C}}
\newcommand{\dif}{\mathrm{d}}

\renewcommand{\and}{\quad\text{and}\quad}

\DeclareMathOperator{\supp}{supp}
\DeclareMathOperator{\diam}{diam}
\DeclareMathOperator{\dist}{dist}

\begin{document}

\title[Regularity for nonlocal linear growth problems]{Regularity for nonlocal functionals \\ with linear growth}

\author[L. Diening]{Lars Diening}
\address{Faculty of Mathematics\\University of  Bielefeld\\Universitätsstraße 25\\33615 Bielefeld\\Germany}
\email{lars.diening@uni-bielefeld.de}

\author[F. Gmeineder]{Franz Gmeineder}
\address{Department of Mathematics\\Technical University of Darmstadt\\ Schlossgartenstrasse 7\\64289 Darmstadt\\Germany}
\email{gmeineder@mathematik.tu-darmstadt.de}

\author[M. Kassmann]{Moritz Kassmann}
\address{Faculty of Mathematics\\University of  Bielefeld\\Universitätsstraße 25\\33615 Bielefeld\\Germany}
\email{moritz.kassmann@uni-bielefeld.de}

\author[L. Schleef]{Luke Schleef}
\address{Faculty of Mathematics\\University of  Bielefeld\\Universitätsstraße 25\\33615 Bielefeld\\Germany}
\email{luke.schleef@uni-bielefeld.de}

\begin{abstract}
For nonlocal functionals of linear growth, we establish the first regularity theory governed by the degenerate elliptic behavior of their integrands. Starting from local boundedness without tail terms, we show that $\mu$-ellipticity with $1<\mu<2$ implies H\"{o}lder continuity with every exponent below $\min\{2s,1\}$, without assumptions on the exterior data. Under suitable regularity assumptions on the kernels, bounded exterior data are shown to yield $\mathrm{C}^{1,\alpha}$-regularity for every $\alpha<\min\{2s,1\}$, and interior smoothness in the presence of smooth integrands and kernels. The key mechanism of our approach is purely nonlocal and has no local counterpart. In particular, it exploits that local boundedness in itself controls the underlying degeneracy at a precisely quantified cost of differentiability. This identifies $\mu<2$ as a natural threshold for the nonlocal theory. Although we do not pursue estimates uniform in $0<s<1$, we finally establish that this threshold arises independently in Bourgain--Brezis--Mironescu asymptotics through an optimal improvement of degenerate ellipticity from $\mu$ to $\min\{2,\mu\}$.  
\end{abstract}

\date{\today}

\maketitle
\setcounter{tocdepth}{1}
\tableofcontents 

\section{Introduction}
\subsection{Aims and scope}
One of the central problems in the calculus of variations, which has shaped much of the field's development, is the study of energy functionals with polynomial growth. By this we understand that the underlying integrands satisfy, for some $1\leq p<\infty$, 
\begin{align}\label{eq:pgrowth}
c_{1}|z|^{p}-c_{2}\leq F(z) \leq c_{3}(1+|z|^{p})
\end{align}
for all admissible $z$'s, where $c_{1},c_{2},c_{3}>0$ are constants; see, e.g., \cite{Giu03,Mingione2006,Rin26}. For $1<p<\infty$, problems of this sort are typically posed on $\lebe^{p}$-based Sobolev spaces, while  the borderline case $p=1$ has a special standing and is referred to as \emph{linear growth}. This is due to the non-reflexivity of the underlying function spaces and, for instance, motivates the study of functions of bounded variation. Despite being conceptually slightly different from the Sobolev case, the requisite relaxations allow for a by now well-understood existence theory including, e.g., the (non-parametric) minimal surface problem as a special case \cite{AmbrosioFuscoPallara2000,Giusti1984}. This is accompanied by a wealth of regularity results which, at least in the case of gradient-based energies, allow the exclusion of singular parts such as jumps, or even lead to (gradient) Hölder regularity across different settings; see, e.g.,  \cite{BeckSchmidt2013,BS15,Bildhauer2003,Giusti1984}.

Linear growth functionals are closely connected with geometric problems (see, e.g., \cite{Giusti1984}), and so are their nonlocal counterparts. Initiated in  \cite{Caffarelli2009,CaffarelliRoquejoffreSavin2010}, an important example is the localized fractional perimeter functional 
\begin{align}\label{eq:fractionalperimeter}
P_{s}(E;\Omega)\coloneqq  \frac{1}{2}\iint_{(\Omega^{c}\times\Omega^{c})^{c}}\frac{|\mathbbm{1}_{E}(x)-\mathbbm{1}_{E}(y)|}{|x-y|^{s}}\frac{\dif x\,\dif y}{|x-y|^{d}},
\end{align}
where $0<s<1$, $E\subseteq\Rd$ is measurable and $\Omega\subset\R^{d}$ is open and bounded. Minimization problems involving \eqref{eq:fractionalperimeter}, in turn, give rise to the study of nonlocal minimal surfaces \cite{BucurDipierroLombardiniValdinoci2025,CaffarelliRoquejoffreSavin2010,CV11,CozziLombardini2021,CF17}. Embedding this theme into a larger class of problems, one is therefore canonically led to functionals   
\begin{align}\label{eq:nonlocalmainfunctional}
    \Phi(u)\coloneqq \iint_{(\Omega^c\times\Omega^c)^c}\varphi\left(\frac{|u(x)-u(y)|}{|x-y|^s}\right)\frac{k(x,y)}{|x-y|^d}\dx\dy, 
\end{align}
where $\varphi\colon[0,\infty)\to[0,\infty)$ is a convex energy density with linear growth. Thus, in view of \eqref{eq:pgrowth}, $F=\varphi(|\cdot|)$ with $p=1$. While, in recent years, the associated minimization problems have faced a vast number of contributions in the \emph{superlinear} growth regime (see, e.g., \cite{BoegeleinDuzaarLiaoMolicaBisciServadei2025,BDLMS25b,CKW22,CKW23,BKO23,DeFilippisMingioneNowak2026a,DeFilippisMingioneNowak2026b,DeFilippisMingioneNowak2026c,DKP14,DKP16,DFM24,DKLN25b,GarainLindgren2026,Kas09,KMS15a,KuusiNowakSire2022,Now21,Now23,Sch26} for an incomplete list), the linear growth case has been largely confined to the study of fractional $1$-Laplacian problems \cite{Buc25,BucurDipierroLombardiniValdinoci2020,BucurDipierroLombardiniValdinoci2025,LZ24,MRT16,NO23,LLN26}; see also \cite{CozziLombardini2021}, where a related but slightly different functional is considered.

In particular, a comprehensive regularity theory for linear growth functionals \eqref{eq:nonlocalmainfunctional} that relates the ellipticity of the energy density $\varphi$ to the regularity of minimizers still seems unavailable.
In this paper, we lay the foundations for such a theory. Before stating our main results in Section \ref{sec:mainresults} below, we thus pause our general exposition and  proceed to give our detailed setup first.
 
\subsection{Setting and assumptions} \label{sec:setting} Throughout, let $\Omega\subset\Rd$ be open and bounded, and let $0<2s<d$. We consider the nonlocal functional \eqref{eq:nonlocalmainfunctional} subject to the following assumptions: 
\begin{enumerate}[label=\textup{(A\arabic*)}]
    \item \label{ass:ellipticity} The coefficient $k\colon\Rd\times\Rd\to\R$ is measurable, symmetric, and uniformly bounded, i.e., there exist $0<\lambda\leq\Lambda<\infty$ such that, for almost all $x,y\in\Rd$,
    \begin{align*}
        k(x,y)=k(y,x) \and \lambda\leq k(x,y)\leq\Lambda.
    \end{align*}
    \item \label{ass:translationinvariance} The coefficient $k$ is translation invariant, which means that, with a slight abuse of notation, $k\colon\Rd\to\R$ is measurable and satisfies
    \begin{align*}
        k(x,y)=k(x-y)
    \end{align*}
    for almost all $x,y\in\Rd$.
    \item \label{ass:convexity} The integrand $\varphi\colon[0,\infty)\to[0,\infty)$ is a convex, increasing and differentiable function with $\varphi(0)=0$, $\varphi(1)=1$, and
    \begin{align*}
        1\leq\frac{t\varphi^\prime(t)}{\varphi(t)}\leq q\qquad\text{for all $t>0$ and some $q\in[1,\infty)$.}
    \end{align*}
    \item \label{ass:growth} The integrand has linear growth at infinity, that is,
    \begin{align}\label{eqIntro:LinearGrowthInfinity}
        \varphi^\prime(\infty)\coloneqq\lim_{t\to\infty}\frac{\varphi(t)}{t}<\infty.
    \end{align}
    \item \label{ass:growthatzero} The integrand has superlinear growth at zero, i.e., 
    \begin{align*}
        \lim_{t\searrow 0}\frac{\varphi(t)}{t}=0.
    \end{align*}
    \item \label{ass:muellipticity} The integrand satisfies $\varphi\in\hold^2([0,\infty))$ and,  moreover, there exist $1<\mu<2$ and a constant $\lambda>0$ such that
    \begin{align*}
        \varphi^{\prime\prime}(t)\geq\frac{\lambda}{(1+t^2)^\frac{\mu}{2}}\quad\text{for all}\ t\geq 0.
    \end{align*}
\end{enumerate}
Given some measurable exterior data $u_0\colon\Rd\setminus\Omega\to\R$, we study solutions of the problem
\begin{align}\label{eq:minprob}
   \text{to minimize}\;\;\;\Phi(u) \enspace\text{subject to}\;\;
        u=u_0 \enspace\text{in}\ \Rd\setminus\Omega. 
\end{align}
As is customary in this context, we interpret the underlying competitor class in \eqref{eq:minprob} in the sense of \emph{solid boundary values}. That is, we require $u\in\V^{s,\varphi}(\Omega)$, where $\V^{s,\varphi}(\Omega)$ is the energy space of all $\lebe^1(\Omega)$-functions such that, when $u$ is extended by $u=u_0$ to $\Rd\setminus\Omega$, we have $\Phi(u)<\infty$; see Section \ref{sec:functionspacesmain}. In particular, as addressed in Remark \ref{rem:existence}, solutions of \eqref{eq:minprob} exist under natural assumptions on $\partial\Omega$. We emphasize that \ref{ass:convexity}--\ref{ass:growthatzero} typically require $q>1$, for otherwise the only functions satisfying \ref{ass:convexity} are of the form $\varphi(t)=ct$, in turn contradicting \ref{ass:growthatzero}; see also Lemma \ref{lemmuellipticity:UpperIndexBound}. Lastly, it is important to note that \ref{ass:ellipticity}--\ref{ass:growthatzero} necessitate the Orlicz-type $\mathrm{V}^{s,\varphi}$-function space framework from \cite{ACPS21a,ACPS21b} indeed, and the perhaps more familiar spaces $\mathrm{W}^{s,1}$ do \emph{not} suffice here. This is fundamentally different from the local counterpart, and we refer the reader to  Sections \ref{sec:local} and \ref{sec:functionspacesmain} for more detail.

With origins in the study of Bernstein's genre \cite{Bernstein1912}, condition \ref{ass:muellipticity} is commonly referred to as $\mu$-\emph{ellipticity} (from below) and goes back to \cite{BildhauerFuchsMingione01,FuchsMingione2000} in the study of almost-linear growth problems. In the realm of linear growth problems, this condition is due to \cite{Bildhauer02,BildhauerFuchs02,Bildhauer2003}. We remark that the classical $\mu$-ellipticity usually comes with a slightly different upper growth bound, see \eqref{eq:muellipticitymain}. However, by our strategy displayed in Section \ref{sec:mainresults} below, such upper growth bounds on $\varphi^{\prime\prime}$ are not required for regularity in the nonlocal context. Lastly, while \ref{ass:muellipticity} with $\mu>2$ is a priori reasonable too, the restriction $\mu<2$ turns out to be natural; see Sections \ref{sec:mainresults} and \ref{sec:local} for more detail.

The requirement $\mu>1$, in turn, is natural since there are no $1$-elliptic integrands with \ref{ass:growth}. Indeed, while $\mu=1$ leads to integrands of nearly linear growth (that is, at least of rate $t\mapsto t\log(1+t)$) from below as studied recently, e.g., in \cite{DeFilippisMingione2023DoublePhase,DeFilippisPiccinini2024,DeFilippisDeFilippisPiccinini2026,DeFilippisDeFilippisHasto2026}, our conditions \ref{ass:growth} and \ref{ass:muellipticity} come  closest to the conditions considered in \cite{BeckGmeinederSchaeffner2026,Bildhauer2003,BousquetLledos2026,GmeinederKristensen2024}. 

As the reader might notice, the bounds  from \ref{ass:convexity} and \ref{ass:muellipticity} do \emph{not} imply that $\varphi$ and $\varphi^{\prime\prime}$ feature the same growth behavior from above and below. Due to the linear growth embodied by \ref{ass:growth}, the problems to be studied here can thus be viewed as a borderline case of \emph{non-uniformly elliptic problems} in the terminology of  \cite{DeFilippisMingione2025} or \emph{of $(p,q)$-type} in that of  \cite{MARCELLINI89,Marcellini91,Mar93}; see also \cite{CarozzaKristensenPasarelli,DEFKOCKRI24,EspositoLeonettiMingione99,ESPLEOMIN04,GmeinederKristensen2024,Mingione2006}. As discussed in \cite{DEFILIPPIS23} for general $\mu\geq 0$, \ref{ass:muellipticity} plays a  pivotal role in the regularity theory of degenerate elliptic problems, and the case of $\mu>1$ considered here even comes with a worse degeneration of the lower bound of $\varphi^{\prime\prime}$. In the linear growth context, where $\mu>1$ throughout, the interplay between $\mu$ and regularity has been one of the key subjects in the field with various recent advances in the local case; see, e.g.,  \cite{BeckBulicekGmeineder2020,BeckEitlerGmeineder2026,BeckSchmidt2013,BS15,Bildhauer02,Bildhauer2003,FPS26,Gmeineder2020,GmeinederKristensenBD2019,GmeinederKristensen2019,Gme26}. Deferring their connection to nonlocal problems such as \eqref{eq:minprob} with $\Phi$ as in \eqref{eq:nonlocalmainfunctional} to Section \ref{sec:local} below, we now turn to the description of our main results.

\subsection{Main results}\label{sec:mainresults}
In the following, we formulate our  results for minimizers, although we establish the corresponding theorems in the main part for the slightly more general local weak solutions; see Definitions \ref{defPre:Sol}, \ref{def:minimizers} and Proposition  \ref{propPre:EulerLagrange} for these notions. 

First, we obtain local boundedness of minimizers for any $\varphi$ satisfying \ref{ass:convexity} and \ref{ass:growth} as follows:
\begin{thm}[Local boundedness]\label{thmIntro:LocBd}
    Under the assumptions \ref{ass:ellipticity}, \ref{ass:convexity}, and \ref{ass:growth}, let $u\in\V^{s,\varphi}(\Omega)$ be a minimizer of $\Phi$ in $\Omega$. Then $u\in\lebe_\loc^\infty(\Omega)$ and furthermore, for any ball $\ball_{2R}(x_0)\subseteq\Omega$, we have 
    \begin{align*}
        \|u\|_{\lebe^\infty(\ball_R(x_0))}\leq CR^s\left(1+R^{-s}\fint_{\ball_{2R}(x_0)}|u(x)|\dx\right)
    \end{align*}
    for some constant $C>0$ that depends only on $d$, $s$, $q$, $\lambda$, $\Lambda$, and $\varphi^\prime(\infty)$.
\end{thm}
With (gradient) Hölder regularity being our final objective, Theorem \ref{thmIntro:LocBd} represents one of the key ingredients for Theorems  \ref{thmIntro:Hoelder}--\ref{thmIntro:Smoothness} below and forms the nonlocal counterpart of \cite[Theorem 1.11]{BeckSchmidt2013} and \cite[Theorem 1.2]{BFMZ18}. Local boundedness assertions for fractional linear growth problems in themselves are not new (see, e.g., \cite[Proposition 3.3]{CozziLombardini2021} and \cite[Theorem 1.1]{LLN26}), but are confined to $\sobo^{s,1}$-seminorms or functionals defined on first-order difference quotients. In particular, previously available results do not apply to our situation.

Although we primarily view Theorem \ref{thmIntro:LocBd} as an auxiliary tool, its proof requires some care compared with the homogeneous case $\varphi(t)=t$. First, since $\varphi$ is not homogeneous, the De Giorgi iteration has to be carried out on the level of modulars. More precisely, Young's inequality can only be applied where the convex conjugates are finite, 
and since we allow $\varphi^\prime(0)\neq 0$, the non-differentiability of $\varphi\circ|\cdot|$ at zero necessitates the use of a \emph{generalized sign function} as for the $1$-Laplacian, see also \cite{Buc25,BDLMV23}. Second, the nonlocality causes the appearance of a nonlocal tail term that is absent in local scenarios. However, in the linear growth case, the boundedness of $\varphi^\prime$ allows us to control all tail contributions by a uniform constant so that, different from the superlinear growth situation \cite{BDNS25}, the resulting estimate is free from tail terms. 

\medskip

We now turn to Hölder regularity. Such results necessarily require stronger ellipticity assumptions than Theorem \ref{thmIntro:LocBd}, where the linear growth of $\varphi$ still forces us to work in the potentially highly  degenerate elliptic regime governed by \ref{ass:muellipticity}. Previous contributions address mere continuity \cite{BucurDipierroLombardiniValdinoci2025} or Hölder regularity in a two-dimensional Rudin--Osher--Fatemi model with right-hand sides \cite{NO23}, and both rely on global information such as bounds on the (exterior) data. Our second main result is the \emph{first instance which systematically links the degenerate ellipticity of $\varphi$ to the Hölder continuity of minimizers} in the linear growth context:
\begin{thm}[Hölder regularity]\label{thmIntro:Hoelder}
    Under the assumptions \ref{ass:ellipticity}, \ref{ass:translationinvariance}, \ref{ass:convexity}, \ref{ass:growth}, \ref{ass:growthatzero}, and \ref{ass:muellipticity}, let $u\in\V^{s,\varphi}(\Omega)$ be a minimizer of $\Phi$ in $\Omega$. Then, for any $0<\alpha<\min\{2s,1\}$, we have $u\in\hold_\loc^{0,\alpha}(\Omega)$. Moreover, for any ball $\ball_{2R}(x_0)\subseteq\Omega$, we have \begin{align}\label{eqIntro:HoelderResult}
        [u]_{\hold^{0,\alpha}(\ball_R(x_0))}\leq CR^{s-\alpha}\left(1+R^{-s}\fint_{\ball_{2R}(x_0)}|u(x)|\dx\right)^\theta
    \end{align}
    for some $C>0$, depending only on $d$, $s$, $\lambda$, $\Lambda$, $\mu$, $\alpha$, $\varphi^\prime(\infty)$, and $\max_{[0,1]}\varphi^{\prime\prime}$, and some $\theta>1$ that depends on $\mu$.
\end{thm}
In particular, the estimate \eqref{eqIntro:HoelderResult} only involves the mean of $|u|$ over $\ball_{2R}(x_{0})$ and neither exterior data nor tail terms. 

We briefly comment on the proof. First, as in \cite{BL17,BLS18}, we differentiate the Euler--Lagrange equation by use of discrete difference quotients. The latter satisfy an equation that is linear up to weights involving the solution itself and $\varphi^{\prime\prime}$ as in \ref{ass:muellipticity}. Now, crucially different from the local case \cite{BeckEitlerGmeineder2026,BeckSchmidt2013,Bildhauer02}, we may then combine \ref{ass:muellipticity} with Theorem \ref{thmIntro:LocBd}. This puts us in a position where we may control the degenerate weights by trading off a slight portion of the regularity gain to be expected in the \emph{uniformly} elliptic case. The underlying strategy is \emph{purely nonlocal} in the sense that an analogous approach cannot be pursued in the local situation. Roughly, the denominator in the critical quantity from Proposition \ref{propHigherHoelder:DiffCaccioppoli}  is of the form 
\begin{align}\label{eq:davidbowie}
\varphi^{\prime\prime}\Big(\frac{|u(x)-u(y)|}{|x-y|^{s}} \Big) \gtrsim \Big(1+\frac{|u(x)-u(y)|^{2}}{|x-y|^{2s}}\Big)^{-\frac{\mu}{2}} \eqqcolon (1+|D_{s}u(x,y)|^{2})^{-\frac{\mu}{2}}. 
\end{align}
While large values of $|D_{s}u(x,y)|$ deteriorate the lower bound from \eqref{eq:davidbowie} because of $\mu>1$, the $\mathrm{L}_{\mathrm{loc}}^{\infty}$-estimate from Theorem \ref{thmIntro:LocBd} allows us to employ the elementary estimate 
\begin{align}\label{eq:strikeback}
|D_{s}u(x,y)|\lesssim \|u\|_{\mathrm{L}^{\infty}}|x-y|^{-s}\;\;\;\text{and so}\;\;\;\varphi^{\prime\prime}\Big(\frac{|u(x)-u(y)|}{|x-y|^{s}} \Big)\gtrsim  |x-y|^{\mu s}
\end{align}
provided $|x-y|<1$. In other words, the degeneration of $\varphi^{\prime\prime}$ is traded against a power of $|x-y|$, thereby lowering the order of the seminorm controlled by the Caccioppoli inequality. In consequence, the linearized operator has order at least $(2-\mu)s$ instead of $2s$. For this to entail an overall gain, we have to require $\mu<2$, in turn yielding the regime $1<\mu<2$ as displayed in Theorem \ref{thmIntro:Hoelder}. 

The precise argument is given in the Caccioppoli-type inequality for difference quotients from Proposition \ref{propHigherHoelder:DiffCaccioppoli}. In particular, it provides simultaneous gains in integrability and differentiability depending on $\mu$ in \ref{ass:muellipticity}. Inspired by \cite{BLS18,GarainLindgren2024}, we perform a finite iteration argument in order to obtain Hölder regularity by embedding theorems for Besov spaces for some exponent depending on $\mu$ and $s$. We subsequently repeat the exact same procedure, but now with the improved regularity instead of local boundedness, thereby allowing us to enlarge the Hölder exponent of the solution. Theorem \ref{thmIntro:Hoelder} then follows by repeating this procedure finitely many times. We note that it is the first inequality from \eqref{eq:strikeback} that has no local analog when $|D_{s}u(x,y)|$ is interpreted as $Du(x)$, and so this strategy is confined to the nonlocal scenario as considered here. 

\medskip

 Once the minimizer is shown to be $\hold^{0,s}$-regular, the $\mu$-ellipticity turns the linearized equation into a uniformly elliptic one. The underlying linearization strategy is reminiscent of \cite{CaffarelliChanVasseur2011} in the parabolic setting and of the recent work \cite{DeFilippisMingioneNowak2026b} on partial regularity for nonlocal systems. This allows us to apply regularity theory for nonlocal, linear, and uniformly elliptic equations to our setting, namely the De Giorgi--Nash--Moser theory due to \cite{DKP14,DKP16,Kas09,Coz17} and the higher Hölder regularity result from \cite{Now21}. With the latter being responsible for the particular exponent $\min\{2s,1\}-\varepsilon$, we then have the following result:
\begin{thm}[Gradient regularity]\label{thmIntro:Gradient}
    Under the assumptions \ref{ass:ellipticity}, \ref{ass:translationinvariance}, \ref{ass:convexity}, \ref{ass:growth}, \ref{ass:growthatzero}, and \ref{ass:muellipticity}, assume also that $k\in\hold^{0,1}(\Rd)$. Let $u\in\V^{s,\varphi}(\Omega)$ be a minimizer of $\Phi$ in $\Omega$ with exterior data $u_0\in\lebe^\infty(\Rd\setminus\Omega)$. Then, for any $0<\varepsilon<\min\{2s,1\}$, $u$ belongs to $\hold_\loc^{1,\min\{2s,1\}-\varepsilon}(\Omega)$.
\end{thm}
For technical reasons and as a purely nonlocal feature, one needs additional a priori boundedness assumptions on the minimizer in the exterior. Subject to $u_{0}\in\lebe^{\infty}(\R^{d}\setminus\Omega)$ as asserted in Theorem \ref{thmIntro:Gradient}, this can be achieved by a maximum principle, see Lemma \ref{lemPre:MaximumPrinciple}. 

Finally, using a bootstrap argument, we are in a position to deduce that minimizers are smooth under smooth configurations. More precisely, our last main result reads as follows: 

\begin{thm}[Smoothness]\label{thmIntro:Smoothness}
    Under the assumptions \ref{ass:ellipticity}, \ref{ass:translationinvariance}, \ref{ass:convexity}, \ref{ass:growth}, \ref{ass:growthatzero}, and \ref{ass:muellipticity}, assume that the even extension of $\varphi$ to $\R$ is smooth and that $k\in\hold_b^\infty(\Rd)$. Then any minimizer $u\in\V^{s,\varphi}(\Omega)$ of $\Phi$ in $\Omega$ with exterior data $u_0\in\lebe^\infty(\Rd\setminus\Omega)$ is smooth in $\Omega$.
\end{thm}
The previous theorem completes the picture from local boundedness to smoothness, and we conclude by comparing our results and methods with those from the local case. 
\subsection{Comparison with the local case}\label{sec:local}
In the local situation and due to the lack of weak compactness, the functional defined by $\varphi$ needs to be relaxed from $\sobo^{1,1}(\Omega)$ to the space $\mathrm{BV}(\Omega)$ of functions of bounded variation, see \cite{AmbrosioFuscoPallara2000}. For this comparison, we moreover assume $\partial\Omega$ to be Lipschitz and $u_{0}\in\sobo^{1,1}(\Omega)$. We recall that a function $u\in\mathrm{L}^{1}(\Omega)$ belongs to $\mathrm{BV}(\Omega)$ if its distributional gradient is a finite $\R^{d}$-valued Radon measure. Letting $\mathrm{D}u=\nabla u\mathscr{L}^{d} + \mathrm{D}^{s}u$ be the Lebesgue--Radon--Nikod\'{y}m decomposition of its gradient, the corresponding \emph{relaxation} is given by  

\begin{align}\label{eqIntro:LocalFunctional}
\overline{\Phi}_{u_{0}}^{*}[u] = \int_{\Omega}\varphi(|\nabla u|)\,\dif x  + \varphi^\prime(\infty)\Big(|\mathrm{D}^{s}u|(\Omega)+\int_{\partial\Omega}|\mathrm{tr}_{\partial\Omega}(u)-\mathrm{tr}_{\partial\Omega}(u_{0})| \,\dif\mathscr{H}^{d-1}\Big), 
\end{align}
where $\mathrm{tr}_{\partial\Omega}\colon\mathrm{BV}(\Omega)\to\mathrm{L}^{1}(\partial\Omega)$ denotes the trace operator as usual; see, e.g., \cite{Bildhauer2003,Giusti1984,Rin26} for more detail. Minimizers of \eqref{eqIntro:LocalFunctional} always exist, and shall be referred to as \emph{relaxed minimizers}. In comparison with the local analog  \eqref{eqIntro:LocalFunctional}, the nonlocal problem \eqref{eq:minprob} does \emph{not} necessitate relaxations. The reason is that, in conjunction with boundary values and suitable regularity assumptions on $\partial\Omega$, minimizing sequences are precompact in $\lebe^{1}(\Omega)$. Hence, in the nonlocal case, the requisite lower semicontinuity is a direct consequence of Fatou's lemma; see \cite{AntilDiazJingSchikorra2024} and Remark \ref{rem:existence}.

For functionals \eqref{eqIntro:LocalFunctional} and in view of  Section \ref{sec:setting}, improved $\sobo_{\mathrm{loc}}^{1,p}$- or Hölder regularity results are known to require some dimensional conditions on $\mu$, see \cite{BeckGmeinederSchaeffner2026,BS15,Bildhauer02,Bildhauer2003}. For locally bounded relaxed minimizers or subject to radial symmetry of the integrands as imposed here, such conditions usually turn out to be dimension-independent. For instance, \cite[Theorem 2.7]{Bildhauer02} establishes $\hold^{1,\alpha}$-estimates in the radially symmetric case if $\mu<3$. The ellipticity $\mu=3$, as satisfied, e.g., by the area-type integrand $\varphi(t)=\sqrt{1+t^{2}}-1$, forms a natural threshold in this situation, see \cite{Bildhauer2003,FGN26,GMS79a,GMS79b,Gme26}.

As the reader might notice, this bound differs substantially from the threshold $\mu=2$ exhibited from Theorem \ref{thmIntro:Hoelder} onwards. Although we do not pursue Bourgain--Brezis--Mironescu asymptotics $s\nearrow 1$ \`{a} la \cite{AlbericoCianchiPickSlavikova2020,BBM01,Dav02} due to the non-uniformity of the estimates underlying Theorems \ref{thmIntro:Hoelder}--\ref{thmIntro:Smoothness}, it is yet natural to ask how the nonlocal threshold $\mu=2$ relates to $\mu=3$ governing local problems:
\begin{rem}[Naturality of the threshold $\mu<2$ and BBM asymptotics]\label{rem:BBMasymp}
{Regardless} of $1<\mu<\infty$, Proposition \ref{prop:BBMmuelliptic} establishes that the BBM-limit of $(1-s)\Phi=(1-s)\Phi_{s}$ with $k\equiv 1$ as $s\nearrow 1$ is $\min\{2,\mu\}$-elliptic, and this is optimal. This restoring of ellipticity might seem surprising at first glance, and implies that the limits of our functionals \eqref{eq:nonlocalmainfunctional} are never more degenerate than $2$-elliptic. In particular, the local threshold $\mu=3$ \emph{cannot} be detected from the nonlocal side, and this is also reflected by the purely nonlocal arguments  displayed in \eqref{eq:davidbowie}, \eqref{eq:strikeback}. Hence, even if our estimates were uniform in $s<1$, the thresholds $\mu=2$ and $\mu=3$ would stem from genuinely different effects. In conclusion, for integrands that fail to be $2$-elliptic, local regularity results cannot be recovered via BBM limits of nonlocal functionals. From this perspective, the regime $\mu<2$ is natural: It is the range where the  ellipticity coincides in nonlocal and local scenarios, and is an intrinsic quantity in both settings.
\end{rem}

\subsection{Organization of the paper}
This work is organized as follows. In Section \ref{sec:Pre}, we fix notation and collect  preliminary results on Young functions and Orlicz spaces. Moreover, we introduce the notion of weak solutions to the Euler--Lagrange equation associated with \eqref{eq:nonlocalmainfunctional}. In Section \ref{sec:LocBd}, we establish Theorem \ref{thmIntro:LocBd}. Subject to $\mu$-ellipticity, Section \ref{sec:Hoelder} is devoted to the proof of Theorem \ref{thmIntro:Hoelder}, from where Theorems  \ref{thmIntro:Gradient} and \ref{thmIntro:Smoothness} shall be deduced in Section \ref{sec:Gradient}. Finally, we conclude the paper in Section \ref{sec:muellipticity} with a discussion of $\mu$-ellipticity in the local limit as mentioned in Remark \ref{rem:BBMasymp}.

\section{Preliminaries}\label{sec:Pre}

First, we fix notation and define central objects  in the theory of nonlocal operators and Young functions. Let us stress that in the proofs we use constants $c$ and $C$, which may change from line to line, but only depend on the data as stated in the corresponding statement. More precisely, we use parentheses to express dependencies, i.e., $C=C(\lambda)$ is a constant that only depends on the parameter $\lambda$ and nothing else. Specific constants will be denoted $\overline{c}$, $C_1$, and $C_2$, for instance.

Throughout this article, $d\geq 1$ will always denote the dimension of the underlying Euclidean space $\Rd$ and $s\in(0,1)$ will be fixed. We assume that $d>2s$. If not stated otherwise, $\Omega$ always denotes an open subset of $\Rd$. We denote balls in $\Rd$ by $\ball_r(x)$, where $r>0$ is the radius and $x\in\Rd$ is the center of the ball. If $x=0$, then we write $\ball_r=\ball_r(0)$ for short. For a real number $a\in\R$, we define the positive part of $a$ by $a_+=\max\{a,0\}$ and its negative part by $a_-=\max\{-a,0\}$. Moreover, for some function $u\colon\Omega\to\R$ and $h\in\Rd$, we denote by $\delta_hu$ the \emph{finite difference}
\begin{align*}
    \delta_hu(x)=u(x+h)-u(x) \quad\text{for}\ x\in\Omega\ \text{with}\ x+h\in\Omega. 
\end{align*}
Similarly, we define differences of second order $\delta_h^2u=\delta_h(\delta_hu)$ by
\begin{align*}
    \delta_h^2u(x)=u(x+2h)-2u(x+h)+u(x), \quad x\in\Omega,
\end{align*}
if $x+h,x+2h\in\Omega$. Additionally, let us use the notation
\begin{align}\label{eqPre:DifferencesInBothVariables}
    D_hU(x,y)=U(x+h,y+h)-U(x,y)
\end{align}
for a function $U\colon\Rd\times\Rd\to\R$. Given an integer $m\geq 0$ and some $\alpha\in(0,1]$, we denote by $\hold^{m,\alpha}(\Omega)$ the space of $m$-times continuously differentiable functions with $\alpha$-Hölder continuous partial derivatives of order $m$, with finite norm. The space $\hold_\loc^{m,\alpha}(\Omega)$ is the space of functions that belong to $\hold^{m,\alpha}(U)$ for any open subset $U\Subset\Omega$, i.e., $\overline{U}$ is compact and $\overline{U}\subseteq\Omega$. For integer orders, we use $\hold^m(\Omega)$ to denote the space of $m$-times continuously differentiable functions and
\begin{align*}
    \hold_b^m(\Omega)=\bigset{u\in\hold^m(\Omega)}{\sup_{|\beta|\leq m}\sup_{x\in\Omega}|\partial^\beta u(x)|<\infty},
\end{align*}
where the first supremum is taken over all multi-indices $\beta=(\beta_1,\ldots,\beta_d)$ of order at most $m$. Similarly, we say that $u$ is smooth in $\Omega$, i.e., $u\in\hold^\infty(\Omega)$ if $u\in\hold^m(\Omega)$ for all integers $m\geq 0$, and we say that $u\in\hold_b^\infty(\Omega)$ if $u\in\hold_b^m(\Omega)$ for all $m\geq 0$, although the derivatives do not need a common bound for different $m$.

For $p\in[1,\infty)$, the fractional Sobolev spaces $\sobo^{s,p}(\Omega)$ are defined as the set of all measurable functions $u\colon\Omega\to\R$ such that
\begin{align*}
    \|u\|_{\sobo^{s,p}(\Omega)}&\coloneqq\left(\|u\|_{\lebe^p(\Omega)}^p+[u]_{\sobo^{s,p}(\Omega)}^p\right)^\frac{1}{p} \\
    &\coloneqq\left(\int_\Omega|u|^p\dx+\int_\Omega\int_\Omega\frac{|u(x)-u(y)|^p}{|x-y|^{d+sp}}\dx\dy\right)^\frac{1}{p}<\infty.
\end{align*}
We also define $\sobo_0^{s,p}(\Omega)$ as the set of all functions in $\sobo^{s,p}(\Rd)$ that vanish almost everywhere outside $\Omega$.

Finally, for some measurable set $A\subseteq\Rd$ with $0<|A|<\infty$, where $|A|$ denotes the Lebesgue measure of $A$, we define the mean of a function $u\in\lebe^1(A)$ by
\begin{align*}
    (u)_A\coloneqq\fint_Au(x)\dx\coloneqq\frac{1}{|A|}\int_Au(x)\dx.
\end{align*}

\subsection{Young functions}
We now collect some background results on Young functions and Orlicz spaces that shall allow for a unified treatment of growth scenarios in the main part. We begin with: 
\begin{defi}[Young functions]
    Let $1\leq p<q<\infty$. A function $\varphi\colon[0,\infty)\to[0,\infty)$ is called a (differentiable) \emph{Young function} with ($p,q$)-growth if it is differentiable, increasing, and convex and satisfies $\varphi(0)=0$ together with the growth condition
    \begin{align}\label{eqPre:OrliczGrowth}
        p\leq\frac{\varphi^\prime(t)t}{\varphi(t)}\leq q\qquad\text{for all}\;t>0.
    \end{align}
\end{defi}
Note that $p$ and $q$ are the lower and upper \emph{Simonenko indices}, respectively.

We now proceed to collect some useful properties of Young functions that we shall use frequently. 
\begin{lemma}[{\cite[Lemma 2.7]{Sch26}}]\label{lemPre:YoungProperties}
    Let $\varphi$ be a Young function with ($p,q$)-growth for some indices $1\leq p<q<\infty$. Then the following holds:
    \begin{enumerate}[label=(\alph*)]
        \item The map
        \begin{align*}
            t\mapsto\frac{\varphi(t)}{t}
        \end{align*}
        is non-decreasing on $(0,\infty)$.\label{itemPre:YoungPropertyMonotonicity}
        \item For any $a\in[0,1]$ and $b\geq 0$,
        \begin{align}\label{eqPre:YoungProperty1}
            a^q\varphi(b)\leq\varphi(ab)\leq a^p\varphi(b).    
        \end{align}
        \item For any $a\in[1,\infty)$ and $b\geq 0$,
        \begin{align}\label{eqPre:YoungProperty2}
            a^p\varphi(b)\leq\varphi(ab)\leq a^q\varphi(b).
        \end{align}
        \item For any $a,b\geq 0$,
        \begin{align}\label{eqPre:YoungProperty3}
            \frac{1}{2}(\varphi(a)+\varphi(b))\leq\varphi(a+b)\leq 2^{q-1}(\varphi(a)+\varphi(b)).
        \end{align}
    \end{enumerate}
\end{lemma}

\begin{defi}
    For a Young function $\varphi$, we define its \emph{Legendre transform} $\varphi^\ast\colon[0,\infty)\to[0,\infty]$ by
    \begin{align}\label{eqPre:Legendre}
        \varphi^\ast(t)=\sup_{\tau\geq 0}(t\tau-\varphi(\tau)), \quad t\geq 0.
    \end{align}
\end{defi}
When the lower index $p$ in \eqref{eqPre:OrliczGrowth} is larger than $1$ and $\varphi$ is strictly convex, $\varphi^\ast$ is also a Young function and one might call $\varphi$ an \emph{$\mathcal{N}$-function}. However, when $p=1$, it may happen that, for some $t_0>0$, $\varphi^\ast(t)=\infty$ for $t>t_0$.

\begin{ex}
    Let $\varphi(t)=\sqrt{1+t^2}-1$, $t\geq 0$. Then \eqref{eqPre:OrliczGrowth} holds true with $p=1$ and $q=2$. However,
    \begin{align*}
        \varphi^\ast(t)=\begin{cases}
            1-\sqrt{1-t^2}, &\ t\leq 1, \\
            \infty, &\ t>1.
        \end{cases}
    \end{align*}
\end{ex}

We can still make a statement about an upper estimate of $\varphi^\ast(t)$ for rather small $t$, which is given by the following lemma.

\begin{lemma}\label{lemPre:LegendreGrowth}
    Let $\varphi$ be a Young function with ($p,q$)-growth for some $1\leq p<q<\infty$. Then, for any $a\in(0,1]$ and $b\geq 0$,
    \begin{align*}
        \varphi^\ast(ab)\leq a^\frac{q}{q-1}\varphi^\ast(b).
    \end{align*}
\end{lemma}

\begin{proof}
    Let us write
    \begin{align*}
        \frac{\varphi^\ast(ab)}{a^\frac{q}{q-1}}=\sup_{\tau\geq 0}\left(b\frac{\tau}{a^\frac{1}{q-1}}-\frac{\varphi(\tau)}{a^\frac{q}{q-1}}\right).
    \end{align*}
    By \eqref{eqPre:YoungProperty2}, we know that
    \begin{align*}
        \varphi\left(\frac{\tau}{a^\frac{1}{q-1}}\right)\leq\frac{\varphi(\tau)}{a^\frac{q}{q-1}}.
    \end{align*}
    Hence,
    \begin{align*}
        \frac{\varphi^\ast(ab)}{a^\frac{q}{q-1}}\leq\sup_{\tau\geq 0}\left(b\frac{\tau}{a^\frac{1}{q-1}}-\varphi\left(\frac{\tau}{a^\frac{1}{q-1}}\right)\right)=\sup_{\tau\geq 0}(b\tau-\varphi(\tau))=\varphi^\ast(b),
    \end{align*}
    where we replaced $\tau/a^\frac{1}{q-1}$ by $\tau$.
\end{proof}

Next, we recall a very particular version of Young's inequality which is well known if $p>1$. The proof uses the Legendre transform and in fact, it turns out that one only needs the Legendre transform in the regime where it is finite. For convenience, we give the precise proof.

\begin{lemma}[Young's inequality]\label{lemPre:YoungInequality}
    Let $\varphi$ be a Young function with ($p,q$)-growth for some indices $1\leq p<q<\infty$. Then, for any $t,\tau\geq 0$ and $\varepsilon,\delta\in(0,1]$, it holds that
    \begin{align*}
        \varphi^\prime(t)\delta\tau\leq\varepsilon(q-1)\varphi(t)\delta^\frac{q}{q-1}+\frac{\varphi(\tau)}{\varepsilon^q}.
    \end{align*}
\end{lemma}

\begin{proof}
    Recall that \emph{Fenchel's inequality} \cite[Section 2.4]{HH19} reads as
    \begin{align}\label{eqPre:YoungFenchel}
        t\tau\leq\varphi^\ast(t)+\varphi(\tau).
    \end{align}
    Note that this follows directly from the definition of $\varphi^\ast$ and does not need further structure of $\varphi$. However, when $\varphi$ has linear growth at zero or infinity, the value of $\varphi^\ast(t)$ may be infinite. Let us claim that, for any $t\geq 0$, $\varphi^\ast(\varphi^\prime(t))<\infty$. By definition, we have
    \begin{align}\label{eqPre:YoungInequalityDefLegendre}
        \varphi^\ast(\varphi^\prime(t))=\sup_{\tau\geq 0}(\varphi^\prime(t)\tau-\varphi(\tau)).
    \end{align}
    The map $\tau\mapsto\varphi^\prime(t)\tau-\varphi(\tau)$ is differentiable with
    \begin{align*}
        \frac{\partial}{\partial\tau}(\varphi^\prime(t)\tau-\varphi(\tau))=\varphi^\prime(t)-\varphi^\prime(\tau).
    \end{align*} 
    In particular, this function is concave as $\varphi$ is assumed to be convex. Therefore, the supremum in \eqref{eqPre:YoungInequalityDefLegendre} is attained when $\varphi^\prime(t)=\varphi^\prime(\tau)$, that is, for instance, when $\tau=t$. Hence,
    \begin{align}\label{eqPre:YoungInequalityLegendreIdentity}
        \varphi^\ast(\varphi^\prime(t))=\varphi^\prime(t)t-\varphi(t).
    \end{align}
    This is clearly finite and nonnegative by \eqref{eqPre:OrliczGrowth}.

    Now we can proceed as in \cite[Lemma 2.14]{Sch26}. Let us apply \eqref{eqPre:YoungFenchel} to $\varepsilon\varphi^\prime(t)\delta$ and $\tau/\varepsilon$, that is,
    \begin{align}\label{eqPre:YoungInequalityApplicationFenchel}
        \varphi^\prime(t)\delta\tau=\varepsilon\varphi^\prime(t)\delta\frac{\tau}{\varepsilon}\leq\varphi^\ast(\varepsilon\varphi^\prime(t)\delta)+\varphi\left(\frac{\tau}{\varepsilon}\right).
    \end{align}
    Since $\varepsilon,\delta\in(0,1]$, we can apply Lemma \ref{lemPre:LegendreGrowth}, \eqref{eqPre:YoungInequalityLegendreIdentity}, and \eqref{eqPre:OrliczGrowth}, which imply
    \begin{align}\label{eqPre:YoungInequalityApplicationLegendreGrowth}
        \varphi^\ast(\varepsilon\varphi^\prime(t)\delta)\leq\varepsilon^\frac{q}{q-1}\varphi^\ast(\varphi^\prime(t))\delta^\frac{q}{q-1}\leq\varepsilon(\varphi^\prime(t)t-\varphi(t))\delta^\frac{q}{q-1}\leq\varepsilon(q-1)\varphi(t)\delta^\frac{q}{q-1}.
    \end{align}
    Here we also used that $\varepsilon^\frac{q}{q-1}\leq\varepsilon$, which is true since $\varepsilon\in(0,1]$ and $q/(q-1)>1$. Moreover, \eqref{eqPre:YoungProperty2} gives that
    \begin{align}\label{eqPre:YoungInequalityApplicationGrowth}
        \varphi\left(\frac{\tau}{\varepsilon}\right)\leq\frac{\varphi(\tau)}{\varepsilon^q}.
    \end{align}
    Therefore, we arrive at the desired result by combining \eqref{eqPre:YoungInequalityApplicationFenchel}, \eqref{eqPre:YoungInequalityApplicationLegendreGrowth}, and \eqref{eqPre:YoungInequalityApplicationGrowth}.
\end{proof}

In this work, we will consider Young functions with linear growth at infinity, that is,
\begin{align}\label{eqPre:LinearGrowth}
    p=1\and \varphi^\prime(\infty)\coloneqq\lim_{t\to\infty}\frac{\varphi(t)}{t}<\infty.
\end{align}

\begin{lemma}\label{lemPre:IdentityLinearGrowth}
    Let $\varphi$ be a Young function with $(1,q)$-growth for some $1<q<\infty$. If $\varphi$ has linear growth at infinity, then
    \begin{align*}
        \lim_{t\to\infty}\frac{\varphi(t)}{t}=\lim_{t\to\infty}\varphi^\prime(t).
    \end{align*}
\end{lemma}

\begin{proof}
    Both expressions $\varphi(t)/t$ and $\varphi^\prime(t)$ are non-decreasing for $t>0$. By \eqref{eqPre:OrliczGrowth}, we have
    \begin{align*}
        \frac{\varphi(t)}{t}\leq\varphi^\prime(t)
    \end{align*}
    and by convexity of $\varphi$, we obtain
    \begin{align*}
        \varphi^\prime(t)\leq\frac{\varphi(2t)-\varphi(t)}{t}=2\frac{\varphi(2t)}{2t}-\frac{\varphi(t)}{t}.
    \end{align*}
    Taking the limit as $t\to\infty$, we see that
    \begin{align*}
        \lim_{t\to\infty}\varphi^\prime(t)\leq 2\lim_{t\to\infty}\frac{\varphi(2t)}{2t}-\lim_{t\to\infty}\frac{\varphi(t)}{t}=\lim_{t\to\infty}\frac{\varphi(t)}{t}.
    \end{align*}
This completes the proof. 
\end{proof}

This lemma justifies the notation $\varphi^\prime(\infty)$ in \eqref{eqIntro:LinearGrowthInfinity}. Finally, once we assume $\mu$-ellipticity from below and superlinear growth at $0$, the following lemma asserts that the existence of a finite upper index $q$ in \eqref{eqPre:OrliczGrowth} follows automatically.

\begin{lemma}\label{lemmuellipticity:UpperIndexBound}
    Let $\varphi\in\hold^2([0,\infty))$ satisfy $\varphi^\prime(0)=0$ and
    \begin{align*}
        \varphi^{\prime\prime}(t)\geq\frac{\lambda}{(1+t^2)^\frac{\mu}{2}}
    \end{align*}
    for some $\mu>1$ and $\lambda>0$.
    Then, for any $t>0$,
    \begin{align*}
        \frac{t\varphi^\prime(t)}{\varphi(t)}\leq\max\left\{\frac{2^{1+\frac{\mu}{2}}}{\lambda}\max_{[0,1]}\varphi^{\prime\prime},\frac{\varphi^\prime(\infty)}{\varphi(1)}\right\}.
    \end{align*}
\end{lemma}

\begin{proof}
    For $t\geq 1$, it follows easily from Lemma \ref{lemPre:IdentityLinearGrowth} and \eqref{eqPre:YoungProperty1} that
    \begin{align*}
        \frac{t\varphi^\prime(t)}{\varphi(t)}\leq\frac{t}{\varphi(t)}\varphi^\prime(\infty)\leq\frac{\varphi^\prime(\infty)}{\varphi(1)}.
    \end{align*}
    In fact, these two inequalities do not require the existence of a finite index $q$. Next, let $t<1$. Then, using $\varphi^\prime(0)=0$ and the fundamental theorem of calculus, we get
    \begin{align*}
        \varphi^\prime(t)=\int_0^t\varphi^{\prime\prime}(\tau)\d\tau\leq t\max_{[0,1]}\varphi^{\prime\prime}.
    \end{align*}
    Similarly, $\mu$-ellipticity yields
    \begin{align*}
        \varphi(t)=\int_0^t\int_0^\tau\varphi^{\prime\prime}(\sigma)\d\sigma\d\tau\geq\lambda\int_0^t\int_0^\tau\frac{\d\sigma\d\tau}{(1+\sigma^2)^\frac{\mu}{2}}\geq\frac{\lambda}{2^\frac{\mu}{2}}\int_0^t\int_0^\tau\d\sigma\d\tau=\frac{\lambda}{2^\frac{\mu}{2}}\frac{t^2}{2}.
    \end{align*}
    Thus,
    \begin{align*}
        \frac{t\varphi^\prime(t)}{\varphi(t)}\leq\frac{2^{1+\frac{\mu}{2}}}{\lambda}\max_{[0,1]}\varphi^{\prime\prime}
    \end{align*}
    as desired.
\end{proof}

\subsection{Orlicz--Sobolev spaces and weak solutions}\label{sec:functionspacesmain}

We can now define the necessary function spaces in the following natural sense. Recall that $s\in(0,1)$ is fixed during this article and denotes the order of differentiability.

\begin{defi}
    Let $\Omega\subseteq\Rd$ be an open set and $\varphi$ be a Young function.
    \begin{itemize}
        \item The \emph{Orlicz space} $\lebe^\varphi(\Omega)$ is defined as
        \begin{align*}
            \lebe^\varphi(\Omega)=\bigset{u\colon\Rd\to\R\ \text{measurable}}{\int_\Omega\varphi(|u|)\dx<\infty}.
        \end{align*}
        \item We define the fractional \emph{Orlicz--Sobolev space} $\sobo^{s,\varphi}(\Omega)$ by
        \begin{align*}
            \sobo^{s,\varphi}(\Omega)=\bigset{u\in\lebe^\varphi(\Omega)}{\int_\Omega\int_\Omega\varphi\left(\frac{|u(x)-u(y)|}{|x-y|^s}\right)\frac{\dx\dy}{|x-y|^d}<\infty}.
        \end{align*}
        \item The spaces $\lebe_\loc^\varphi(\Omega)$ and $\sobo_\loc^{s,\varphi}(\Omega)$ are defined as the sets of all measurable functions $u\colon\Rd\to\R$ such that, for any compact set $K\subseteq\Omega$, there exists an open set $U$, with $K\subseteq U\Subset\Omega$, such that $u\vert_U\in\lebe^\varphi(U)$ or $u\vert_U\in\sobo^{s,\varphi}(U)$, respectively.
        \item We also define the spaces
        \begin{align*}
            \sobo_0^{s,\varphi}(\Omega)=\set{u\in\sobo^{s,\varphi}(\Rd)}{u=0\ \text{almost everywhere in}\ \Rd\setminus\Omega}
        \end{align*}
        and
        \begin{align*}
            \sobo_c^{s,\varphi}(\Omega)=\bigset{u\in\sobo^{s,\varphi}(\Omega)}{
                \begin{gathered}
                    u=0\ \text{almost everywhere in}\ \Rd\setminus K\\
                    \text{for some compact set}\ K\subseteq\Omega
                \end{gathered}
            }.
        \end{align*}
        \item Finally, let us introduce the space $\V^{s,\varphi}(\Omega)$ as
        \begin{align*}
            \V^{s,\varphi}(\Omega)=\bigset{u\in\lebe^\varphi(\Omega)}{\iint_{(\Omega^c\times\Omega^c)^c}\varphi\left(\frac{|u(x)-u(y)|}{|x-y|^s}\right)\frac{\dx\dy}{|x-y|^d}<\infty}.
        \end{align*}
    \end{itemize}
\end{defi}

Note that we assume that any function $u\in\lebe^\varphi(\Omega)$ is defined on the whole space $\Rd$, which is not restrictive and very natural in the field of nonlocal operators. We will only use these spaces as sets and do not impose any norms.

It is clear that we have the inclusions 
\begin{align*}
    \sobo_c^{s,\varphi}(\Omega)\subseteq\sobo_0^{s,\varphi}(\Omega)\subseteq\sobo^{s,\varphi}(\Rd)\subseteq\V^{s,\varphi}(\Omega)\subseteq\sobo^{s,\varphi}(\Omega)\subseteq\lebe^\varphi(\Omega).
\end{align*}

If $\Omega$ is bounded and $\varphi$ has linear growth at infinity in the sense of \eqref{eqPre:LinearGrowth}, then $\lebe^\varphi(\Omega)=\lebe^1(\Omega)$. This identity fails for fractional Sobolev spaces, i.e., $\sobo^{s,\varphi}(\Omega)\neq\sobo^{s,1}(\Omega)$ in general.
\begin{ex}[$\sobo^{s,\varphi}\not\subseteq\sobo^{s,1}$] Let $\Omega\subseteq\Rd$ be open and let $\varphi(t)=\sqrt{1+t^{2}}-1$, $t\geq 0$. Because of $\varphi(t)\leq \min\{t,t^{2}\}$ for all $t\geq 0$, one has both $\sobo^{s,1}(\Omega)\subseteq\sobo^{s,\varphi}(\Omega)$ and $\sobo^{s,2}(\Omega)\subseteq\sobo^{s,\varphi}(\Omega)$. By \cite{MironescuSickel2015}, there exists a function $u\in\sobo^{s,2}(\Omega)\setminus\sobo^{s,1}(\Omega)$, hence $\sobo^{s,\varphi}(\Omega)\not\subseteq\sobo^{s,1}(\Omega)$. 
\end{ex}

However, if $\varphi$ grows linearly at zero and at infinity, we obtain equivalent spaces.

\begin{lemma}\label{lemPre:IdentitySpaces}
    Let $\varphi$ be a Young function with indices $(1,q)$ for some $1<q<\infty$, which satisfies
    \begin{align*}
        \lim_{t\to 0}\frac{\varphi(t)}{t}>0 \and \lim_{t\to\infty}\frac{\varphi(t)}{t}<\infty.
    \end{align*}
    Then, for any open set $\Omega\subseteq\Rd$, it holds
    \begin{align*}
        \lebe^\varphi(\Omega)=\lebe^1(\Omega), \quad \sobo^{s,\varphi}(\Omega)=\sobo^{s,1}(\Omega), \and \V^{s,\varphi}(\Omega)=\V^{s,1}(\Omega).
    \end{align*}
\end{lemma}

\begin{proof}
    It suffices to prove the identity for Lebesgue spaces. The others are consequences thereof,  since we also allow for unbounded domains. By Lemma \ref{lemPre:IdentityLinearGrowth} and the fact that $\varphi(0)=0$, we get that, for any $u\in\lebe^1(\Omega)$,
    \begin{align*}
        \int_\Omega\varphi(|u|)\dx=\int_\Omega|\varphi(|u|)-\varphi(0)|\dx\leq\varphi^\prime(\infty)\int_\Omega|u|\dx<\infty.
    \end{align*}
    Conversely, let $u\in\lebe^\varphi(\Omega)$. Then, using \eqref{eqPre:OrliczGrowth}, we get that $\varphi^\prime(0)>0$ and thus,
    \begin{align*}
        \int_\Omega|u|\dx\leq q\int_\Omega\frac{\varphi(|u|)}{\varphi^\prime(|u|)}\dx\leq\frac{q}{\varphi^\prime(0)}\int_\Omega\varphi(|u|)\dx<\infty,
    \end{align*}
    where we used \eqref{eqPre:OrliczGrowth} and the convexity of $\varphi$.
\end{proof}

\begin{prop}[Compact embedding theorem]\label{propPre:CompactEmbedding}
    Let $\Omega\subseteq\Rd$ be a bounded open set with Lipschitz boundary and $\varphi$ be a Young function. Let $\{u_n\}_{n=1}^\infty$ be a sequence of functions $u_n\in\sobo^{s,\varphi}(\Omega)$ satisfying
    \begin{align*}
        \sup_{n\in\N}\|u_n\|_{\lebe^1(\Omega)}+\sup_{n\in\N}\int_\Omega\int_\Omega\varphi\left(\frac{|u_n(x)-u_n(y)|}{|x-y|^s}\right)\frac{\dx\dy}{|x-y|^d}<\infty.
    \end{align*}
    Then there exists some function $u\in\lebe^1(\Omega)$ such that $u_{n_k}\to u$ in $\lebe^1(\Omega)$ along some subsequence.
\end{prop}

\begin{proof}
    Let us first observe that 
    \begin{align}\label{eqPre:CompactEmbeddingTrivialEstimate}
        t\leq 1+\frac{\varphi(t)}{\varphi(1)}
    \end{align}
    for all $t\geq 0$. By Lemma \ref{lemPre:YoungProperties}\ref{itemPre:YoungPropertyMonotonicity}, we have
    \begin{align*}
        \frac{\varphi(t)}{t}\geq\varphi(1)
    \end{align*}
    for any $t\geq 1$. For $t\in[0,1]$, we simply estimate $t\leq 1$, which proves \eqref{eqPre:CompactEmbeddingTrivialEstimate} for any $t\geq 0$.

    Take any $\sigma\in(0,s)$ and let $n\geq 1$ be some integer. Then we can calculate, using \eqref{eqPre:CompactEmbeddingTrivialEstimate},
    \begin{align*}
        [u_n]_{\sobo^{\sigma,1}(\Omega)}&=\int_\Omega\int_\Omega\frac{|u_n(x)-u_n(y)|}{|x-y|^s}|x-y|^{s-\sigma-d}\dx\dy \\
        &\leq\int_\Omega\int_\Omega|x-y|^{s-\sigma-d}\dx\dy+\frac{1}{\varphi(1)}\int_\Omega\int_\Omega\varphi\left(\frac{|u_n(x)-u_n(y)|}{|x-y|^s}\right)|x-y|^{s-\sigma-d}\dx\dy.
    \end{align*}
    The first integral is independent of $n$ and finite, since $\sigma<s$ and $\Omega$ is bounded. Moreover, estimating $|x-y|^{s-\sigma}\leq(\diam\Omega)^{s-\sigma}$, we observe that the second integral is uniformly bounded by assumption. Hence, the sequence $\{u_n\}_n$ is bounded in $\sobo^{\sigma,1}(\Omega)$, whence the result follows by the compact embedding theorem $\sobo^{\sigma,1}(\Omega)\hookrightarrow\lebe^1(\Omega)$, see \cite[Theorem 7.1]{DPV12}.
\end{proof}

Now, we want to introduce the class of operators we are considering in this work.

Let $k\colon\Rd\times\Rd\to[0,\infty)$ be a measurable coefficient satisfying
\begin{align}\label{eqPre:KernelAssumption}
    k(x,y)=k(y,x) \and \lambda\leq k(x,y)\leq\Lambda \enspace\text{for almost all}\ x,y\in\Rd
\end{align}
for some $0<\lambda\leq\Lambda<\infty$. Then we can define the nonlocal operator $\L$ formally by
\begin{align}
    \L u(x)&=\pv\intd\varphi^\prime\left(\frac{|u(x)-u(y)|}{|x-y|^s}\right)\frac{u(x)-u(y)}{|u(x)-u(y)|}\frac{k(x,y)}{|x-y|^{d+s}}\dy \nonumber \\
    &\coloneqq\lim_{\varepsilon\searrow 0}\int_{\Rd\setminus\ball_\varepsilon(x)}\varphi^\prime\left(\frac{|u(x)-u(y)|}{|x-y|^s}\right)\frac{u(x)-u(y)}{|u(x)-u(y)|}\frac{k(x,y)}{|x-y|^{d+s}}\dy, \label{eqPre:Operator}
\end{align}
where $\pv$ denotes the {Cauchy principal value} of the integral.

We will work with the concept of weak solutions to an equation $\L u=0$. When $\varphi$ has linear growth, the function $\R\ni t\mapsto\varphi(|t|)$ does not need to be differentiable at $t=0$. Thus, the weak formulation associated with the minimization problem is given as follows, see also \cite{Buc25}.

\begin{defi}\label{defPre:Sol}
    \begin{enumerate}[label=(\alph*)]
        \item A function $u\in\V^{s,\varphi}(\Omega)$ is called a \emph{weak solution} of $\L u=0$ in $\Omega$ if the following conditions are satisfied:
        \begin{enumerate}[label=(\roman*)]
            \item There exists $z\in\lebe^\infty(\R^{2d})$ with $\|z\|_{\lebe^\infty(\R^{2d})}\leq 1$ and $z(x,y)=-z(y,x)$ for all $x,y\in\Rd$.\label{itemPre:DefSolProp1}
            \item For almost all $x,y\in\Rd$, it holds
            \begin{align}\label{eqPre:DefSolSignIdentity}
                z(x,y)(u(x)-u(y))=|u(x)-u(y)|.
            \end{align}\label{itemPre:DefSolProp2}
            \item For any $\psi\in\sobo_0^{s,\varphi}(\Omega)$, it holds
            \begin{align}\label{eqPre:DefSolIdentity}
                \intd\intd\varphi^\prime\left(\frac{|u(x)-u(y)|}{|x-y|^s}\right)z(x,y)\frac{\psi(x)-\psi(y)}{|x-y|^{d+s}}k(x,y)\dx\dy=0.
            \end{align}
        \end{enumerate}\label{itemPre:DefSol}
        \item A function $u\in\sobo_\loc^{s,\varphi}(\Omega)$ is called a \emph{local weak solution} of $\L u=0$ in $\Omega$ if \ref{itemPre:DefSol}\ref{itemPre:DefSolProp1} and \ref{itemPre:DefSol}\ref{itemPre:DefSolProp2} are satisfied and moreover, \eqref{eqPre:DefSolIdentity} holds true for all $\psi\in\sobo_c^{s,\varphi}(\Omega)$.
        \item A function $u\in\sobo_\loc^{s,\varphi}(\Omega)$ is called a \emph{local weak subsolution} (respectively, \emph{local weak supersolution}) of $\L u=0$ in $\Omega$ if \ref{itemPre:DefSol}\ref{itemPre:DefSolProp1} and \ref{itemPre:DefSol}\ref{itemPre:DefSolProp2} are satisfied and moreover, for any nonnegative function $\psi\in\sobo_c^{s,\varphi}(\Omega)$, it holds
        \begin{align}\label{eqPre:DefSubSol}
            \intd\intd\varphi^\prime\left(\frac{|u(x)-u(y)|}{|x-y|^s}\right)z(x,y)\frac{\psi(x)-\psi(y)}{|x-y|^{d+s}}k(x,y)\dx\dy\leq 0 \enspace  (\geq 0).
        \end{align}
    \end{enumerate}
\end{defi}

In the same way, one can define the notions of weak sub- and supersolutions, but we will not need them here explicitly. Note that \eqref{eqPre:DefSolIdentity} and \eqref{eqPre:DefSubSol} are always well-defined due to Lemma \ref{lemPre:YoungInequality}.

The quantity $z$ is called the \emph{generalized sign} of $u$. One can see from \eqref{eqPre:DefSolSignIdentity} that $z(x,y)=1$ if $u(x)>u(y)$, $z(x,y)=-1$ if $u(x)<u(y)$, and $z$ may be any number between $-1$ and $1$ if $u(x)=u(y)$. Since the set $\{u(x)=u(y)\}$ might have positive measure and $\varphi^\prime(0)z(x,y)\neq 0$ in general, \eqref{eqPre:DefSolIdentity} may indeed depend on the choice of $z$ on that set. If $\varphi^\prime(0)=0$, that choice has no effect. Moreover, setting $z=0$ on $\{u(x)=u(y)\}$ does not necessarily ensure that the weak formulation holds.

\begin{rem}
    One may think that it is more natural that $z$ belongs to the dual space of $\lebe^\varphi(\Rd\times\Rd)$. However, it is fine to require $\lebe^\infty(\Rd\times\Rd)$ because either $\varphi^\prime(0)=0$ and one can choose $z$ to be the sign of $u(x)-u(y)$, with $z=0$ on $\{u(x)=u(y)\}$, or otherwise, $\varphi^\prime(0)>0$ and then $\lebe^\infty(\Rd\times\Rd)$ is the dual space of $\lebe^\varphi(\Rd\times\Rd)$ due to Lemma \ref{lemPre:IdentitySpaces}.
\end{rem}

\begin{ex}\label{exPre:OneLaplace}
    Set $\varphi(t)=t$ and $k\equiv 1$. Then $\L$ reduces to the fractional $1$-Laplace operator, formally given by
    \begin{align*}
        (-\Delta_1)^su(x)=\pv\intd\frac{u(x)-u(y)}{|u(x)-u(y)|}\frac{\dy}{|x-y|^{d+s}}.
    \end{align*}
    Set $d=1$ and $\Omega=(-1,1)\subseteq\R$. Let $u\colon\R\to\R$ be any function that belongs to $\sobo_\loc^{s,1}((-1,1))$ and is non-decreasing on $\R$. We will prove that $u$ is a local weak solution to $(-\Delta_1)^su=0$ in $(-1,1)$. For that, take any $x>y$, so that $u(x)\geq u(y)$. If we have strict inequality $u(x)>u(y)$, then we have to define $z(x,y)=1$ due to \eqref{eqPre:DefSolSignIdentity}. However, if $u(x)=u(y)$, then we are free to choose $z(x,y)$ and \eqref{eqPre:DefSolSignIdentity} will be fulfilled. In order to satisfy the antisymmetry, let us set
    \begin{align*}
        z(x,y)=
        \begin{cases}
            1, &\, x>y, \\  
            0, &\, x=y, \\
            -1, &\, x<y  
        \end{cases}
    \end{align*}
    for all $x,y\in\R$. Now, we can easily see that, for any $\psi\in\sobo_c^{s,1}((-1,1))$, we have
    \begin{align*}
        \int_\R\int_\R z(x,y)\frac{\psi(x)-\psi(y)}{|x-y|^{1+s}}\dx\dy&=\int_\R\int_\R\frac{h}{|h|}\frac{\psi(x+h)-\psi(x)}{|h|^{1+s}}\d h\dx \\
        &=\int_\R\left(\int_\R\psi(x+h)\dx-\int_\R\psi(x)\dx\right)\frac{h}{|h|^{2+s}}\d h=0
    \end{align*}
    by changes of variables and Fubini's theorem. Similarly, any non-increasing function solves the equation weakly.
\end{ex}

\begin{defi}[Minimizers]\label{def:minimizers}
    A function $u\in\V^{s,\varphi}(\Omega)$ is called a \emph{minimizer of $\Phi$}, defined by
    \begin{align*}
        \Phi(v)\coloneqq \iint_{(\Omega^c\times\Omega^c)^c}\varphi\left(\frac{|v(x)-v(y)|}{|x-y|^s}\right)\frac{k(x,y)}{|x-y|^d}\dx\dy, \enspace v\in\V^{s,\varphi}(\Omega),
    \end{align*}
    \emph{in $\Omega$} if, for any $v\in\V^{s,\varphi}(\Omega)$ with $u=v$ almost everywhere in $\Rd\setminus\Omega$, we have $\Phi(u)\leq\Phi(v)$.
\end{defi}

Here, $\Phi$ depends on the domain $\Omega$, but we just say that $u$ minimizes $\Phi$ in $\Omega$ to express the dependence properly.

Under the general definition of weak solutions in Definition \ref{defPre:Sol}, the following proposition asserts that minimizers are always weak solutions to the corresponding Euler--Lagrange equation, and conversely. The proof for the fractional $1$-Laplace operator can be found in \cite[Theorem 1.11]{BDLMV23}. However, it relies on an approximation argument and thus, we will perform the explicit calculation.

\begin{prop}\label{propPre:EulerLagrange}
    Let $u\in\V^{s,\varphi}(\Omega)$. Then the following two statements are equivalent:
    \begin{enumerate}[label=(\roman*)]
        \item $u$ is a minimizer of $\Phi$ in $\Omega$.\label{itemPre:EulerLagrangeMinimizer}
        \item $u$ is a weak solution of $\L u=0$ in $\Omega$.
    \end{enumerate}
\end{prop}

\begin{proof}
    Assume first that $\varphi^\prime(0)=0$. Then $\Phi$ is Gâteaux differentiable and, for any $t\in\R$ and $\psi\in\sobo_0^{s,\varphi}(\Omega)$, we have
    \begin{align*}
        \left.\frac{\d}{\dt}\Phi(u+t\psi)\right|_{t=0}=\iint_{(\Omega^c\times\Omega^c)^c}\varphi^\prime\left(\frac{|u(x)-u(y)|}{|x-y|^s}\right)\frac{u(x)-u(y)}{|u(x)-u(y)|}\frac{\psi(x)-\psi(y)}{|x-y|^{d+s}}k(x,y)\dx\dy.
    \end{align*}
    Since $\varphi^\prime(0)=0$, the right-hand side is always well-defined. Moreover, for any $z$ as in Definition \ref{defPre:Sol}, the right-hand side coincides with the left-hand side of \eqref{eqPre:DefSolIdentity}. Thus, the equivalence follows directly from the fact that every minimizer is a critical point of $t\mapsto\Phi(u+t\psi)$ and conversely.

    Next, assume that $\varphi^\prime(0)>0$ and recall Lemma \ref{lemPre:IdentitySpaces}. Here, we work with the definition of subdifferentials, see, e.g., \cite{BP12}. Given a minimizer $u\in\V^{s,1}(\Omega)$, we define the translated function $\tilde{\Phi}\colon\sobo_0^{s,1}(\Omega)\to\R$ by $\tilde{\Phi}(v)=\Phi(u+v)$. Note that condition \ref{itemPre:EulerLagrangeMinimizer} is equivalent to the condition $0\in\partial\tilde{\Phi}(0)$. Let us define the measure $\mu$ on $\Rd\times\Rd$ by
    \begin{align*}
        \d\mu=\frac{k(x,y)}{|x-y|^d}\dx\dy
    \end{align*}
    and let $D_s\colon\sobo_0^{s,1}(\Omega)\to\lebe^1((\Omega^c\times\Omega^c)^c;\mu)$ and $J\colon\lebe^1((\Omega^c\times\Omega^c)^c;\mu)\to\R$ be given by
    \begin{align*}
        D_sv(x,y)=\frac{v(x)-v(y)}{|x-y|^s}, \quad v\in\sobo_0^{s,1}(\Omega), \ (x,y)\in(\Omega^c\times\Omega^c)^c,
    \end{align*}
    and
    \begin{align*}
    J(\eta)=\iint_{(\Omega^c\times\Omega^c)^c}\varphi(|D_su+\eta|)\d\mu, \quad \eta\in\lebe^1((\Omega^c\times\Omega^c)^c;\mu).
    \end{align*}
    Note that $D_s$ is a bounded linear operator and $J$ is a continuous functional because $\varphi$ is Lipschitz continuous. We have $\tilde{\Phi}=J\circ D_s$ and by the chain rule for subdifferentials, provided by \cite[Corollary 3A]{Roc71}, we obtain
    \begin{align*}
        \partial\tilde{\Phi}(v)=D_s^\ast\left(\partial J(D_sv)\right),
    \end{align*}
    where $D_s^\ast\colon\lebe^\infty((\Omega^c\times\Omega^c)^c;\mu)\to(\sobo_0^{s,1}(\Omega))^\ast$ is the dual operator of $D_s$, i.e., 
    \begin{align*}
        (D_s^\ast w)(\psi)=\iint_{(\Omega^c\times\Omega^c)^c}wD_s\psi\d\mu=\iint_{(\Omega^c\times\Omega^c)^c}w(x,y)\frac{\psi(x)-\psi(y)}{|x-y|^{d+s}}k(x,y)\dx\dy, \quad \psi\in\sobo_0^{s,1}(\Omega),
    \end{align*}
    for $w\in\lebe^\infty((\Omega^c\times\Omega^c)^c;\mu)$. Thus, $0\in\partial\tilde{\Phi}(0)$ is true if and only if there exists some $w\in\partial J(0)$ with
    \begin{align}\label{eqPre:EulerLagrangeConditionW}
        0=(D_s^\ast w)(\psi)=\iint_{(\Omega^c\times\Omega^c)^c}w(x,y)\frac{\psi(x)-\psi(y)}{|x-y|^{d+s}}k(x,y)\dx\dy
    \end{align}
    for any $\psi\in\sobo_0^{s,1}(\Omega)$. Let us take advantage of the fact that $w\in\partial J(0)$. For that, we will characterize the subdifferential $\partial J(0)$. Let us decompose $\varphi=\varphi_1+\varphi_2$ with
    \begin{align*}
        \varphi_1(t)=\varphi^\prime(0)t \and \varphi_2(t)=\varphi(t)-\varphi^\prime(0)t
    \end{align*}
    for $t\geq 0$. For $i\in\{1,2\}$, we also set
    \begin{align*}
        J_i(\eta)=\iint_{(\Omega^c\times\Omega^c)^c}\varphi_i(|D_su+\eta|)\d\mu, \quad\eta\in\lebe^1((\Omega^c\times\Omega^c)^c;\mu).
    \end{align*}
    Then $\varphi_2^\prime(0)=0$ and therefore, $J_2$ is Gâteaux differentiable. Using standard properties (\cite{BP12}), we get that
    \begin{align*}
        \partial J(\eta)&=\partial J_1(\eta)+\partial J_2(\eta) \\
        &=\varphi^\prime(0)\partial\|\cdot\|_{\lebe^1((\Omega^c\times\Omega^c)^c;\mu)}(D_su+\eta)+\varphi_2^\prime(|D_su+\eta|)\frac{D_su+\eta}{|D_su+\eta|}.
    \end{align*}
    On the other hand, it is well-known that
    \begin{align*}
        \partial\|\cdot\|_{\lebe^1((\Omega^c\times\Omega^c)^c;\mu)}(\eta)=\bigset{z\in\lebe^\infty((\Omega^c\times\Omega^c)^c;\mu)}{
            \begin{gathered}
                \|z\|_{\lebe^\infty((\Omega^c\times\Omega^c)^c;\mu)}\leq 1, \\
                z\eta=|\eta| \ \text{almost everywhere}
            \end{gathered}
        }.
    \end{align*}
    This can be seen for instance from \cite[Lemma 3.5]{BKV13} or \cite[(1.11), (1.12)]{Roc71} and the fact that
    \begin{align*}
        \partial|\cdot|(t)=\begin{cases}
            \{1\}, &\ t>0, \\
            [-1,1], &\ t=0, \\
            \{-1\}, &\ t<0.
        \end{cases}
    \end{align*}
    Hence, we know that the subdifferential $\partial J(0)$ consists of all maps of the form
    \begin{align*}
        \varphi^\prime(0)z+\varphi_2^\prime(|D_su|)\frac{D_su}{|D_su|}
    \end{align*}
    for some $z\in\partial\|\cdot\|_{\lebe^1((\Omega^c\times\Omega^c)^c;\mu)}(D_su)$. In particular,
    \begin{align*}
        zD_su=|D_su| \enspace\text{almost everywhere.}
    \end{align*}
    Moreover, as $\varphi_2^\prime(0)=0$, we know that there exists $z\in\partial\|\cdot\|_{\lebe^1((\Omega^c\times\Omega^c)^c;\mu)}(D_su)$ such that
    \begin{align*}
        w=\varphi^\prime(0)z+\varphi_2^\prime(|D_su|)z=\varphi^\prime(|D_su|)z.
    \end{align*}
    Finally, notice that we can replace $z$ by
    \begin{align*}
        \frac{z(x,y)-z(y,x)}{2}
    \end{align*}
    such that $z$ becomes antisymmetric, and all required properties of $z$ remain true, since $k$ is symmetric. We also extend $z$ to $\R^{2d}$ by setting
    \begin{align*}
        z(x,y)=\begin{cases}
            \frac{u(x)-u(y)}{|u(x)-u(y)|}, &\ u(x)\neq u(y), \\
            0, &\ u(x)=u(y)
        \end{cases}
    \end{align*}
    for $x,y\in\Rd\setminus\Omega$. Then $z$ satisfies all the desired properties in Definition \ref{defPre:Sol}\ref{itemPre:DefSol} such that $u$ is a weak solution of $\L u=0$ in $\Omega$.
    
    Assume now that $u$ is a weak solution of $\L u=0$ in $\Omega$. Then the assertion follows in the same way as in \cite{BDLMV23}. Indeed, let $v\in\V^{s,1}(\Omega)$ be any competitor function with $u=v$ outside $\Omega$. By convexity of $\varphi$, we have
    \begin{multline}\label{eqPre:EulerLagrangeConvexity}
        \varphi\left(\frac{|v(x)-v(y)|}{|x-y|^s}\right)-\varphi\left(\frac{|u(x)-u(y)|}{|x-y|^s}\right)\geq\varphi^\prime\left(\frac{|u(x)-u(y)|}{|x-y|^s}\right)\frac{|v(x)-v(y)|-|u(x)-u(y)|}{|x-y|^s} \\
        \geq\varphi^\prime\left(\frac{|u(x)-u(y)|}{|x-y|^s}\right)z(x,y)\frac{(v(x)-v(y))-(u(x)-u(y))}{|x-y|^s},
    \end{multline}
    where the last inequality follows from \eqref{eqPre:DefSolSignIdentity}. Since $u=v$ outside $\Omega$, we can use $\psi=v-u$ as a test function in \eqref{eqPre:DefSolIdentity}, which yields by integrating \eqref{eqPre:EulerLagrangeConvexity} that
    \begin{align*}
        \Phi(v)-\Phi(u)\geq\intd\intd\varphi^\prime\left(\frac{|u(x)-u(y)|}{|x-y|^s}\right)z(x,y)\frac{\psi(x)-\psi(y)}{|x-y|^{d+s}}k(x,y)\dx\dy=0.
    \end{align*}
    In other words, $u$ is a minimizer of $\Phi$ in $\Omega$. The proof is complete. 
\end{proof}

\begin{rem}\label{rem:existence}
    Assume that $\Omega\subseteq\Rd$ is an open and bounded set with Lipschitz boundary. Using the direct method of the calculus of variations (see, e.g., \cite[Theorem 2.1]{Rin26}), one can show that, for all exterior data $u_0\in\V^{s,\varphi}(\Omega)$, there exists a minimizer $u\in\V^{s,\varphi}(\Omega)$ of $\Phi$ in $\Omega$ with $u=u_0$ almost everywhere in $\Rd\setminus\Omega$. In particular, this implies the existence of weak solutions to $\L u=0$ in $\Omega$ with prescribed exterior values. Recall that in the local case, existence in the natural energy space $\sobo^{1,1}(\Omega)$ generally fails for linear growth functionals due to the lack of reflexivity. Instead, one needs to minimize the problem in the space of functions of bounded variation $\BV(\Omega)$. However, in the nonlocal case, the direct method works in the non-reflexive natural energy space $\V^{s,\varphi}(\Omega)$ due to Fatou's lemma and Proposition \ref{propPre:CompactEmbedding}. 
\end{rem}

Let us show that the identity \eqref{eqPre:DefSolSignIdentity} remains true under truncation.

\begin{lemma}\label{lemPre:IdentityTruncations}
    Let $u\colon\Rd\to\R$ be a measurable function, $\alpha\in\R$, and let $z\in\lebe^\infty(\R^{2d})$ satisfy \ref{itemPre:DefSolProp1} and \ref{itemPre:DefSolProp2} in Definition \ref{defPre:Sol}\ref{itemPre:DefSol}. Then, for almost any $x,y\in\Rd$,
    \begin{align}\label{eqPre:IdentityTruncations}
        z(x,y)(v(x)-v(y))=|v(x)-v(y)|,
    \end{align}
    where $v=(u-\alpha)_+$.
\end{lemma}

\begin{proof}
    If $u(x),u(y)>\alpha$, then $v(x)-v(y)=u(x)-u(y)$ and the result follows from \eqref{eqPre:DefSolSignIdentity}. If $u(x),u(y)\leq\alpha$, then both sides of \eqref{eqPre:IdentityTruncations} vanish. By antisymmetry of $z$, it suffices to consider the remaining case $u(y)\leq\alpha<u(x)$. Here, we have $v(x)=u(x)-\alpha>0$ and $v(y)=0$. Moreover, \eqref{eqPre:DefSolSignIdentity} gives that $z(x,y)=1$ and thus,
    \begin{align*}
        z(x,y)(v(x)-v(y))=v(x)=|v(x)-v(y)|.
    \end{align*}
    This completes the proof.
\end{proof}

As usual for integro-differential operators, we can derive a maximum principle.

\begin{lemma}[Weak maximum principle]\label{lemPre:MaximumPrinciple}
    Given a Young function $\varphi$ and some open bounded domain $\Omega\subseteq\Rd$, let $u\in\V^{s,\varphi}(\Omega)$ be a weak solution to $\L u=0$ in $\Omega$. Then
    \begin{align*}
        \|u\|_{\lebe^\infty(\Rd\setminus\Omega)}=\|u\|_{\lebe^\infty(\Rd)},
    \end{align*}
    where both sides of the identity might be infinite.
\end{lemma}

\begin{proof}
    If $u$ is unbounded in $\Rd\setminus\Omega$, the result follows immediately. Now, let us assume that $u\in\lebe^\infty(\Rd\setminus\Omega)$. Since $\Omega$ is bounded, we know that all functions $u-c$ for a constant $c>0$ are weak solutions to the same equation in $\Omega$. Thus, the result follows from applying \cite[Proposition 3.7]{Sal20} to $\|u\|_{\lebe^\infty(\Rd\setminus\Omega)}-u$ and $\|u\|_{\lebe^\infty(\Rd\setminus\Omega)}+u$. In fact, one can perform the proof in \cite{Sal20} without the assumption $p>1$ and strict convexity of $\varphi$ by invoking Lemma \ref{lemPre:IdentityTruncations} instead of using the properties of $\varphi^{\prime\prime}$. The proof is complete. 
\end{proof}

\section{Local boundedness}\label{sec:LocBd}

In this section, we prove that any local weak solution to the homogeneous equation $\L u=0$, with $\L$ as in \eqref{eqPre:Operator}, is locally bounded in the interior of the domain.

During this section, we fix a kernel $k$ with \eqref{eqPre:KernelAssumption} and some Young function $\varphi$ of linear growth. Moreover, we assume that
\begin{align}\label{eqLocBd:AssumptionLinearGrowthInfinity}
    \frac{\varphi^\prime(\infty)}{\varphi(1)}\leq\Lambda.
\end{align}
The normalization $\varphi(1)$ is convenient for the following reason. Without changing the minimizers or the weak solutions to the homogeneous Euler--Lagrange equation, one can multiply $\varphi$ by any positive constant, whence assuming $\varphi(1)=1$ is not a restriction. The following estimates will then depend on $\varphi^\prime(\infty)$, but this quantity is not invariant under multiplication with constants.

The main result will be the following.

\begin{thm}\label{thmLocBd:Result}
    Let $x_0\in\Rd$ and $R>0$. Let $u\in\sobo^{s,\varphi}(\ball_{2R}(x_0))$ be a local weak subsolution to $\L u=0$ in $\ball_{2R}(x_0)$. Then, it holds that
    \begin{align}\label{eqLocBd:Result}
        \sup_{\ball_R(x_0)}\varphi\left(\frac{u_+}{R^s}\right)\leq C\left(\varphi(1)+\fint_{\ball_{2R}(x_0)}\varphi\left(\frac{u_+}{R^s}\right)\dx\right)
    \end{align}
    for some $C=C(d,s,q,\lambda,\Lambda)>0$.
\end{thm}

Let us comment on the above result. First, the estimate is governed by the explicit structure of the Orlicz growth. Since $\varphi$ is of linear growth at infinity, asymptotically it is an $\lebe^1$-$\lebe^\infty$ estimate. We will come back to this at the end of this section. Another important observation is that the estimate \eqref{eqLocBd:Result} does not involve any tail term, i.e., any term that takes into account exterior values of $u$. In fact, this is not surprising because when dealing with fractional $p$-Laplace-type equations, the contribution from the tail is of order $p-1$. More precisely, we ask the solution to satisfy
\begin{align}\label{eqLocBd:TailSpace}
    \intd\frac{|u(x)|^{p-1}}{(1+|x|)^{d+sp}}\dx<\infty,
\end{align}
see, e.g., \cite{Coz17}. Since our equations are close to fractional $1$-Laplace equations in some sense, it is natural to ask for \eqref{eqLocBd:TailSpace} for $p=1$, which is automatically satisfied for any function $u$.

\begin{rem}\label{remLocBd:Tail}
    If one handles contributions from the exterior as in \cite{CKW22,BKO23,BDNS25}, then one can also derive the estimate
    \begin{multline*}
        \sup_{\ball_R(x_0)}\varphi\left(\frac{u_+}{R^s}\right)\leq C\fint_{\ball_{2R}(x_0)}\varphi\left(\frac{u_+}{R^s}\right)\dx \\
        +C\varphi\left((\varphi^\prime)^-\left(\frac{s}{\omega_d}R^s\int_{\Rd\setminus\ball_R(x_0)}\varphi^\prime\left(\frac{u_+(x)}{|x-x_0|^s}\right)\frac{\dx}{|x-x_0|^{d+s}}\right)\right)
    \end{multline*}
    under the assumptions of Theorem \ref{thmLocBd:Result}, where $\omega_d$ denotes the $(d-1)$-dimensional surface measure of the unit sphere $\mathbb{S}^{d-1}$ in $\Rd$, and $(\varphi^\prime)^-\colon[0,\infty)\to[0,\infty]$ is the generalized inverse function of $\varphi^\prime$, i.e., 
    \begin{align*}
        (\varphi^\prime)^-(t)=\inf\set{\tau\geq 0}{\varphi^\prime(\tau)\geq t}.
    \end{align*}
    Note that the constant $s/\omega_d$ ensures that the right-hand side will always be finite. The second term on the right-hand side is a tail term and now, both sides vanish when $u_+$ vanishes. However, as $\varphi^\prime$ is bounded, the tail is finite for any function $u$.
\end{rem}

\begin{ex}
    Let us return to Example \ref{exPre:OneLaplace}. We have seen that any non-decreasing function is a local weak solution to $(-\Delta_1)^su=0$ in $(-1,1)\subseteq\R$, provided it belongs to $\sobo_\loc^{s,1}((-1,1))$. In other words, given a fixed non-decreasing function $u\in\sobo_\loc^{s,1}((-1,1))$ on $(-1,1)$, taking values in $[-1,1]$, we can choose any exterior data $u_0\colon\R\setminus(-1,1)\to\R$ with $u_0(-1)=-1$, $u_0(1)=1$, and the necessary monotonicity. Then the extension $u=u_0$ outside $(-1,1)$ will solve the equation weakly. Thus, we can make the exterior data arbitrarily large without affecting interior $\lebe^\infty$-bounds. This example illustrates why the local boundedness estimate \eqref{eqLocBd:Result} can hold independently of the size of the exterior data.
\end{ex}

The proof uses De Giorgi's iteration. We start with the classical energy estimates that are needed for the iteration. See also \cite{Sch26,BKO23,CKW22} for similar estimates in the case of $\mathcal{N}$-functions. We present the full proof because on the one hand, we want to emphasize that it relies only on Young's inequality in the form of Lemma \ref{lemPre:YoungInequality}, which is always available in the linear growth case as we have seen before. On the other hand, in contrast to the superlinear cases, we will handle tail contributions, which  arise naturally in the weak formulation of the equation, substantially differently. We exploit linear growth at infinity of $\varphi$ in order to bound all those tail contributions by a uniform constant.

We now follow De Giorgi's approach and adapt it to our specific setting. The general idea is to combine the following Caccioppoli inequality with a Sobolev-type inequality, provided by Theorem \ref{thmLocBd:SobolevPoincare}, which improves the integrability of admissible functions. The resulting inequality \eqref{eqLocBd:GeneralInequality} will be iterated and De Giorgi's fast convergence lemma yields the estimate \eqref{eqLocBd:Result}. We start by proving the Caccioppoli inequality.

\begin{lemma}[Caccioppoli inequality]\label{lemLocBd:Caccioppoli}
    Let $\Omega\subseteq\Rd$ be some open set and let $u\in\sobo^{s,\varphi}(\Omega)$ be a local weak subsolution to $\L u=0$ in $\Omega$. For $\alpha\geq 0$, define $v=(u-\alpha)_+$. Then, for any $\eta\in\hold_c^\infty(\Omega)$ with $0\leq\eta\leq 1$, it holds that
    \begin{multline*}
        \int_\Omega\int_\Omega\varphi\left(\frac{|v(x)-v(y)|}{|x-y|^s}\right)\max\{\eta^q(x),\eta^q(y)\}\frac{\dx\dy}{|x-y|^d} \\
        \leq C\int_\Omega\int_\Omega\varphi\left(\frac{|\eta(x)-\eta(y)|}{|x-y|^s}\max\{v(x),v(y)\}\right)\frac{\dx\dy}{|x-y|^d}+\frac{C\varphi^\prime(\infty)}{\dist(\supp\eta,\partial\Omega)^s}\int_\Omega v(x)\eta^q(x)\dx
    \end{multline*}
    for some $C=C(d,s,q,\lambda,\Lambda)>0$.
\end{lemma}

\begin{proof}
    Let us denote $\rho=\dist(\supp\eta,\partial\Omega)$. We will use the product rule
    \begin{align}\label{eqLocBd:CaccioppoliProductRule}
        f(x)g(x)-f(y)g(y)=(f(x)-f(y))\frac{g(x)+g(y)}{2}+(g(x)-g(y))\frac{f(x)+f(y)}{2}.
    \end{align}
    Let $z\in\lebe^\infty(\R^{2d})$ be the quantity from Definition \ref{defPre:Sol}\ref{itemPre:DefSol}. Using $\psi=v\eta^q$ as a test function in \eqref{eqPre:DefSubSol} gives
    \begin{align}
        0&\geq \intd\intd\varphi^\prime\left(\frac{|u(x)-u(y)|}{|x-y|^s}\right)z(x,y)\frac{v(x)\eta^q(x)-v(y)\eta^q(y)}{|x-y|^{d+s}}k(x,y)\dx\dy \nonumber \\
        &=\int_\Omega\int_\Omega\varphi^\prime\left(\frac{|u(x)-u(y)|}{|x-y|^s}\right)z(x,y)\frac{v(x)\eta^q(x)-v(y)\eta^q(y)}{|x-y|^{d+s}}k(x,y)\dx\dy \nonumber \\
        &\quad +2\int_{\Rd\setminus\Omega}\int_\Omega\varphi^\prime\left(\frac{|u(x)-u(y)|}{|x-y|^s}\right)z(x,y)\frac{v(x)\eta^q(x)}{|x-y|^{d+s}}k(x,y)\dx\dy \nonumber \\
        &\eqqcolon I+II. \label{eqLocBd:CaccioppoliTestEquation}
    \end{align}
    Let us focus on the first term, $I$, on the right-hand side. Fix some $x,y\in\Omega$ with $x\neq y$. We claim that
    \begin{multline}\label{eqLocBd:CaccioppoliFromVToU}
        \varphi^\prime\left(\frac{|u(x)-u(y)|}{|x-y|^s}\right)z(x,y)(v(x)\eta^q(x)-v(y)\eta^q(y)) \\
        \geq\varphi^\prime\left(\frac{|v(x)-v(y)|}{|x-y|^s}\right)z(x,y)(v(x)\eta^q(x)-v(y)\eta^q(y)).
    \end{multline}
    If $u(x),u(y)>\alpha$, then $u(x)-u(y)=v(x)-v(y)$ and \eqref{eqLocBd:CaccioppoliFromVToU} holds with equality. Similarly, when $u(x),u(y)\leq\alpha$, both sides of \eqref{eqLocBd:CaccioppoliFromVToU} vanish. Finally, it suffices to consider the case where $u(y)\leq\alpha<u(x)$. Then $v(x)=u(x)-\alpha>0$, $v(y)=0$, and $z(x,y)=1$ by \eqref{eqPre:DefSolSignIdentity}. Therefore,
    \begin{align*}
        \varphi^\prime\left(\frac{u(x)-u(y)}{|x-y|^s}\right)\geq\varphi^\prime\left(\frac{u(x)-\alpha}{|x-y|^s}\right)=\varphi^\prime\left(\frac{v(x)-v(y)}{|x-y|^s}\right)
    \end{align*}
    and
    \begin{multline*}
        \varphi^\prime\left(\frac{|u(x)-u(y)|}{|x-y|^s}\right)z(x,y)(v(x)\eta^q(x)-v(y)\eta^q(y))=\varphi^\prime\left(\frac{u(x)-u(y)}{|x-y|^s}\right)v(x)\eta^q(x) \\
        \geq\varphi^\prime\left(\frac{v(x)-v(y)}{|x-y|^s}\right)v(x)\eta^q(x)=\varphi^\prime\left(\frac{|v(x)-v(y)|}{|x-y|^s}\right)z(x,y)(v(x)\eta^q(x)-v(y)\eta^q(y)),
    \end{multline*}
    which proves \eqref{eqLocBd:CaccioppoliFromVToU} in any case. Hence, \eqref{eqLocBd:CaccioppoliFromVToU} and \eqref{eqLocBd:CaccioppoliProductRule} imply that
    \begin{align}
        I&\geq\int_\Omega\int_\Omega\varphi^\prime\left(\frac{|v(x)-v(y)|}{|x-y|^s}\right)z(x,y)\frac{v(x)\eta^q(x)-v(y)\eta^q(y)}{|x-y|^{d+s}}k(x,y)\dx\dy \nonumber \\
        &=\int_\Omega\int_\Omega\varphi^\prime\left(\frac{|v(x)-v(y)|}{|x-y|^s}\right)z(x,y)\frac{v(x)-v(y)}{|x-y|^s}\frac{\eta^q(x)+\eta^q(y)}{2}\frac{k(x,y)}{|x-y|^d}\dx\dy \nonumber \\
        &\quad +\int_\Omega\int_\Omega\varphi^\prime\left(\frac{|v(x)-v(y)|}{|x-y|^s}\right)z(x,y)\frac{\eta^q(x)-\eta^q(y)}{|x-y|^s}\frac{v(x)+v(y)}{2}\frac{k(x,y)}{|x-y|^d}\dx\dy \nonumber \\
        &\eqqcolon I_1+I_2. \label{eqLocBd:CaccioppoliSplitI}
    \end{align}
    For the integral $I_1$, we will use Lemma \ref{lemPre:IdentityTruncations} as well as \eqref{eqPre:OrliczGrowth} and \eqref{eqPre:KernelAssumption} to obtain
    \begin{align}
        I_1&=\int_\Omega\int_\Omega \varphi^\prime\left(\frac{|v(x)-v(y)|}{|x-y|^s}\right)\frac{|v(x)-v(y)|}{|x-y|^s}\frac{\eta^q(x)+\eta^q(y)}{2}\frac{k(x,y)}{|x-y|^d}\dx\dy \nonumber \\
        &\geq\lambda\int_\Omega\int_\Omega \varphi\left(\frac{|v(x)-v(y)|}{|x-y|^s}\right)\frac{\eta^q(x)+\eta^q(y)}{2}\frac{\dx\dy}{|x-y|^d}.\label{eqLocBd:CaccioppoliLowerBound}
    \end{align}
    For $I_2$, let us first note that the mean value theorem and the fact that $\eta\leq 1$ give that
    \begin{align*}
        |\eta^q(x)-\eta^q(y)|\leq q\max\{\eta^q(x),\eta^q(y)\}^\frac{q-1}{q}|\eta(x)-\eta(y)|\leq 2q\left(\frac{\eta^q(x)+\eta^q(y)}{2}\right)^\frac{q-1}{q}|\eta(x)-\eta(y)|.
    \end{align*}
    Hence, using $\|z\|_{\lebe^\infty(\R^{2d})}\leq 1$, we get
    \begin{align*}
        &-I_2\leq q\Lambda\int_\Omega\int_\Omega\varphi^\prime\left(\frac{|v(x)-v(y)|}{|x-y|^s}\right)\left(\frac{\eta^q(x)+\eta^q(y)}{2}\right)^\frac{q-1}{q}\frac{|\eta(x)-\eta(y)|}{|x-y|^s}(v(x)+v(y))\frac{\dx\dy}{|x-y|^d}.
    \end{align*}
    Now we will apply Lemma \ref{lemPre:YoungInequality} in the following form. For $\varepsilon\in(0,1]$, we have
    \begin{multline*}
        \varphi^\prime\left(\frac{|v(x)-v(y)|}{|x-y|^s}\right)\left(\frac{\eta^q(x)+\eta^q(y)}{2}\right)^\frac{q-1}{q}\frac{|\eta(x)-\eta(y)|}{|x-y|^s}(v(x)+v(y)) \\
        \leq\varepsilon(q-1)\varphi\left(\frac{|v(x)-v(y)|}{|x-y|^s}\right)\frac{\eta^q(x)+\eta^q(y)}{2}+\varepsilon^{-q}\varphi\left(\frac{|\eta(x)-\eta(y)|}{|x-y|^s}(v(x)+v(y))\right),
    \end{multline*}
    where we used that $0\leq\eta\leq 1$. In order to absorb the first term into $I_1$, we choose
    \begin{align*}
        \varepsilon=\min\left\{\frac{\lambda}{2q(q-1)\Lambda},1\right\}\in(0,1]
    \end{align*}
    such that
    \begin{align}
        -I_2&\leq\frac{\lambda}{2}\int_\Omega\int_\Omega\varphi\left(\frac{|v(x)-v(y)|}{|x-y|^s}\right)\frac{\eta^q(x)+\eta^q(y)}{2}\frac{\dx\dy}{|x-y|^d} \nonumber \\
        &\quad +C\int_\Omega\int_\Omega \varphi\left(\frac{|\eta(x)-\eta(y)|}{|x-y|^s}(v(x)+v(y))\right)\frac{\dx\dy}{|x-y|^d} \nonumber \\
        &\leq\frac{I_1}{2}+C\int_\Omega\int_\Omega \varphi\left(\frac{|\eta(x)-\eta(y)|}{|x-y|^s}\frac{v(x)+v(y)}{2}\right)\frac{\dx\dy}{|x-y|^d}. \label{eqLocBd:CaccioppoliAbsorption}
    \end{align}
    For the integral $II$, we will just use the fact that $\varphi$ is Lipschitz continuous and obtain
    \begin{align} \label{eqLocBd:CaccioppoliTailEstimate}
        -II\leq 2\Lambda\varphi^\prime(\infty)\int_{\Omega^c}\int_{\supp\eta}v(x)\eta^q(x)\frac{\dx\dy}{|x-y|^{d+s}}\leq\frac{C\varphi^\prime(\infty)}{\rho^s}\int_\Omega v(x)\eta^q(x)\dx.
    \end{align}
    Now we combine all of the above estimates \eqref{eqLocBd:CaccioppoliTestEquation}, \eqref{eqLocBd:CaccioppoliSplitI}, \eqref{eqLocBd:CaccioppoliLowerBound}, \eqref{eqLocBd:CaccioppoliAbsorption}, and \eqref{eqLocBd:CaccioppoliTailEstimate}, which will lead to
    \begin{align}
        0&\geq I_1+I_2+II \nonumber \\
        &\geq I_1-\frac{I_1}{2}-C\int_\Omega\int_\Omega \varphi\left(\frac{|\eta(x)-\eta(y)|}{|x-y|^s}\frac{v(x)+v(y)}{2}\right)\frac{\dx\dy}{|x-y|^d}-\frac{C\varphi^\prime(\infty)}{\rho^s}\int_\Omega v(x)\eta^q(x)\dx \nonumber \\
        &\geq\frac{\lambda}{2}\int_\Omega\int_\Omega \varphi\left(\frac{|v(x)-v(y)|}{|x-y|^s}\right)\frac{\eta^q(x)+\eta^q(y)}{2}\frac{\dx\dy}{|x-y|^d} \nonumber \\
        &\quad -C\int_\Omega\int_\Omega \varphi\left(\frac{|\eta(x)-\eta(y)|}{|x-y|^s}\frac{v(x)+v(y)}{2}\right)\frac{\dx\dy}{|x-y|^d}-\frac{C\varphi^\prime(\infty)}{\rho^s}\int_\Omega v(x)\eta^q(x)\dx. \label{eqLocBd:CaccioppoliFinalEstimate}
    \end{align}
    Hence, we can rearrange \eqref{eqLocBd:CaccioppoliFinalEstimate} to obtain
    \begin{multline*}
        \int_\Omega\int_\Omega \varphi\left(\frac{|v(x)-v(y)|}{|x-y|^s}\right)\frac{\eta^q(x)+\eta^q(y)}{2}\frac{\dx\dy}{|x-y|^d} \\
        \leq C\int_\Omega\int_\Omega \varphi\left(\frac{|\eta(x)-\eta(y)|}{|x-y|^s}\frac{v(x)+v(y)}{2}\right)\frac{\dx\dy}{|x-y|^d}+\frac{C\varphi^\prime(\infty)}{\rho^s}\int_\Omega v(x)\eta^q(x)\dx.
    \end{multline*}
    Since $\max\{\eta^q(x),\eta^q(y)\}\leq\eta^q(x)+\eta^q(y)$ and $\frac{v(x)+v(y)}{2}\leq\max\{v(x),v(y)\}$, we arrive at the desired estimate. The proof is complete. 
\end{proof}

The same result holds true for $v=(u-\alpha)_-$ when $u$ is a local weak supersolution.

As already mentioned, we also need some integrability gain of the solution, which is usually given by Sobolev inequalities. Unfortunately, Sobolev inequalities on the full space $\Rd$ are not available in modular form in the Orlicz case. One can derive them for the Luxemburg norms, see, e.g., \cite{FS19}. However, together with the Poincar\'{e} inequality, one can indeed prove Sobolev inequalities in modular form on bounded domains.

\begin{thm}[Sobolev--Poincar\'{e} inequality]\label{thmLocBd:SobolevPoincare}
    There exists some $\theta=\theta(d,s)>1$ such that, for any ball $\ball_R(x_0)\subseteq\Rd$ and any $u\in\sobo^{s,\varphi}(\ball_R(x_0))$,
    \begin{align*}
        \fint_{\ball_R(x_0)}\varphi^\theta\left(\frac{|u(x)-(u)_{\ball_R(x_0)}|}{R^s}\right)\dx\leq C\left(\fint_{\ball_R(x_0)}\int_{\ball_R(x_0)}\varphi\left(\frac{|u(x)-u(y)|}{|x-y|^s}\right)\frac{\dx\dy}{|x-y|^d}\right)^\theta
    \end{align*}
    for some $C=C(d,s,q)>0$.
\end{thm}

\begin{proof}
    The proof follows the lines of \cite[Lemma A.2]{BDNS25}. Note that it only uses Young's inequality in the form of Lemma \ref{lemPre:YoungInequality} for $\varepsilon=\delta=1$. Then one can choose $\alpha=s/2$ and will obtain the desired result for $\theta=d/(d-s/2)>1$; this completes the proof. 
\end{proof}

\begin{cor}\label{corLocBd:SobolevPoincare}
    There exists some $\theta=\theta(d,s)>1$ such that, for any ball $\ball_R(x_0)\subseteq\Rd$ and any $u\in\sobo^{s,\varphi}(\ball_R(x_0))$,
    \begin{align*}
        \fint_{\ball_R(x_0)}\varphi^\theta\left(\frac{|u|}{R^s}\right)\dx\leq C\left(\fint_{\ball_R(x_0)}\int_{\ball_R(x_0)}\varphi\left(\frac{|u(x)-u(y)|}{|x-y|^s}\right)\frac{\dx\dy}{|x-y|^d}+\fint_{\ball_R(x_0)}\varphi\left(\frac{|u|}{R^s}\right)\dx\right)^\theta
    \end{align*}
    for some $C=C(d,s,q)>0$.
\end{cor}

\begin{proof}
    Using \eqref{eqPre:YoungProperty3}, we can write
    \begin{align*}
        \fint_{\ball_R(x_0)}\varphi^\theta\left(\frac{|u|}{R^s}\right)\dx&\leq C\fint_{\ball_R(x_0)}\varphi^\theta\left(\frac{|u-(u)_{\ball_R(x_0)}|}{R^s}\right)\dx+C\varphi^\theta\left(\frac{|(u)_{\ball_R(x_0)}|}{R^s}\right).
    \end{align*}
    The second term can be estimated using Jensen's inequality, i.e., 
    \begin{align*}
        \varphi^\theta\left(\frac{|(u)_{\ball_R(x_0)}|}{R^s}\right)&\leq\varphi^\theta\left(\fint_{\ball_R(x_0)}\frac{|u|}{R^s}\dx\right)\leq\left(\fint_{\ball_R(x_0)}\varphi\left(\frac{|u|}{R^s}\right)\dx\right)^\theta.
    \end{align*}
    The result then follows from Theorem \ref{thmLocBd:SobolevPoincare}.
\end{proof}

In order to prove the local boundedness result, we will use the following well-known fast convergence lemma.

\begin{lemma}[{\cite[Lemma 7.1]{Giu03}}]\label{lemLocBd:DeGiorgiFastConvergence}
    Let $\{A_i\}_{i=0}^\infty$ be a sequence of nonnegative reals, $\overline{C},t>0$, and $\beta>1$. If
    \begin{align*}
        A_{i+1}\leq\overline{C}\beta^iA_i^{1+t} \enspace\text{for all}\  i\geq 0 \and A_0\leq\overline{C}^{-1/t}\beta^{-1/t^2},
    \end{align*}
    then $A_i\to 0$ as $i\to\infty$.
\end{lemma}

\begin{proof}[Proof of Theorem \ref{thmLocBd:Result}]
    Since $\varphi(1)>0$, we can assume without loss of generality that $\varphi(1)=1$. Fix some $R\leq\rho<r\leq2R$ and $0\leq\alpha<\beta$. Define functions
    \begin{align*}
        v\coloneqq (u-\alpha)_+, \quad w\coloneqq \left(u-\frac{\alpha+\beta}{2}\right)_+ \and \tilde{v}\coloneqq (u-\beta)_+.
    \end{align*}
    Moreover, let $\eta\in\hold_c^\infty(\Rd)$ be some cutoff function with
    \begin{align*}
        \indicator_{\ball_\rho(x_0)}\leq\eta\leq \indicator_{\ball_{(r+\rho)/2}(x_0)} \and |\nabla\eta|\leq\frac{C}{r-\rho}.
    \end{align*}
    By Lemma \ref{lemLocBd:Caccioppoli} and \eqref{eqLocBd:AssumptionLinearGrowthInfinity}, we have
    \begin{multline*}
        I\coloneqq\fint_{\ball_r(x_0)}\int_{\ball_r(x_0)} \varphi\left(\frac{|w(x)\eta^q(x)-w(y)\eta^q(y)|}{|x-y|^s}\right)\frac{\dx\dy}{|x-y|^d} \\
        \leq C\fint_{\ball_r(x_0)}\int_{\ball_r(x_0)}\varphi\left(\frac{|\eta(x)-\eta(y)|}{|x-y|^s}\max\{w(x),w(y)\}\right)\frac{\dx\dy}{|x-y|^d} \\
        +\frac{C}{\dist(\supp\eta,\partial \ball_r(x_0))^s}\fint_{\ball_r(x_0)} w(x)\eta^q(x)\dx\eqqcolon II+III.
    \end{multline*}
    Let us estimate the term $II$. First, by the regularity of $\eta$ and \eqref{eqPre:YoungProperty1}, we can estimate
    \begin{align}
        II&\leq C\fint_{\ball_r(x_0)}\int_{\ball_r(x_0)}\varphi\left(\frac{\|\nabla\eta\|_{\lebe^\infty}|x-y|}{|x-y|^s}\max\{w(x),w(y)\}\right)\frac{\dx\dy}{|x-y|^d} \nonumber \\
        &\leq C\fint_{\ball_r(x_0)}\int_{\ball_r(x_0)}\varphi\left(\frac{|x-y|^{1-s}}{r-\rho}\max\{w(x),w(y)\}\right)\frac{\dx\dy}{|x-y|^d} \nonumber \\
        &=C\fint_{\ball_r(x_0)}\int_{\ball_r(x_0)}\varphi\left(2^{1-s}\frac{r}{r-\rho}\frac{\max\{w(x),w(y)\}}{r^s}\left(\frac{|x-y|}{2r}\right)^{1-s}\right)\frac{\dx\dy}{|x-y|^d} \nonumber \\
        &\leq C\left(\frac{r}{r-\rho}\right)^q\fint_{\ball_r(x_0)}\int_{\ball_r(x_0)}\varphi\left(\frac{\max\{w(x),w(y)\}}{r^s}\right)\left(\frac{|x-y|}{r}\right)^{1-s}\frac{\dx\dy}{|x-y|^d} \nonumber \\
        &\leq C\left(\frac{r}{r-\rho}\right)^q\fint_{\ball_r(x_0)}\varphi\left(\frac{w}{r^s}\right)\dx. \label{eqLocBd:Cac_II}
    \end{align}
    For the term $III$, note that
    \begin{align*}
        \dist(\supp\eta,\partial \ball_r(x_0))^s\geq\dist(\ball_{(r+\rho)/2}(x_0),\partial \ball_r(x_0))^s=\left(\frac{r-\rho}{2}\right)^s.
    \end{align*}
    Moreover, \eqref{eqPre:OrliczGrowth} gives that
    \begin{align*}
        \varphi\left(\frac{v(x)}{r^s}\right)\geq\frac{1}{q}\varphi^\prime\left(\frac{v(x)}{r^s}\right)\frac{v(x)}{r^s}\geq c\varphi^\prime\left(\frac{\beta-\alpha}{r^s}\right)\frac{w(x)}{r^s}
    \end{align*}
    such that
    \begin{align*}
        \fint_{\ball_r(x_0)}w(x)\eta^q(x)\dx&\leq r^s\fint_{\ball_r(x_0)}\frac{w}{r^s}\dx\leq C\frac{r^s}{\varphi^\prime\left(\frac{\beta-\alpha}{r^s}\right)}\fint_{\ball_r(x_0)}\varphi\left(\frac{v}{r^s}\right)\dx.
    \end{align*}
    Thus, we find that
    \begin{align}\label{eqLocBd:Cac_III}
        III\leq C\left(\frac{r}{r-\rho}\right)^s\frac{1}{\varphi^\prime\left(\frac{\beta-\alpha}{r^s}\right)}\fint_{\ball_r(x_0)}\varphi\left(\frac{v}{r^s}\right)\dx.
    \end{align}
    On the other hand, Corollary \ref{corLocBd:SobolevPoincare} implies that
    \begin{align}\label{eqLocBd:Cac_SP}
        \left(\left(\frac{\rho}{r}\right)^d\fint_{\ball_\rho(x_0)}\varphi^\theta\left(\frac{w}{r^s}\right)\dx\right)^\frac{1}{\theta}\leq\left(\fint_{\ball_r(x_0)}\varphi^\theta\left(\frac{w\eta^q}{r^s}\right)\dx\right)^\frac{1}{\theta}\leq C\left(I+\fint_{\ball_r(x_0)}\varphi\left(\frac{v}{r^s}\right)\dx\right),
    \end{align}
    where we also used that $\eta\equiv 1$ on $\ball_\rho(x_0)$, $0\leq\eta\leq 1$ on $\Rd$, and $w\leq v$. Let us estimate the left-hand side of \eqref{eqLocBd:Cac_SP} from below. First, note that
    \begin{align*}
        \varphi^\theta\left(\frac{w(x)}{a}\right)\geq c\varphi^{\theta-1}\left(\frac{\beta-\alpha}{a}\right)\varphi\left(\frac{\tilde{v}(x)}{a}\right) \quad\text{for all}\ a>0.
    \end{align*}
    Hence,
    \begin{align*}
        \left(\frac{\rho}{r}\right)^d\fint_{\ball_\rho(x_0)} \varphi^\theta\left(\frac{w}{r^s}\right)\dx\geq c\left(\frac{\rho}{r}\right)^d\varphi^{\theta-1}\left(\frac{\beta-\alpha}{r^s}\right)\fint_{\ball_\rho(x_0)}\varphi\left(\frac{\tilde{v}}{r^s}\right)\dx.
    \end{align*}
    Using the fact that $R\leq\rho<r\leq 2R$, we can combine the estimates \eqref{eqLocBd:Cac_II}, \eqref{eqLocBd:Cac_III}, and \eqref{eqLocBd:Cac_SP} to obtain
    \begin{multline}\label{eqLocBd:GeneralInequality}
         \fint_{\ball_\rho(x_0)}\varphi\left(\frac{\tilde{v}}{R^s}\right)\dx \\
         \leq C\varphi^{1-\theta}\left(\frac{\beta-\alpha}{R^s}\right)\left(\left(\frac{R}{r-\rho}\right)^q+\left(\frac{R}{r-\rho}\right)^s\frac{1}{\varphi^\prime\left(\frac{\beta-\alpha}{R^s}\right)}+1\right)^\theta\left(\fint_{\ball_r(x_0)}\varphi\left(\frac{v}{R^s}\right)\dx\right)^\theta.
    \end{multline}
    We will now iterate this inequality with different radii and different levels $\alpha$ and $\beta$. Given $\alpha_\infty>0$ and $k\geq 0$, define
    \begin{align*}
        \alpha_k\coloneqq \left(1-\frac{1}{2^k}\right)\alpha_\infty \and r_k\coloneqq \left(1+\frac{1}{2^k}\right)R
    \end{align*} 
    and also
    \begin{align*}
        v_k\coloneqq (u-\alpha_k)_+ \and A_k\coloneqq\fint_{\ball_{r_k}(x_0)}\varphi\left(\frac{v_k}{R^s}\right)\dx.
    \end{align*}
    As $k\to\infty$, we get $\alpha_k\nearrow\alpha_\infty$ and $r_k\searrow R$. Let us apply \eqref{eqLocBd:GeneralInequality} to each $k$, that is,
    \begin{align*}
        A_{k+1}\leq C\varphi^{1-\theta}\left(\frac{\alpha_\infty}{2^{k+1}R^s}\right)\left(2^{(k+1)q}+\frac{2^{(k+1)s}}{\varphi^\prime\left(\frac{\alpha_\infty}{2^{k+1}R^s}\right)}+1\right)^\theta A_k^\theta,
    \end{align*}
    where we have used that
    \begin{align*}
        \alpha_{k+1}-\alpha_k=\frac{\alpha_\infty}{2^{k+1}} \and r_k-r_{k+1}=\frac{R}{2^{k+1}}.
    \end{align*}
    Therefore, by \eqref{eqPre:YoungProperty1},
    \begin{align*}
        \frac{A_{k+1}}{\varphi\left(\frac{\alpha_\infty}{R^s}\right)}&\leq C\cdot 2^{k\gamma}\left(1+\frac{1}{\varphi^\prime\left(\frac{\alpha_\infty}{2^{k+1}R^s}\right)}\right)^\theta\left(\frac{A_k}{\varphi\left(\frac{\alpha_\infty}{R^s}\right)}\right)^\theta
    \end{align*}
    for some $\gamma=\gamma(d,s,q)>0$. Choosing $\alpha_\infty\geq R^s$ yields
    \begin{align*}
        \varphi^\prime\left(\frac{\alpha_\infty}{2^{k+1}R^s}\right)\geq\varphi^\prime(2^{-k-1})\geq\frac{\varphi(2^{-k-1})}{2^{-k-1}}\geq\frac{2^{(-k-1)q}}{2^{-k-1}}=2^{(k+1)(1-q)}
    \end{align*}
    using \eqref{eqPre:OrliczGrowth}, \eqref{eqPre:YoungProperty1}, and the normalization $\varphi(1)=1$. We arrive at
    \begin{align*}
        \frac{A_{k+1}}{\varphi\left(\frac{\alpha_\infty}{R^s}\right)}&\leq\overline{C}\cdot 2^{k\gamma}\left(\frac{A_k}{\varphi\left(\frac{\alpha_\infty}{R^s}\right)}\right)^\theta,
    \end{align*}
    for some $\overline{C}=\overline{C}(d,s,q,\lambda,\Lambda)>1$. We want to apply Lemma \ref{lemLocBd:DeGiorgiFastConvergence} to $A_k/\varphi(\alpha_\infty/R^s)$. In order to satisfy the initial condition, we need that
    \begin{align*}
        \frac{A_0}{\varphi\left(\frac{\alpha_\infty}{R^s}\right)}\leq\overline{C}^{-\frac{1}{\theta-1}}\cdot 2^{-\frac{\gamma}{(\theta-1)^2}}, \enspace\text{or equivalently,}\enspace \alpha_\infty\geq R^s\varphi^{-1}\left(\overline{C}^\frac{1}{\theta-1}\cdot 2^\frac{\gamma}{(\theta-1)^2}A_0\right).
    \end{align*}
    Hence, choosing
    \begin{align*}
        \alpha_\infty=R^s+\overline{C}^\frac{1}{\theta-1}\cdot 2^\frac{\gamma}{(\theta-1)^2}R^s\varphi^{-1}(A_0)
    \end{align*}
    yields 
    \begin{align*}
        \alpha_\infty\geq\overline{C}^\frac{1}{\theta-1}\cdot 2^\frac{\gamma}{(\theta-1)^2}R^s\varphi^{-1}(A_0)\geq R^s\varphi^{-1}\left(\overline{C}^\frac{1}{\theta-1}\cdot 2^\frac{\gamma}{(\theta-1)^2}A_0\right),
    \end{align*}
    since $\varphi^{-1}$ is concave with $\varphi^{-1}(0)=0$. Thus, we obtain $A_k\to 0$ as $k\to\infty$ by Lemma \ref{lemLocBd:DeGiorgiFastConvergence}, i.e., 
    \begin{align*}
        \sup_{\ball_R(x_0)}\varphi\left(\frac{u_+}{R^s}\right)&\leq \varphi\left(\frac{\alpha_\infty}{R^s}\right)=\varphi\left(\frac{R^s+CR^s\varphi^{-1}(A_0)}{R^s}\right) \\
        &\leq C\varphi(1)+C\varphi(\varphi^{-1}(A_0))\leq C\left(1+\fint_{\ball_{2R}(x_0)}\varphi\left(\frac{u_+}{R^s}\right)\dx\right),
    \end{align*}
    and the proof is complete. 
\end{proof}

By applying Theorem \ref{thmLocBd:Result} to $u$ and $-u$, we obtain the following $\lebe_\loc^\infty$-estimate for weak solutions. 

\begin{cor}\label{corLocBd:Result}
    Let $u\in\sobo_\loc^{s,\varphi}(\Omega)$ be a local weak solution to $\L u=0$ in $\Omega$. Then, for any ball $\ball_{2R}(x_0)\Subset\Omega$, it holds that
    \begin{align}\label{eqLocBd:ResultCor}
        \|u\|_{\lebe^\infty(\ball_R(x_0))}\leq C\left(R^s+\fint_{\ball_{2R}(x_0)}|u(x)|\dx\right)
    \end{align}
    for some $C=C(d,s,q,\lambda,\Lambda)>0$.
\end{cor}

\begin{proof}
    Since $-u$ is also a local weak subsolution, we may use Theorem \ref{thmLocBd:Result} for $u$ and $-u$ in order to get
    \begin{align*}
        \sup_{\ball_R(x_0)}\varphi\left(\frac{|u|}{R^s}\right)\leq C\left(\varphi(1)+\fint_{\ball_{2R}(x_0)}\varphi\left(\frac{|u(x)|}{R^s}\right)\dx\right).
    \end{align*}    
    Since $\varphi$ is strictly increasing, and we must have $\lim_{t\to\infty}\varphi(t)=\infty$ in order to satisfy \eqref{eqPre:OrliczGrowth}, we can take the inverse of $\varphi$ on both sides, which yields
    \begin{align}\label{eqLocBd:InverseResult}
        \sup_{\ball_R(x_0)}|u|\leq CR^s\left(1+\varphi^{-1}\left(\fint_{\ball_{2R}(x_0)}\varphi\left(\frac{|u(x)|}{R^s}\right)\dx\right)\right)
    \end{align}
    by using also \eqref{eqPre:YoungProperty3}. In order to estimate the second term further, we use that \begin{align*}
        \varphi(t)\leq\varphi^\prime(t)t\leq\varphi^\prime(\infty)t,
    \end{align*}
    which follows from \eqref{eqPre:OrliczGrowth} and Lemma \ref{lemPre:IdentityLinearGrowth}. On the other hand, we know from \eqref{eqPre:CompactEmbeddingTrivialEstimate} and \eqref{eqPre:YoungProperty3} that
    \begin{align*}
        \varphi^{-1}(t)\leq C\varphi^{-1}(1)+C\varphi^{-1}\left(\frac{\varphi(t)}{\varphi(1)}\right)
    \end{align*}
    for any $t\geq 0$. Since dividing $\varphi$ by a constant does not change minimizers or local weak solutions, we may just assume that $\varphi(1)=1$ as before, i.e., $\varphi^{-1}(t)\leq C+Ct$ for any $t\geq 0$ and some constant $C=C(q)>0$. Hence, the result follows by applying the previous two observations to \eqref{eqLocBd:InverseResult}.
\end{proof}

\begin{rem}
    In fact, the additive contribution of $R^s$ gets smaller when we want to derive an estimate on $\ball_r(x_0)$, where the equation holds in $\ball_R(x_0)$, and when $r$ is close to $R$. More precisely, given $0<r<R$ and a local weak solution $u\in\sobo^{s,\varphi}(\ball_R(x_0))$ to $\L u=0$ in $\ball_R(x_0)$, one obtains
    \begin{align*}
        \|u\|_{\lebe^\infty(\ball_r(x_0))}\leq C\left((R-r)^s+\frac{1}{(R-r)^d}\int_{\ball_R(x_0)}|u(x)|\dx\right)
    \end{align*}
    for some universal constant $C>0$. This can be seen by a standard covering procedure.
\end{rem}

\begin{proof}[Proof of Theorem \ref{thmIntro:LocBd}]
    The corresponding result for minimizers now follows from Proposition \ref{propPre:EulerLagrange} and Corollary \ref{corLocBd:Result}.
\end{proof}

\section{Higher Hölder regularity}\label{sec:Hoelder}

In this section, we will heavily exploit the local boundedness result in order to obtain regularity of solutions. It is well known that regularity fails in general for the fractional $1$-Laplace operator. For instance, we could choose discontinuous functions as solutions in Example \ref{exPre:OneLaplace}. Hence, we need to impose more structural assumptions on $\varphi$ in order to deduce regularity. Moreover, we want to differentiate the equation in order to obtain a linearization. For that, we assume that the kernel is translation-invariant.

During this section, we assume that $k$ satisfies \eqref{eqPre:KernelAssumption} and $k(x,y)=k(x-y)$. Moreover, we assume that $\varphi\in\hold^2([0,\infty))$ is a Young function with linear growth at infinity that is $\mu$-elliptic for some $\mu\in(1,2)$, that is, there exist $0<\lambda\leq\Lambda<\infty$ such that
\begin{align}\label{eqHigherHoelder:Ellipticity}
    \frac{\varphi^{\prime\prime}(t)}{\varphi(1)}\geq\frac{\lambda}{(1+t^2)^\frac{\mu}{2}}
\end{align}
for any $t\geq 0$. As in \eqref{eqLocBd:AssumptionLinearGrowthInfinity}, it is natural to normalize the lower $\mu$-ellipticity bound in \eqref{eq:muellipticitymain} by dividing by $\varphi(1)$. We also retain the assumption \eqref{eqLocBd:AssumptionLinearGrowthInfinity} and assume additionally that $\varphi$ grows superlinearly at zero, i.e., 
\begin{align*}
    \lim_{t\to 0}\frac{\varphi(t)}{t}=0.
\end{align*}
As a consequence, we obtain that $\varphi^\prime(0)=0$ by \eqref{eqPre:OrliczGrowth}. Under this assumption, it is convenient to use the notation
\begin{align}\label{eqHigherHoelder:DefinitionA}
    A(t)=\begin{cases}
        \varphi^\prime(|t|)\frac{t}{|t|}, &\ \text{if}\ t\neq 0, \\
        0, &\ \text{if}\ t=0,
    \end{cases}
\end{align}
for $t\in\R$. 

For convenience, we also assume throughout this section that $\Lambda$ is chosen so large that
\begin{align}\label{eq:LambdissimoChoose}
    \frac{\varphi^{\prime\prime}(t)}{\varphi(1)}\leq\Lambda \enspace\text{for all}\ t\in[0,1].
\end{align}
Since $\varphi\in\hold^2([0,\infty))$, the left-hand side is bounded on $[0,1]$, so this is not restrictive. However, it allows us to bound the upper growth index $q$ in \eqref{eqPre:OrliczGrowth}. Indeed, Lemma \ref{lemmuellipticity:UpperIndexBound} yields that
\begin{align}\label{eqHigherHoelder:UpperIndexBound}
    q\leq\max\left\{\frac{2^{1+\frac{\mu}{2}}}{\lambda\varphi(1)}\Lambda\varphi(1),\frac{\varphi^\prime(\infty)}{\varphi(1)}\right\}\leq 2^{1+\frac{\mu}{2}}\frac{\Lambda}{\lambda}.
\end{align}

The next lemma shows that under superlinear growth at $0$, Definition \ref{defPre:Sol} of weak solutions reduces to the usual definition that one might expect. This is due to the fact that if $\varphi^\prime(0)=0$, then $\varphi\circ|\cdot|$ becomes differentiable.

\begin{lemma}
    Let $u\in\sobo_\loc^{s,\varphi}(\Omega)$ be a local weak solution to $\L u=0$ in $\Omega$. Then, for any $\psi\in\sobo_c^{s,\varphi}(\Omega)$, it holds
    \begin{align}\label{eqHigherHoelder:DefSolIdentity}
        \intd\intd A\left(\frac{u(x)-u(y)}{|x-y|^s}\right)\frac{\psi(x)-\psi(y)}{|x-y|^{d+s}}k(x-y)\dx\dy=0.
    \end{align}
\end{lemma}

\begin{proof}
    Let $z$ be the generalized sign from Definition \ref{defPre:Sol}\ref{itemPre:DefSol}. Since $u$ and $\psi$ satisfy \eqref{eqPre:DefSolIdentity}, it suffices to prove that
    \begin{align}\label{eqHigherHoelder:SimplerDefWeakSolToProve}
        \varphi^\prime\left(\frac{|u(x)-u(y)|}{|x-y|^s}\right)z(x,y)=A\left(\frac{u(x)-u(y)}{|x-y|^s}\right)
    \end{align}
    for almost all $x,y\in\Rd$. If $u(x)\neq u(y)$, then \eqref{eqHigherHoelder:SimplerDefWeakSolToProve} follows directly from \eqref{eqPre:DefSolSignIdentity} and the definition of $A$. If $u(x)=u(y)$, then both sides of \eqref{eqHigherHoelder:SimplerDefWeakSolToProve} vanish due to $\varphi^\prime(0)=0$.
\end{proof}

Let us recall the following classical lemmata. The first one is an important algebraic inequality related to $p$-Laplacians.

\begin{lemma}[{\cite[Lemma A.3, Remark A.4]{BLS18}}] \label{lemHigherHoelder:ElementaryInequality}
    For any $p\in[1,\infty)$, it holds
    \begin{align*}
        (a-b)(|a|^{p-1}a-|b|^{p-1}b)\geq c|a-b|^{p+1}
    \end{align*}
    for all $a,b\in\R$ and some $c=c(p)>0$.
\end{lemma}

The second one is a well-known embedding result between fractional Sobolev spaces and Besov or Nikolskii spaces.

\begin{lemma}\label{lemHigherHoelder:TranslationInequality}
    Let $p\in[1,\infty)$ and $u\in\sobo^{s,p}(\ball_{2R}(x_0))$. Then, for any $h\in \ball_R$, it holds
    \begin{align*}
        \|\delta_hu\|_{\lebe^p(\ball_R(x_0))}\leq C|h|^s[u]_{\sobo^{s,p}(\ball_{2R}(x_0))}
    \end{align*}
    for some $C=C(d,s,p)>0$.
\end{lemma}

\begin{proof}
    The direct proof of this lemma is standard. Alternatively, it follows from \cite[Proposition 2.6]{BL17} and the fractional Poincar\'{e} inequality (see, e.g., \cite[Lemma 2.1]{Now23}).
\end{proof}

Next, we derive the crucial Proposition \ref{propHigherHoelder:DiffCaccioppoli}, which allows for a gain in integrability and differentiability of any local weak solution. The differentiability gain depends on $\mu$ and on the known Hölder regularity of the solution $u$. However, there is a gain even when $u$ is merely locally bounded and $\mu<2$. One might call this proposition a Caccioppoli-type inequality for difference quotients of weak solutions. Afterward, we will iterate this inequality first in integrability, which happens in Theorem \ref{thmHigherHoelder:HoelderIteration}, and then in differentiability, yielding Hölder regularity of weak solutions in Theorem \ref{thmHigherHoelder:CsRegularity} and Corollary \ref{corHigherHoelder:Result}.

\begin{prop}\label{propHigherHoelder:DiffCaccioppoli}
    Let $u\in\sobo_\loc^{s,\varphi}(\ball_{6R}(x_0))$ be a local weak solution to $\L u=0$ in $\ball_{6R}(x_0)$. Assume that, for some $\gamma\in[0,s]$ and $L\geq 0$, it holds that
    \begin{align}\label{eqHigherHoelder:DiffCaccioppoliPriorBound}
        |u(x)-u(y)|\leq L|x-y|^\gamma
    \end{align}
    for almost all $x,y\in \ball_{3R}(x_0)$. Let $p\in[1,\infty)$. Then, for any $h\in \ball_R\setminus\{0\}$,
    \begin{align}\label{eqHigherHoelder:DiffCaccioppoli}
        \frac{\|\delta_h^2u\|_{\lebe^{p+1}(\ball_R(x_0))}^{p+1}}{|h|^{(2-\mu)s+\gamma\mu}}\leq C\frac{(R^{s-\gamma}+L)^\mu}{R^s}\|\delta_hu\|_{\lebe^p(\ball_{4R}(x_0))}^p,
    \end{align}
    for some $C=C(d,s,\lambda,\Lambda,\gamma,\mu,p)>0$.
\end{prop}

\begin{proof}
    Fix some $0<|h|<R$ and choose a cutoff function $\eta\in\hold_c^\infty(\Rd)$ satisfying
    \begin{align*}
        \indicator_{\ball_{2R}(x_0)}\leq\eta\leq\indicator_{\ball_{3R}(x_0)} \and |\nabla\eta|\leq\frac{C}{R}.
    \end{align*}
    We will use the function $\delta_{-h}\psi$ with $\psi=\eta|\delta_hu|^{p-1}\delta_hu$ as a test function. By Corollary \ref{corLocBd:Result}, we have $u,u(\cdot+h)\in\sobo^{s,\varphi}(\ball_{4R}(x_0))\cap\lebe^\infty(\ball_{4R}(x_0))$ and thus, $\psi$ is an admissible test function. Let us rewrite the integrals in \eqref{eqHigherHoelder:DefSolIdentity} in order to use discrete integration by parts, that is,
    \begin{align*}
        0&=\intd\intd A\left(\frac{u(x)-u(x+z)}{|z|^s}\right)\frac{\delta_{-h}\psi(x)-\delta_{-h}\psi(x+z)}{|z|^{d+s}}k(z)\dz\dx \\
        &=\intd\intd A\left(\frac{u(x)-u(x+z)}{|z|^s}\right)\delta_{-h}(\psi(x)-\psi(x+z))\dx\frac{k(z)}{|z|^{d+s}}\dz \\
        &=\intd\intd\delta_h\left(A\left(\frac{u(x)-u(x+z)}{|z|^s}\right)\right)(\psi(x)-\psi(x+z))\dx\frac{k(z)}{|z|^{d+s}}\dz \\
        &=\intd\intd D_h\left(A\left(\frac{u(x)-u(y)}{|x-y|^s}\right)\right)\frac{\psi(x)-\psi(y)}{|x-y|^{d+s}}k(x-y)\dx\dy,
    \end{align*}
    where $\delta_h$ and $\delta_{-h}$ always act on the variable $x$ and $D_h$ is as in \eqref{eqPre:DifferencesInBothVariables}. Now, we can use the definition of $\psi$ and the discrete product rule to obtain
    \begingroup
        \thinmuskip=2mu
        \medmuskip=2mu
        \thickmuskip=3mu
        \begin{align*}
            0&=\int\limits_{\ball_{4R}(x_0)}\;\int\limits_{\ball_{4R}(x_0)}D_h\biggl(A\biggl(\frac{u(x)-u(y)}{|x-y|^s}\biggr)\biggr)\frac{|\delta_hu(x)|^{p-1}\delta_hu(x)-|\delta_hu(y)|^{p-1}\delta_hu(y)}{|x-y|^{d+s}}\eta(y)k(x-y)\dx\dy \\
            &\quad +\int\limits_{\ball_{4R}(x_0)}\;\int\limits_{\ball_{4R}(x_0)}D_h\biggl(A\biggl(\frac{u(x)-u(y)}{|x-y|^s}\biggr)\biggr)\frac{\eta(x)-\eta(y)}{|x-y|^{d+s}}|\delta_hu(x)|^{p-1}\delta_hu(x)k(x-y)\dx\dy \\
            &\quad +2\int\limits_{\Rd\setminus \ball_{4R}(x_0)}\;\int\limits_{\ball_{3R}(x_0)}D_h\biggl(A\biggl(\frac{u(x)-u(y)}{|x-y|^s}\biggr)\biggr)\frac{\eta(x)|\delta_hu(x)|^{p-1}\delta_hu(x)}{|x-y|^{d+s}}k(x-y)\dx\dy \\
            &\eqqcolon I+II+III.
        \end{align*}
    \endgroup
    For the first term $I$, let us rewrite the term $D_h(A((u(x)-u(y))/(|x-y|^s)))$ as follows. By the fundamental theorem of calculus, we have for $a,b\in\R$ that
    \begin{align}\label{eqHigherHoelder:FTC}
        A(a)-A(b)=\int_b^a \varphi^{\prime\prime}(|t|)\dt=(a-b)\int_0^1\varphi^{\prime\prime}(|ta+(1-t)b|)\dt.
    \end{align}
    If we denote
    \begin{align}\label{eqHigherHoelder:DefinitionAh}
        A_h(x,y)=\int_0^1\varphi^{\prime\prime}\left(\left|t\frac{u(x+h)-u(y+h)}{|x-y|^s}+(1-t)\frac{u(x)-u(y)}{|x-y|^s}\right|\right)\dt,
    \end{align}
    then we see that
    \begingroup
        \thinmuskip=2mu
        \medmuskip=2mu
        \thickmuskip=3mu
        \begin{align*}
            I&=\!\int\limits_{\ball_{4R}(x_0)}\;\int\limits_{\ball_{4R}(x_0)}\!A_h(x,y)\frac{\delta_hu(x)-\delta_hu(y)}{|x-y|^s}\frac{|\delta_hu(x)|^{p-1}\delta_hu(x)-|\delta_hu(y)|^{p-1}\delta_hu(y)}{|x-y|^{d+s}}\eta(y)k(x-y)\dx\dy \\
            &\geq c\lambda\int\limits_{\ball_{2R}(x_0)}\;\int\limits_{\ball_{2R}(x_0)}A_h(x,y)|\delta_hu(x)-\delta_hu(y)|^{p+1}\frac{\dx\dy}{|x-y|^{d+2s}}
        \end{align*}
    \endgroup
    by Lemma \ref{lemHigherHoelder:ElementaryInequality}, the choice of $\eta$, and the lower bound on $k$ in \eqref{eqPre:KernelAssumption}. Let us estimate $A_h(x,y)$ further by using \eqref{eqHigherHoelder:DiffCaccioppoliPriorBound}. For any $x,y\in \ball_{2R}(x_0)$ and $t\in[0,1]$, we know that
    \begin{align*}
        t\frac{|u(x+h)-u(y+h)|}{|x-y|^s}+(1-t)\frac{|u(x)-u(y)|}{|x-y|^s}\leq L|x-y|^{\gamma-s}
    \end{align*}
    and thus, \eqref{eqHigherHoelder:Ellipticity} yields that
    \begin{align}\label{eqHigherHoelder:CaccioppoliLowerEstimate}
        \varphi^{\prime\prime}\left(\left|t\frac{u(x+h)-u(y+h)}{|x-y|^s}+(1-t)\frac{u(x)-u(y)}{|x-y|^s}\right|\right)&\geq\frac{\lambda\varphi(1)}{\left(1+\left(L|x-y|^{\gamma-s}\right)^2\right)^\frac{\mu}{2}}.
    \end{align}
    Moreover, let us use that $|x-y|\leq 4R$ and thus,
    \begin{align*}
        1\leq\left(\frac{4R}{|x-y|}\right)^{2(s-\gamma)}\leq CR^{2(s-\gamma)}|x-y|^{2(\gamma-s)}.
    \end{align*}
    Therefore, we can estimate $A_h(x,y)\geq c\varphi(1)(R^{s-\gamma}+L)^{-\mu}|x-y|^{(s-\gamma)\mu}$ for $x,y\in\ball_{2R}(x_0)$. We arrive at
    \begin{align*}
        I\geq\frac{c\varphi(1)}{(R^{s-\gamma}+L)^\mu}\int_{\ball_{2R}(x_0)}\int_{\ball_{2R}(x_0)}\frac{|\delta_hu(x)-\delta_hu(y)|^{p+1}}{|x-y|^{d+2s-(s-\gamma)\mu}}\dx\dy.
    \end{align*}
    For the other terms $II$ and $III$, we will simply use that
    \begin{align*}
        |A(a)-A(b)|\leq 2\sup_{t\in\R}|A(t)|=2\sup_{t\geq 0}\varphi^\prime(t)=2\varphi^\prime(\infty)\leq 2\Lambda\varphi(1).
    \end{align*}
    Using the upper bound on $k$ in \eqref{eqPre:KernelAssumption}, the assumption \eqref{eqLocBd:AssumptionLinearGrowthInfinity}, and the regularity of $\eta$, we get
    \begin{align}
        -II&\leq 2\Lambda^2\varphi(1)\int_{\ball_{4R}(x_0)}\int_{\ball_{4R}(x_0)}\frac{|\eta(x)-\eta(y)|}{|x-y|^s}|\delta_hu(x)|^p\frac{\dx\dy}{|x-y|^d} \nonumber \\
        &\leq\frac{C}{R}\varphi(1)\int_{\ball_{4R}(x_0)}\int_{\ball_{4R}(x_0)}|\delta_hu(x)|^p|x-y|^{1-s-d}\dx\dy\leq\frac{C}{R^s}\varphi(1)\int_{\ball_{4R}(x_0)}|\delta_hu|^p\dx. \label{eqHigherHoelder:DiffCaccioppoliEstimateRHS}
    \end{align}
    Similarly, we can estimate
    \begin{align}\label{eqHigherHoelder:DiffCaccioppoliEstimateTail}
        -III\leq C\varphi(1)\int_{\Rd\setminus \ball_{4R}(x_0)}\int_{\ball_{3R}(x_0)}\frac{|\delta_hu(x)|^p}{|x-y|^{d+s}}\dx\dy\leq\frac{C}{R^s}\varphi(1)\int_{\ball_{4R}(x_0)}|\delta_hu|^p\dx.
    \end{align}
    Hence, after cancelling $\varphi(1)$ from both sides, we have just found that
    \begin{align*}
        \int_{\ball_{2R}(x_0)}\int_{\ball_{2R}(x_0)}\frac{|\delta_hu(x)-\delta_hu(y)|^{p+1}}{|x-y|^{d+2s-(s-\gamma)\mu}}\dx\dy\leq C\frac{(R^{s-\gamma}+L)^\mu}{R^s}\int_{\ball_{4R}(x_0)}|\delta_hu|^p\dx.
    \end{align*}
    Finally, the result follows by an application of Lemma \ref{lemHigherHoelder:TranslationInequality}, i.e., 
    \begin{align*}
        \|\delta_h^2u\|_{\lebe^{p+1}(\ball_R(x_0))}^{p+1}&\leq C|h|^{2s-(s-\gamma)\mu}[\delta_hu]_{\sobo^{\frac{2s-(s-\gamma)\mu}{p+1},p+1}(\ball_{2R}(x_0))}^{p+1} \\
        &\leq C|h|^{(2-\mu)s+\gamma\mu}\frac{(R^{s-\gamma}+L)^\mu}{R^s}\|\delta_hu\|_{\lebe^p(\ball_{4R}(x_0))}^p.
    \end{align*}
The proof is complete. 
\end{proof}

If the equation were a linear equation, i.e., a fractional Laplace-type equation with $\varphi(t)=t^2/2$, then $\varphi^{\prime\prime}\equiv 1$ and, for $p=1$, one would obtain a differentiability gain of $s$ on the left-hand side of \eqref{eqHigherHoelder:DiffCaccioppoli}, see, e.g.,  \cite{Coz17SobolevRegularity}. In the linear growth regime, we simultaneously lose differentiability of order $\mu s/2$, when $\gamma=0$. Thus, it is clear that $\mu<2$ is the critical threshold in this technique that allows a positive gain in differentiability of solutions. Due to linear growth at infinity, we can trivially estimate the right-hand side as in \eqref{eqHigherHoelder:DiffCaccioppoliEstimateRHS} and \eqref{eqHigherHoelder:DiffCaccioppoliEstimateTail}, which results in an additional integrability gain of order one.

The above proposition is a purely nonlocal result and the main reason why our methods are not robust as $s\nearrow 1$. Indeed, in the local case, the left-hand side of \eqref{eqHigherHoelder:CaccioppoliLowerEstimate} would read as $\varphi^{\prime\prime}(|\nabla u|)$. Under local boundedness, there is no hope to estimate $|\nabla u|$ from above at all. On the other hand, here we could invoke local boundedness to control the weight coming from $\varphi^{\prime\prime}$ from below.

Next, we can iterate Proposition \ref{propHigherHoelder:DiffCaccioppoli} and let $p\to\infty$, which would correspond to a Hölder estimate. In order to convert second order differences into first order differences, we will make use of the following result. Similar estimates can also be found in \cite{BLS18}.

\begin{lemma}\label{lemHigherHoelder:SecondToFirstOrderDifferences}
    Let $p\in[1,\infty)$ and $u\in\lebe^\infty(\ball_R(x_0))$ for some $x_0\in\Rd$ and $R>0$. Assume that, for some $h_0>0$, $0<r\leq R-2h_0$, and $0\leq\alpha\leq\beta<1$,
    \begin{align*}
        \sup_{0<|h|<h_0}\left\|\frac{\delta_h^2u}{|h|^\beta}\right\|_{\lebe^{p+1}(\ball_r(x_0))}<\infty \and \sup_{0<|h|<h_0}\left\|\frac{\delta_hu}{|h|^\alpha}\right\|_{\lebe^p(\ball_r(x_0))}<\infty.
    \end{align*} 
    Then it holds
    \begin{multline}\label{eqHigherHoelder:SecondToFirstOrderDifferencesResult}
        \sup_{0<|h|<h_0}\left\|\frac{\delta_hu}{|h|^\beta}\right\|_{\lebe^{p+1}(\ball_r(x_0))}^{p+1} \\
        \leq C\sup_{0<|h|<h_0}\left\|\frac{\delta_h^2u}{|h|^\beta}\right\|_{\lebe^{p+1}(\ball_r(x_0))}^{p+1}+\frac{C}{h_0^{\beta(p+1)-\alpha p}}\|u\|_{\lebe^\infty(\ball_R(x_0))}\sup_{0<|h|<h_0}\left\|\frac{\delta_hu}{|h|^\alpha}\right\|_{\lebe^p(\ball_r(x_0))}^p
    \end{multline}
    for some $C=C(p,\beta)>0$.
\end{lemma}

\begin{proof}
    Let us define
    \begin{align*}
        A=\sup_{0<|h|<h_0}\left\|\frac{\delta_h^2u}{|h|^\beta}\right\|_{\lebe^{p+1}(\ball_r(x_0))}^{p+1} \and B=\sup_{0<|h|<h_0}\left\|\frac{\delta_hu}{|h|^\alpha}\right\|_{\lebe^p(\ball_r(x_0))}^p.
    \end{align*}
    Fix $h\in\Rd$ with $0<|h|<h_0$. Let us choose the integer $N\geq 0$ such that
    \begin{align*}
        2^N|h|<h_0\leq 2^{N+1}|h|.
    \end{align*}
    Let us note that
    \begin{align*}
        \delta_hu=\frac{1}{2}\delta_{2h}u-\frac{1}{2}\delta_h^2u.
    \end{align*}
    By iteration, we see that
    \begin{align*}
        \delta_hu=2^{-N}\delta_{2^Nh}u-\sum_{n=0}^{N-1}2^{-n-1}\delta_{2^nh}^2u.
    \end{align*}
    Hence,
    \begin{align*}
        \left\|\frac{\delta_hu}{|h|^\beta}\right\|_{\lebe^{p+1}(\ball_r(x_0))}\leq 2^{-N}\left\|\frac{\delta_{2^Nh}u}{|h|^\beta}\right\|_{\lebe^{p+1}(\ball_r(x_0))}+\sum_{n=0}^{N-1}2^{-n-1}\left\|\frac{\delta_{2^nh}^2u}{|h|^\beta}\right\|_{\lebe^{p+1}(\ball_r(x_0))}.
    \end{align*}
    For any $n\in\{0,\ldots,N-1\}$ and $x\in \ball_r(x_0)$, we have
    \begin{align*}
        |x+2\cdot 2^nh-x_0|\leq|x-x_0|+2^{n+1}|h|<r+2^N|h|<r+h_0<R
    \end{align*}
    and therefore, using the definition of $A$,
    \begin{align*}
        \sum_{n=0}^{N-1}2^{-n-1}\left\|\frac{\delta_{2^nh}^2u}{|h|^\beta}\right\|_{\lebe^{p+1}(\ball_r(x_0))}&=\frac{1}{2}\sum_{n=0}^{N-1}2^{n(\beta-1)}\left\|\frac{\delta_{2^nh}^2u}{|2^nh|^\beta}\right\|_{\lebe^{p+1}(\ball_r(x_0))} \\
        &\leq\frac{1}{2}\sum_{n=0}^\infty 2^{n(\beta-1)}A^\frac{1}{p+1}\leq C\frac{A^\frac{1}{p+1}}{1-\beta}.
    \end{align*}
    For the other term, we use that $|\delta_{2^Nh}u(x)|\leq 2\|u\|_{\lebe^\infty(\ball_R(x_0))}$ for any $x\in \ball_r(x_0)$. We obtain
    \begin{align*}
        \left\|\frac{\delta_{2^Nh}u}{|h|^\beta}\right\|_{\lebe^{p+1}(\ball_r(x_0))}^{p+1}&=2^{N\beta(p+1)}\int_{\ball_r(x_0)}\frac{|\delta_{2^Nh}u|^p|\delta_{2^Nh}u|}{|2^Nh|^{\beta(p+1)}}\dx \\
        &\leq 2\|u\|_{\lebe^\infty(\ball_R(x_0))}\cdot 2^{N\alpha p}\int_{\ball_r(x_0)}\frac{|\delta_{2^Nh}u|^p}{|2^Nh|^{\alpha p}}|h|^{\alpha p-\beta(p+1)}\dx.
    \end{align*}
    Since $\alpha\leq\beta$, we have $\alpha p-\beta(p+1)\leq -\beta\leq 0$ and thus,
    \begin{align*}
        |h|^{\alpha p-\beta(p+1)}=2^{(N+1)(\beta(p+1)-\alpha p)}|2^{N+1}h|^{\alpha p-\beta(p+1)}\leq 2^{(N+1)(\beta(p+1)-\alpha p)}h_0^{\alpha p-\beta(p+1)}
    \end{align*}
    by the choice of $N$. Therefore,
    \begin{align*}
        \left\|\frac{\delta_{2^Nh}u}{|h|^\beta}\right\|_{\lebe^{p+1}(\ball_r(x_0))}^{p+1}&\leq\frac{2^{1-\alpha p+(N+1)\beta(p+1)}}{h_0^{\beta(p+1)-\alpha p}}\|u\|_{\lebe^\infty(\ball_R(x_0))}\left\|\frac{\delta_{2^Nh}u}{|2^Nh|^\alpha}\right\|_{\lebe^p(\ball_r(x_0))}^p \\
        &\leq 2^{1-\alpha p}\frac{2^{(N+1)\beta(p+1)}}{h_0^{\beta(p+1)-\alpha p}}\|u\|_{\lebe^\infty(\ball_R(x_0))}B
    \end{align*}
    by the definition of $B$. Since $2^{1-\alpha p}\leq 2$, we arrive at
    \begin{align*}
        \left\|\frac{\delta_hu}{|h|^\beta}\right\|_{\lebe^{p+1}(\ball_r(x_0))}^{p+1}\leq C\left(2^{N(\beta-1)(p+1)}\frac{\|u\|_{\lebe^\infty(\ball_R(x_0))}}{h_0^{\beta(p+1)-\alpha p}}B+\frac{A}{(1-\beta)^{p+1}}\right).
    \end{align*}
    Since $\beta<1$, we have $2^{N(\beta-1)(p+1)}\leq 1$ and the result follows.
\end{proof}

Applying Lemma \ref{lemHigherHoelder:SecondToFirstOrderDifferences}, we can rephrase Proposition \ref{propHigherHoelder:DiffCaccioppoli} as follows.

\begin{cor}\label{corHigherHoelder:Iteration}
    Let $u\in\sobo_\loc^{s,\varphi}(\ball_{6R}(x_0))$ be a local weak solution to $\L u=0$ in $\ball_{6R}(x_0)$. Assume that, for some $\gamma\in[0,s]$ and $M\geq 0$, it holds that
    \begin{align*}
        |u(x)|+R^\gamma\frac{|u(x)-u(y)|}{|x-y|^\gamma}\leq M
    \end{align*}
    for almost all $x,y\in \ball_{3R}(x_0)$. Let $p\in[1,\infty)$ and $0\leq\alpha\leq\beta<1$ satisfy
    \begin{align*}
        \beta\leq\frac{(2-\mu)s+\gamma\mu+\alpha p}{p+1}.
    \end{align*}
    Then
    \begin{align}\label{eqHigherHoelder:IterationResult}
        \sup_{0<|h|<R}\left\|\frac{\delta_hu}{|h|^\beta}\right\|_{\lebe^{p+1}(\ball_R(x_0))}^{p+1}\leq CR^{s+\alpha p-\beta(p+1)}\left(1+\frac{M}{R^s}\right)^\mu\sup_{0<|h|<R}\left\|\frac{\delta_hu}{|h|^\alpha}\right\|_{\lebe^p(\ball_{4R}(x_0))}^p,
    \end{align}
    for some $C=C(d,s,\lambda,\Lambda,\gamma,\mu,p,\alpha,\beta)>0$.
\end{cor}

\begin{proof}
    First, fix $h\in\ball_R\setminus\{0\}$ and use Proposition \ref{propHigherHoelder:DiffCaccioppoli} to obtain
    \begin{align*}
        \left\|\frac{\delta_h^2u}{|h|^\beta}\right\|_{\lebe^{p+1}(\ball_R(x_0))}^{p+1}&=|h|^{(2-\mu)s+\gamma\mu-\beta(p+1)}\frac{\|\delta_h^2u\|_{\lebe^{p+1}(\ball_R(x_0))}^{p+1}}{|h|^{(2-\mu)s+\gamma\mu}} \\
        &\leq C|h|^{(2-\mu)s+\gamma\mu-\beta(p+1)}\frac{(R^{s-\gamma}+R^{-\gamma}M)^\mu}{R^s}\|\delta_hu\|_{\lebe^p(\ball_{4R}(x_0))}^p \\
        &\leq C|h|^{(2-\mu)s+\gamma\mu+\alpha p-\beta(p+1)}\frac{\left(R^s+M\right)^\mu}{R^{s+\gamma\mu}}\left\|\frac{\delta_hu}{|h|^\alpha}\right\|_{\lebe^p(\ball_{4R}(x_0))}^p.
    \end{align*}
    By construction, $(2-\mu)s+\gamma\mu+\alpha p-\beta(p+1)\geq 0$ such that
    \begin{align*}
        \sup_{0<|h|<R}\left\|\frac{\delta_h^2u}{|h|^\beta}\right\|_{\lebe^{p+1}(\ball_R(x_0))}^{p+1}\leq CR^{(2-\mu)s+\gamma\mu+\alpha p-\beta(p+1)}\frac{\left(R^s+M\right)^\mu}{R^{s+\gamma\mu}}\sup_{0<|h|<R}\left\|\frac{\delta_hu}{|h|^\alpha}\right\|_{\lebe^p(\ball_{4R}(x_0))}^p
    \end{align*}
    as $|h|<R$. Moreover, since $\beta<1$, we can apply Lemma \ref{lemHigherHoelder:SecondToFirstOrderDifferences}, which gives
    \begingroup
        \thinmuskip=2mu
        \medmuskip=2mu
        \thickmuskip=3mu
        \begin{align*}
            \sup_{0<|h|<R}\left\|\frac{\delta_hu}{|h|^\beta}\right\|_{\lebe^{p+1}(\ball_R(x_0))}^{p+1}&\leq C\sup_{0<|h|<R}\left\|\frac{\delta_h^2u}{|h|^\beta}\right\|_{\lebe^{p+1}(\ball_R(x_0))}^{p+1} \\
            &\quad +\frac{C}{R^{\beta(p+1)-\alpha p}}\|u\|_{\lebe^\infty(\ball_{3R}(x_0))}\sup_{0<|h|<R}\left\|\frac{\delta_hu}{|h|^\alpha}\right\|_{\lebe^p(\ball_R(x_0))}^p \\
            &\leq\frac{C}{R^{\beta(p+1)-\alpha p}}\left(R^{(2-\mu)s+\gamma\mu}\frac{\left(R^s+M\right)^\mu}{R^{s+\gamma\mu}}+M\right)\sup_{0<|h|<R}\left\|\frac{\delta_hu}{|h|^\alpha}\right\|_{\lebe^p(\ball_{4R}(x_0))}^p.
        \end{align*}
    \endgroup
    We can calculate that
    \begin{align*}
        R^{(2-\mu)s+\gamma\mu}\frac{\left(R^s+M\right)^\mu}{R^{s+\gamma\mu}}=R^{(1-\mu)s}\left(R^s+M\right)^\mu=R^s\left(1+\frac{M}{R^s}\right)^\mu
    \end{align*}
    and
    \begin{align*}
        M=R^s\frac{M}{R^s}\leq R^s\left(1+\frac{M}{R^s}\right)\leq R^s\left(1+\frac{M}{R^s}\right)^\mu.
    \end{align*}
    Hence,
    \begin{align*}
        \sup_{0<|h|<R}\left\|\frac{\delta_hu}{|h|^\beta}\right\|_{\lebe^{p+1}(\ball_R(x_0))}^{p+1}\leq CR^{s+\alpha p-\beta(p+1)}\left(1+\frac{M}{R^s}\right)^\mu\sup_{0<|h|<R}\left\|\frac{\delta_hu}{|h|^\alpha}\right\|_{\lebe^p(\ball_{4R}(x_0))}^p
    \end{align*}
    as desired.
\end{proof}

Due to the lower order term in \eqref{eqHigherHoelder:SecondToFirstOrderDifferencesResult}, we cannot simply let $p\to\infty$ in \eqref{eqHigherHoelder:IterationResult}. However, even for very large, but finite values of $p$, we can obtain Hölder regularity using well-known Morrey embeddings. Let us recall the Morrey embedding in the setting of Besov spaces.

\begin{lemma}[Besov--Morrey embedding]\label{lemHigherHoelder:BesovMorrey}
    Let $p\in[1,\infty)$ and $u\in\lebe^p(\ball_{2R}(x_0))$ for some $x_0\in\Rd$ and $R>0$. Assume that, for some $h_0>0$, $0<r<R-h_0$, and $\beta\in(0,1)$ with $\beta>d/p$,
    \begin{align*}
        \sup_{0<|h|<h_0}\left\|\frac{\delta_hu}{|h|^\beta}\right\|_{\lebe^p(\ball_R(x_0))}<\infty.
    \end{align*} 
    Then, for any $\alpha\in(0,\beta-d/p)$, it holds
    \begin{align*}
        [u]_{\hold^{0,\alpha}(\ball_r(x_0))}\leq\frac{C}{h_0^{\alpha+d/p}}\left(R^\beta\sup_{0<|h|<h_0}\left\|\frac{\delta_hu}{|h|^\beta}\right\|_{\lebe^p(\ball_R(x_0))}+\|u\|_{\lebe^p(\ball_{2R}(x_0))}\right)
    \end{align*}
    for some $C=C(d,p,\alpha,\beta)>0$.
\end{lemma}

\begin{proof}
    Extend $u$ to $\Rd$ by setting $u\equiv 0$ outside $\ball_{2R}(x_0)$ and choose a smooth cutoff function $\eta\in\hold_c^\infty(\ball_R(x_0))$ with 
    \begin{align*}
        \indicator_{\ball_r(x_0)}\leq\eta\leq\indicator_{\ball_{r+h_0}(x_0)} \and |\nabla\eta|\leq\frac{C}{h_0}.
    \end{align*}
    Let us apply \cite[Theorem 2.8]{BLS18} to the function $\eta u$. We obtain
    \begin{align*}
        [\eta u]_{\hold^{0,\alpha}(\Rd)}\leq C\left(\sup_{h\in\Rd\setminus\{0\}}\left\|\frac{\delta_h(\eta u)}{|h|^\beta}\right\|_{\lebe^p(\Rd)}\right)^\frac{\alpha p+d}{\beta p}\|\eta u\|_{\lebe^p(\Rd)}^\frac{(\beta-\alpha)p-d}{\beta p}
    \end{align*}
    for some $C=C(d,p,\alpha,\beta)>0$. Since $\eta u=u$ on $\ball_r(x_0)$, we know that $[u]_{\hold^{0,\alpha}(\ball_r(x_0))}\leq[\eta u]_{\hold^{0,\alpha}(\Rd)}$. Let us estimate the right-hand side further. Using the properties of $\eta$, we have
    \begin{align*}
        \|\eta u\|_{\lebe^p(\Rd)}\leq\|u\|_{\lebe^p(\ball_{2R}(x_0))}.
    \end{align*}
    Similarly, for any $0<|h|<h_0<R-r$, we have
    \begin{align*}
        \left\|\frac{\delta_h(\eta u)}{|h|^\beta}\right\|_{\lebe^p(\Rd)}&\leq\left\|\frac{\eta\delta_hu}{|h|^\beta}\right\|_{\lebe^p(\Rd)}+\left\|\frac{u(\cdot+h)\delta_h\eta}{|h|^\beta}\right\|_{\lebe^p(\Rd)} \\
        &\leq\left\|\frac{\delta_hu}{|h|^\beta}\right\|_{\lebe^p(\ball_R(x_0))}+\frac{C}{h_0}|h|^{1-\beta}\|u\|_{\lebe^p(\ball_{2R}(x_0))}.
    \end{align*}
    Since $|h|<h_0$, we get 
    \begin{align*}
        \left\|\frac{\delta_h(\eta u)}{|h|^\beta}\right\|_{\lebe^p(\Rd)}\leq\left\|\frac{\delta_hu}{|h|^\beta}\right\|_{\lebe^p(\ball_R(x_0))}+\frac{C}{h_0^\beta}\|u\|_{\lebe^p(\ball_{2R}(x_0))}.
    \end{align*}
    On the other hand, if $|h|>h_0$, then
    \begin{align*}
        \left\|\frac{\delta_h(\eta u)}{|h|^\beta}\right\|_{\lebe^p(\Rd)}\leq\left\|\frac{\eta u}{h_0^\beta}\right\|_{\lebe^p(\Rd)}+\left\|\frac{\eta(\cdot+h)u(\cdot+h)}{h_0^\beta}\right\|_{\lebe^p(\Rd)}\leq\frac{2}{h_0^\beta}\|u\|_{\lebe^p(\ball_{2R}(x_0))}.
    \end{align*}
    Therefore,
    \begin{align*}
        [u]_{\hold^{0,\alpha}(\ball_r(x_0))}&\leq C\left(\sup_{0<|h|<h_0}\left\|\frac{\delta_hu}{|h|^\beta}\right\|_{\lebe^p(\ball_R(x_0))}+\frac{1}{h_0^\beta}\|u\|_{\lebe^p(\ball_{2R}(x_0))}\right)^\frac{\alpha p+d}{\beta p}\|u\|_{\lebe^p(\ball_{2R}(x_0))}^\frac{(\beta-\alpha)p-d}{\beta p} \\
        &\leq Ch_0^{-\frac{\alpha p+d}{p}}\left(R^\beta\sup_{0<|h|<h_0}\left\|\frac{\delta_hu}{|h|^\beta}\right\|_{\lebe^p(\ball_R(x_0))}+\|u\|_{\lebe^p(\ball_{2R}(x_0))}\right)^\frac{\alpha p+d}{\beta p}\|u\|_{\lebe^p(\ball_{2R}(x_0))}^\frac{(\beta-\alpha)p-d}{\beta p} \\
        &\leq\frac{C}{h_0^{\alpha+d/p}}\left(R^\beta\sup_{0<|h|<h_0}\left\|\frac{\delta_hu}{|h|^\beta}\right\|_{\lebe^p(\ball_R(x_0))}+\|u\|_{\lebe^p(\ball_{2R}(x_0))}\right),
    \end{align*}
    where we have used $h_0<R$ and Young's inequality for the conjugate exponents $\beta p/(\alpha p+d)$ and $\beta p/((\beta-\alpha)p-d)$. The proof is complete. 
\end{proof}

\begin{thm}\label{thmHigherHoelder:HoelderIteration}
    Let $u\in\sobo_\loc^{s,\varphi}(\ball_{2R}(x_0))$ be a local weak solution to $\L u=0$ in $\ball_{2R}(x_0)$. Assume that, for some $\gamma\in[0,s]$ and $M\geq 0$, it holds that
    \begin{align*}
        |u(x)|+R^\gamma\frac{|u(x)-u(y)|}{|x-y|^\gamma}\leq M
    \end{align*}
    for almost all $x,y\in \ball_{2R}(x_0)$, $x\neq y$. Then, for any $\gamma^\prime$ satisfying
    \begin{align*}
        \gamma<\gamma^\prime<\min\{(2-\mu)s+\gamma\mu,1\},
    \end{align*}
    we have $u\in\hold^{0,\gamma^\prime}(\ball_R(x_0))$ and moreover,
    \begin{align*}
        [u]_{\hold^{0,\gamma^\prime}(\ball_R(x_0))}\leq CR^{s-\gamma^\prime}\left(1+\frac{M}{R^s}\right)^\mu
    \end{align*}
    for some $C=C(d,s,\lambda,\Lambda,\mu,\gamma,\gamma^\prime)>0$.
\end{thm}

\begin{proof}
    First, define
    \begin{align*}
        \kappa=\frac{\gamma^\prime+\min\{(2-\mu)s+\gamma\mu,1\}}{2}\in(\gamma^\prime,1).
    \end{align*}
    We iterate Corollary \ref{corHigherHoelder:Iteration}. We define $r_n=4^{-n}R$, $p_n=n+1$,
    \begin{align*}
        \beta_n=\frac{n\kappa}{n+1}\in[0,1)
    \end{align*}
    and
    \begin{align*}
        A_n=\sup_{0<|h|<r_n}\left\|\frac{\delta_hu}{|h|^{\beta_n}}\right\|_{\lebe^{n+1}(\ball_{r_n}(x_0))}
    \end{align*}
    for $n\geq 0$. Let us prove by induction that, for any $n\geq 0$,
    \begin{align}\label{eqHigherHoelder:HoelderIterationInduction}
        A_n\leq C_nR^{\frac{d}{n+1}-\beta_n}M^\frac{1}{n+1}\left(R^s\left(1+\frac{M}{R^s}\right)^\mu\right)^\frac{n}{n+1}     
    \end{align}
    for some $C_n=C_n(d,s,\lambda,\Lambda,\mu,\gamma,n)>0$. The base case $n=0$ follows from
    \begin{align*}
        A_0=\sup_{0<|h|<R}\|\delta_hu\|_{\lebe^1(\ball_R(x_0))}\leq 2\|u\|_{\lebe^\infty(\ball_{2R}(x_0))}|\ball_R(x_0)|\leq C_0R^dM.
    \end{align*}
    Now, assume that \eqref{eqHigherHoelder:HoelderIterationInduction} holds true for some $n-1$ with $n\geq 1$. We have to prove \eqref{eqHigherHoelder:HoelderIterationInduction}. Let us notice that
    \begin{align*}
        \frac{(2-\mu)s+\gamma\mu+\beta_{n-1}n}{n+1}-\beta_n=\frac{(2-\mu)s+\gamma\mu-\kappa}{n+1}\geq 0.
    \end{align*}
    Thus, we can invoke Corollary \ref{corHigherHoelder:Iteration} to obtain
    \begin{align*}
        A_n^{n+1}\leq Cr_n^{s+\beta_{n-1}n-\beta_n(n+1)}\left(1+\frac{M}{r_n^s}\right)^\mu A_{n-1}^n.
    \end{align*}
    Since
    \begin{align*}
        \beta_{n-1}n-\beta_n(n+1)=(n-1)\kappa-n\kappa=-\kappa
    \end{align*}
    and
    \begin{align*}
        r_n^{s\mu}\left(1+\frac{M}{r_n^s}\right)^\mu=\left(r_n^s+M\right)^\mu\leq\left(R^s+M\right)^\mu=R^{s\mu}\left(1+\frac{M}{R^s}\right)^\mu,
    \end{align*}
    we get that
    \begin{align*}
        A_n^{n+1}&\leq Cr_n^{s(1-\mu)-\kappa}r_n^{s\mu}\left(1+\frac{M}{r_n^s}\right)^\mu A_{n-1}^n \\
        &\leq C\cdot 4^{n((\mu-1)s+\kappa)}R^{s(1-\mu)-\kappa}R^{s\mu}\left(1+\frac{M}{R^s}\right)^\mu A_{n-1}^n\leq C\cdot 4^{2n}R^{s-\kappa}\left(1+\frac{M}{R^s}\right)^\mu A_{n-1}^n,
    \end{align*}
    where we used that $\mu<2$, $s<1$, and $\kappa<1$. Next, we use the induction hypothesis \eqref{eqHigherHoelder:HoelderIterationInduction}, which gives
    \begin{align*}
        A_n^{n+1}\leq\overline{C}\cdot 4^{2n}R^{s-\kappa}\left(1+\frac{M}{R^s}\right)^\mu C_{n-1}^nR^{d-\beta_{n-1}n}M\left(R^s\left(1+\frac{M}{R^s}\right)^\mu\right)^{n-1}
    \end{align*}
    for some $\overline{C}=\overline{C}(d,s,\lambda,\Lambda,\mu,\gamma,\gamma^\prime,n)>0$. Again, we have
    \begin{align*}
        R^{-\kappa}R^{d-\beta_{n-1}n}=R^{d-n\kappa}=R^{d-\beta_n(n+1)}
    \end{align*}
    and thus,
    \begin{align*}
        A_n^{n+1}\leq C_n^{n+1} R^{d-\beta_n(n+1)}\left(R^s\left(1+\frac{M}{R^s}\right)^\mu\right)^nM
    \end{align*}
    for $C_n=(16^n\overline{C}C_{n-1}^n)^\frac{1}{n+1}$. By taking $(n+1)$-th roots on both sides, we obtain \eqref{eqHigherHoelder:HoelderIterationInduction}. Let us choose
    \begin{align*}
        n=\left\lfloor\frac{d+\gamma^\prime}{\kappa-\gamma^\prime}\right\rfloor+1=n(d,s,\mu,\gamma,\gamma^\prime),
    \end{align*}
    which implies that $\beta_n-d/(n+1)>\gamma^\prime$. In this way, we can invoke Lemma \ref{lemHigherHoelder:BesovMorrey}, which yields
    \begin{align*}
        [u]_{\hold^{0,\gamma^\prime}(\ball_{r_n/4}(x_0))}\leq\frac{C}{r_n^{\gamma^\prime+\frac{d}{n+1}}}\left(r_n^{\beta_n}A_n+\|u\|_{\lebe^{n+1}(\ball_{2r_n}(x_0))}\right).
    \end{align*}
    Clearly, $\|u\|_{\lebe^{n+1}(\ball_{2r_n}(x_0))}\leq Cr_n^\frac{d}{n+1}M$ such that
    \begin{align*}
        [u]_{\hold^{0,\gamma^\prime}(\ball_{r_n/4}(x_0))}&\leq \frac{C}{r_n^{\gamma^\prime+\frac{d}{n+1}}}r_n^{\beta_n}A_n+C\frac{M}{r_n^{\gamma^\prime}} \\
        &\leq\frac{C}{r_n^{\gamma^\prime}}\left(C_nR^{\frac{d}{n+1}-\beta_n}r_n^{\beta_n-\frac{d}{n+1}}M^\frac{1}{n+1}\left(R^s\left(1+\frac{M}{R^s}\right)^\mu\right)^\frac{n}{n+1}+M\right) \\
        &\leq\frac{CR^s}{\gamma^\prime r_n^{\gamma^\prime}}\left(1+\frac{M}{R^s}\right)^\mu=C\cdot 4^{n\gamma^\prime}R^{s-\gamma^\prime}\left(1+\frac{M}{R^s}\right)^\mu
    \end{align*}
    by \eqref{eqHigherHoelder:HoelderIterationInduction} and the fact that
    \begin{align*}
        M=R^s\frac{M}{R^s}\leq R^s\left(1+\frac{M}{R^s}\right)\leq R^s\left(1+\frac{M}{R^s}\right)^\mu.
    \end{align*}
    Since $n$ only depends on structural constants and on $\gamma$ and $\gamma^\prime$, also $4^{n\gamma^\prime}$ is just a constant and we obtain the result by the usual covering argument. The proof is complete. 
\end{proof}

Hence, we see that regularity automatically improves from local boundedness to increasing Hölder regularity. In particular, we can obtain $\hold_\loc^{0,s}$-regularity, which will be important later on.

\begin{thm}\label{thmHigherHoelder:CsRegularity}
    Let $u\in\sobo_\loc^{s,\varphi}(\Omega)$ be a local weak solution to $\L u=0$ in $\Omega$. Then $u\in\hold_\loc^{0,s}(\Omega)$ and furthermore, for any ball $\ball_{2R}(x_0)\Subset\Omega$, the estimate
    \begin{align}\label{eqHigherHoelder:CsRegularity}
        [u]_{\hold^{0,s}(\ball_R(x_0))}\leq C\left(1+R^{-s}\fint_{\ball_{2R}(x_0)}|u(x)|\dx\right)^\theta
    \end{align}
    holds true for some $C=C(d,s,\lambda,\Lambda,\mu)>0$ and some $\theta=\theta(\mu)>1$.
\end{thm}

\begin{proof}
    Let us define recursively $\gamma_0=0$ and
    \begin{align*}
        \gamma_{n+1}=\frac{(2-\mu)s+(1+\mu)\gamma_n}{2}
    \end{align*}
    for $n\geq 0$. Explicitly, we can write
    \begin{align}\label{eqHigherHoelder:SequenceGamma}
        \gamma_n=\frac{(2-\mu)s}{\mu-1}\left(\left(\frac{1+\mu}{2}\right)^n-1\right)\nearrow\infty.
    \end{align}
    Define also $r_n=2^{-n}R$ and choose $N\geq 1$ such that
    \begin{align}\label{eqHigherHoelder:ChoiceN}
        \gamma_N<s\leq\gamma_{N+1}.
    \end{align}
    Define
    \begin{align*}
        A_n=\begin{cases}
            R^{-s}\|u\|_{\lebe^\infty(\ball_R(x_0))}, &\ n=0, \\
            r_n^{-s}\|u\|_{\lebe^\infty(\ball_R(x_0))}+r_n^{\gamma_n-s}[u]_{\hold^{0,\gamma_n}(\ball_{r_n}(x_0))}, &\ n\in\{1,\ldots,N\}
        \end{cases}
    \end{align*}
    and let us prove by induction that, for any $n\in\{0,\ldots,N\}$,
    \begin{align}\label{eqHigherHoelder:Induction}
        A_n\leq C_n\left(1+A_0\right)^{\mu^n}
    \end{align}
    for some $C_n(d,s,\lambda,\Lambda,\mu,n)>0$. Since $u\in\lebe^\infty(\ball_R(x_0))$ by Corollary \ref{corLocBd:Result}, the case $n=0$ is trivial. If \eqref{eqHigherHoelder:Induction} holds for some $n\in\{0,\ldots,N-1\}$, we can invoke Theorem \ref{thmHigherHoelder:HoelderIteration} for $M=3r_n^sA_n$. Indeed, since $\gamma_{n+1}\leq s<1$, we have
    \begin{align*}
        A_{n+1}&=\left(\frac{R}{r_{n+1}}\right)^sA_0+r_{n+1}^{\gamma_{n+1}-s}[u]_{\hold^{0,\gamma_{n+1}}(\ball_{r_{n+1}}(x_0))}\leq 2^{s(n+1)}A_0+C(1+A_n)^\mu \\
        &\leq 2^{n+1}A_0+C\left(1+C_n(1+A_0)^{\mu^n}\right)^\mu\leq C_{n+1}\left(1+A_0\right)^{\mu^{n+1}}
    \end{align*}
    by induction. In particular,
    \begin{align*}
        A_N\leq C_N\left(1+A_0\right)^{\mu^{N+1}}.
    \end{align*}
    Finally, we can apply Theorem \ref{thmHigherHoelder:HoelderIteration} for $\gamma=\gamma_N$ and $\gamma^\prime=s$, which yields
    \begin{align*}
        [u]_{\hold^{0,s}(\ball_{r_{N+1}}(x_0))}\leq C\left(1+A_N\right)^\mu\leq C\left(1+C_N\left(1+A_0\right)^{\mu^{N+1}}\right)^\mu\leq C(1+A_0)^{\mu^{N+2}}.
    \end{align*}
    Using Corollary \ref{corLocBd:Result} and a covering argument, the claim will now follow for $\theta=\mu^{N+2}$. Note that we have used that $N$ only depends on $\mu$, which can be seen from \eqref{eqHigherHoelder:SequenceGamma} and \eqref{eqHigherHoelder:ChoiceN}. Due to \eqref{eqHigherHoelder:UpperIndexBound}, we can bound $q$ in terms of $\mu$, $\lambda$, and $\Lambda$ such that the constant in \eqref{eqHigherHoelder:CsRegularity} is independent of $q$.
\end{proof}

The estimate \eqref{eqHigherHoelder:CsRegularity} is inhomogeneous due to the appearance of the summand $1$ and the exponent $\theta$. We will now show that these two parts are, in fact, necessary for a regularity estimate of the form \eqref{eqHigherHoelder:CsRegularity} for all Young functions exhibiting linear growth at infinity. Let us first consider the necessity of the exponent $\theta>1$. In fact, necessity comes from the linear growth setting and not just from the nonlocality and the tail contributions.

\begin{ex}\label{exHigherHoelder:FailureThetaOne}
    Let us claim that, for any Young function $\varphi$ that is admissible for Theorem \ref{thmHigherHoelder:CsRegularity}, $d=2$, $k\equiv 1$, $R=1$, and $x_0=0$, the estimate
    \begin{align}\label{eqHigherHoelder:ExampleEstimate}
        [u]_{\hold^{0,s}(\ball_1)}\leq C\left(1+\fint_{\ball_2}|u(x)|\dx\right)
    \end{align}
    fails for any uniform constant $C>0$, where $u\in\sobo_\loc^{s,\varphi}(\ball_2)$ is any local weak solution of $\L u=0$ in $\ball_2$.

    We assume for contradiction that \eqref{eqHigherHoelder:ExampleEstimate} holds true for some constant $C$ that is independent of $u$. For $n\geq 1$, let $u_n\in\V^{s,\varphi}(\ball_2)$ be a minimizer of $\Phi$ with Dirichlet exterior data $u_n=n\indicator_{\{x_1>0\}}$ in $\Rd\setminus \ball_2$. By Proposition \ref{propPre:EulerLagrange} and  Lemma \ref{lemPre:MaximumPrinciple}, applied to $u_n-n/2$, we have $0\leq u_n\leq n$ in $\Rd$. Then the normalized function $v_n=\frac{u_n}{n}$ minimizes the functional
    \begin{align*}
        \Phi_n(v)=\frac{1}{n}\iint_{(\ball_2^c\times \ball_2^c)^c}\varphi\left(n\frac{|v(x)-v(y)|}{|x-y|^s}\right)\frac{\dx\dy}{|x-y|^d}
    \end{align*}
    among all functions $v\in\V^{s,\varphi}(\ball_2)$ with $v=\indicator_{\{x_1>0\}}$ outside $\ball_2$. Let us prove that $\{v_n\}_n$ is bounded in $\sobo^{s,\varphi}(\ball_2)$. Using the minimization property, \eqref{eqPre:YoungProperty1}, and \eqref{eqPre:LinearGrowth}, we get
    \begin{align}\label{eqHigherHoelder:ExamplePerimeterEstimate}
        \Phi_n(v_n)\leq\Phi_n(\indicator_{\{x_1>0\}})\leq\varphi^\prime(\infty)\iint_{(\ball_2^c\times \ball_2^c)^c}\frac{|\indicator_{\{x_1>0\}}-\indicator_{\{y_1>0\}}|}{|x-y|^{d+s}}\dx\dy\eqqcolon P.
    \end{align}
    Thus, \eqref{eqPre:OrliczGrowth} yields
    \begin{align*}
        \int\limits_{\ball_2}\int\limits_{\ball_2}\varphi\left(\frac{|v_n(x)-v_n(y)|}{|x-y|^s}\right)\frac{\dx\dy}{|x-y|^d}\leq\int\limits_{\ball_2}\int\limits_{\ball_2}\frac{1}{n}\varphi\left(n\frac{|v_n(x)-v_n(y)|}{|x-y|^s}\right)\frac{\dx\dy}{|x-y|^d}\leq\Phi_n(v_n)\leq P.
    \end{align*}
    By Proposition \ref{propPre:CompactEmbedding}, it follows that, up to a subsequence, $v_n\to v$ in $\lebe^1(\ball_2)$ for some function $v\in\lebe^1(\ball_2)$. First, extend $v$ to $\Rd$ by setting $v=\indicator_{\{x_1>0\}}$ outside $\ball_2$. Then by Fatou's lemma, we know that $v\in\V^{s,\varphi}(\ball_2)$. Let us prove that $v=\indicator_{\{x_1>0\}}$ also in $\ball_2$. Define the functional $J$ on $\lebe^1(\ball_2)$ by
    \begin{align*}
        J(w)=\varphi^\prime(\infty)\iint_{(\ball_2^c\times \ball_2^c)^c}\frac{|w(x)-w(y)|}{|x-y|^{d+s}}\dx\dy
    \end{align*}
    if $w$, extended by $w=\indicator_{\{x_1>0\}}$ in $\ball_2^c$, belongs to $\V^{s,1}(\ball_2)$, and $J(w)=\infty$ otherwise. Let us prove that $J(v)\leq P$. By Lemma \ref{lemPre:YoungProperties}\ref{itemPre:YoungPropertyMonotonicity}, we have
    \begin{align*}
        \frac{\varphi(nt)}{n}\geq\frac{\varphi(mt)}{m} \enspace\text{for all}\ t\geq 0\ \text{and}\ n\geq m,
    \end{align*}
    which implies $\Phi_n(v_n)\geq\Phi_m(v_n)$. Then Fatou's lemma gives
    \begin{align*}
        \liminf_{n\to\infty}\Phi_n(v_n)&\geq\frac{1}{m}\liminf_{n\to\infty}\iint_{(\ball_2^c\times \ball_2^c)^c}\varphi\left(m\frac{|v_n(x)-v_n(y)}{|x-y|^s}\right)\frac{\dx\dy}{|x-y|^d} \\
        &\geq\frac{1}{m}\iint_{(\ball_2^c\times \ball_2^c)^c}\varphi\left(m\frac{|v(x)-v(y)|}{|x-y|^s}\right)\frac{\dx\dy}{|x-y|^d}
    \end{align*}
    for all integers $m\geq 1$. Letting $m\to\infty$, we obtain by the monotone convergence theorem that
    \begin{align*}
        \liminf_{n\to\infty}\Phi_n(v_n)\geq\varphi^\prime(\infty)\iint_{(\ball_2^c\times \ball_2^c)^c}\frac{|v(x)-v(y)|}{|x-y|^s}\frac{\dx\dy}{|x-y|^d}=J(v),
    \end{align*}
    whence $J(v)\leq P$ by \eqref{eqHigherHoelder:ExamplePerimeterEstimate}. At this stage, $v=\mathbbm{1}_{\{x_{1}>0\}}$ follows from the uniqueness result of Pagliari, see \cite[Theorem 1.1]{Pagliari2020}. To keep our paper self-contained, we give a direct proof in our particular setting based on the method from \cite{Pagliari2020}: We may write
    \begin{align}
        J(v)&\geq\varphi^\prime(\infty)\iint_{(\ball_2^c\times \ball_2^c)^c}\frac{x_1-y_1}{|x_1-y_1|}\frac{v(x)-v(y)}{|x-y|^{d+s}}\dx\dy \nonumber \\
        &=\varphi^\prime(\infty)\iint_{(\ball_2^c\times \ball_2^c)^c}\frac{x_1-y_1}{|x_1-y_1|}\frac{\indicator_{\{x_1>0\}}-\indicator_{\{y_1>0\}}}{|x-y|^{d+s}}\dx\dy \nonumber \\
        &=\varphi^\prime(\infty)\iint_{(\ball_2^c\times \ball_2^c)^c}\frac{|\indicator_{\{x_1>0\}}-\indicator_{\{y_1>0\}}|}{|x-y|^{d+s}}\dx\dy=P. \label{eqHigherHoelder:ExampleLowerBoundFunctional}
    \end{align}
    In the second step, we used that $w=v-\indicator_{\{x_1>0\}}\in\sobo_0^{s,1}(\ball_2)$ satisfies
    \begin{align*}
        \iint_{(\ball_2^c\times \ball_2^c)^c}\frac{x_1-y_1}{|x_1-y_1|}\frac{w(x)-w(y)}{|x-y|^{d+s}}\dx\dy&=\intd\intd\frac{h_1}{|h_1|}\frac{w(x+h)-w(x)}{|h|^{d+s}}\d h\dx \\
        &=\intd\frac{h_1}{|h_1|}\left(\intd w(x+h)\dx-\intd w(x)\dx\right)\frac{\d h}{|h|^{d+s}}=0
    \end{align*}
    by another change of variables. In fact, since $J(v)<\infty$, we know that $v\in\V^{s,1}(\ball_2)$ and thus, $w\in\sobo_0^{s,1}(\ball_2)$. Hence, we found that $J(v)=P$ and in the computation \eqref{eqHigherHoelder:ExampleLowerBoundFunctional}, we have to have equality everywhere, which means that
    \begin{align}\label{eqHigherHoelder:ExampleNecessaryCondition}
        |v(x)-v(y)|=\frac{x_1-y_1}{|x_1-y_1|}(v(x)-v(y))
    \end{align}
    for almost all $(x,y)\in(\ball_2^c\times\ball_2^c)^c$. We claim that necessarily $v=\indicator_{\{x_1>0\}}$ also in $\ball_2$. Fix some $x\in\ball_2$ with $x_1>0$. Take any $y\in\ball_2^c$ with $0<y_1<x_1$. Then \eqref{eqHigherHoelder:ExampleNecessaryCondition} implies that
    \begin{align*}
        0\leq |v(x)-v(y)|=\frac{x_1-y_1}{|x_1-y_1|}(v(x)-v(y))=v(x)-1,
    \end{align*}
    i.e., $v(x)\geq 1$. Similarly, taking $y\in\ball_2^c$ with $y_1>x_1$ gives
    \begin{align*}
        0\leq |v(x)-v(y)|=\frac{x_1-y_1}{|x_1-y_1|}(v(x)-v(y))=-(v(x)-1),
    \end{align*}
    that is, $v(x)\leq 1$. Hence, $v(x)=1$ for almost all $x\in\ball_2$ with $x_1>0$. Analogously, we can prove that $v(x)=0$ for almost all $x\in\ball_2$ with $x_1<0$. In particular, we have found that $v=\indicator_{\{x_1>0\}}$ in $\ball_2$.

    On the other hand, it follows from \eqref{eqHigherHoelder:ExampleEstimate} that
    \begin{align*}
        [v_n]_{\hold^{0,s}(\ball_1)}=\frac{1}{n}[u_n]_{\hold^{0,s}(\ball_1)}\leq\frac{C}{n}\left(1+\|u_n\|_{\lebe^\infty(\ball_2)}\right)\leq C\left(\frac{1}{n}+1\right)\leq 2C,
    \end{align*}
    which is uniform in $n$, whence $v\in\hold^{0,s}(\ball_1)$, which is a contradiction as $v$ possesses a jump.
\end{ex}

Once we know that the exponent $\theta>1$ is necessary for \eqref{eqHigherHoelder:CsRegularity}, the additional $1$ becomes necessary due to the following scaling argument.

\begin{ex}\label{exHigherHoelder:FailureAdditiveOne}
    We claim that, for any Young function $\varphi$ that is admissible for Theorem \ref{thmHigherHoelder:CsRegularity}, $k\equiv 1$, and any exponent $\theta>1$, the estimate
    \begin{align}\label{eqHigherHoelder:SecondExampleAssumption}
        [u]_{\hold^{0,s}(\ball_1(x_0))}\leq C\left(\fint_{\ball_2(x_0)}|u(x)|\dx\right)^\theta
    \end{align}
    fails for any uniform constant $C>0$, where $u\in\sobo_\loc^{s,\varphi}(\ball_2(x_0))$ is any local weak solution of $\L u=0$ in $\ball_2(x_0)$.

    Again, we prove this by contradiction, i.e.,  we assume that \eqref{eqHigherHoelder:SecondExampleAssumption} holds true for some $C>0$ that does not depend on $u$ or $x_0$. By the same calculation as in \cite[Lemma 4.1, Lemma 4.2]{FSV22}, we find that the function $u(x)=(x_1)_+^s$, $x\in\Rd$, solves the equation
    \begin{align*}
        \pv\intd\tilde{\varphi}^\prime\left(\frac{|u(x)-u(y)|}{|x-y|^s}\right)\frac{u(x)-u(y)}{|u(x)-u(y)|}\frac{\dy}{|x-y|^{d+s}}=0 \enspace\text{weakly in}\ (0,\infty)\times\R^{d-1}
    \end{align*}
    for any Young function $\tilde{\varphi}$ satisfying the assumptions in this section. Given any integer $n\geq 1$, let us apply this observation for $\tilde{\varphi}=n\varphi(\cdot/n)$, which also results in a Young function. We obtain that
    \begin{align*}
        \pv\intd\varphi^\prime\left(\frac{|u(x)-u(y)|}{n|x-y|^s}\right)\frac{u(x)-u(y)}{|u(x)-u(y)|}\frac{\dy}{|x-y|^{d+s}}=0 \enspace\text{weakly in}\ (0,\infty)\times\R^{d-1}.
    \end{align*}
    In other words, we found that $u_n=u/n$ is a local weak solution to $\L u=0$ in $(0,\infty)\times\R^{d-1}$. Choose $x_0$ such that $\ball_2(x_0)\subseteq(0,\infty)\times\R^{d-1}$. Then \eqref{eqHigherHoelder:SecondExampleAssumption} yields
    \begin{align*}
        \frac{1}{n}[u]_{\hold^{0,s}(\ball_1(x_0))}=[u_n]_{\hold^{0,s}(\ball_1(x_0))}\leq C\left(\fint_{\ball_2(x_0)}|u_n(x)|\dx\right)^\theta=\frac{C}{n^\theta}\left(\fint_{\ball_2(x_0)}|u(x)|\dx\right)^\theta,
    \end{align*}
    whence
    \begin{align*}
        n^{\theta-1}\leq\frac{C\left(\fint_{\ball_2(x_0)}|u(x)|\dx\right)^\theta}{[u]_{\hold^{0,s}(\ball_1(x_0))}}.
    \end{align*}
    Since $\theta>1$, we obtain a contradiction by choosing $n$ sufficiently large.
\end{ex}

A tail term as in Remark \ref{remLocBd:Tail}, if included inside the power $\theta$, would change neither contradiction. In fact, in Example \ref{exHigherHoelder:FailureThetaOne}, the tail is bounded by $Cn$, whereas it is bounded by $C/n$ for the sequence in Example \ref{exHigherHoelder:FailureAdditiveOne}.

The same strategy also works to prove the optimality of the estimates in the local case, e.g., for results in \cite{BeckGmeinederSchaeffner2026}. The optimality provided by Example \ref{exHigherHoelder:FailureThetaOne} and Example \ref{exHigherHoelder:FailureAdditiveOne} turns out to be new even in the local setting.

Since Theorem \ref{thmHigherHoelder:HoelderIteration} can be applied for $\gamma=s$, we can improve the regularity of weak solutions further.

\begin{cor}\label{corHigherHoelder:Result}
    Let $u\in\sobo_\loc^{s,\varphi}(\Omega)$ be a local weak solution to $\L u=0$ in $\Omega$. Then, for any $\alpha\in(0,\min\{2s,1\})$, we have $u\in\hold_\loc^{0,\alpha}(\Omega)$ and furthermore, for any ball $\ball_{2R}(x_0)\Subset\Omega$, the estimate
    \begin{align*}
        [u]_{\hold^{0,\alpha}(\ball_R(x_0))}\leq CR^{s-\alpha}\left(1+R^{-s}\fint_{\ball_{2R}(x_0)}|u(x)|\dx\right)^\theta
    \end{align*}
    holds true for some $C=C(d,s,\lambda,\Lambda,\mu,\alpha)>0$ and some $\theta=\theta(\mu)>1$.
\end{cor}

\begin{proof}
    If $\alpha\leq s$, the result follows immediately from Theorem \ref{thmHigherHoelder:CsRegularity}. Assume that $\alpha\in(s,\min\{2s,1\})$. Let $\theta\geq 1$ be the exponent from Theorem \ref{thmHigherHoelder:CsRegularity}. We will use Theorem \ref{thmHigherHoelder:HoelderIteration} for $\gamma=s$ and
    \begin{align*}
        M=CR^s\left(1+R^{-s}\fint_{\ball_{2R}(x_0)}|u(x)|\dx\right)^\theta,
    \end{align*}
    where $C$ is chosen to be the sum of the constants in \eqref{eqLocBd:ResultCor} and \eqref{eqHigherHoelder:CsRegularity}. In particular, we have $\|u\|_{\lebe^\infty(\ball_R(x_0))}\leq M$ by Corollary \ref{corLocBd:Result}. Since $(2-\mu)s+s\mu=2s$, any $\gamma^\prime=\alpha\in(s,\min\{2s,1\})$ is admissible for Theorem \ref{thmHigherHoelder:HoelderIteration}. We obtain
    \begin{align*}
        [u]_{\hold^{0,\alpha}(\ball_{R/4}(x_0))}&\leq CR^{s-\alpha}\left(1+\frac{M}{R^s}\right)^\mu \\
        &\leq CR^{s-\alpha}\left(1+\left(1+R^{-s}\fint_{\ball_{2R}(x_0)}|u(x)|\dx\right)^\theta\right)^\mu \\
        &\leq CR^{s-\alpha}\left(1+R^{-s}\fint_{\ball_{2R}(x_0)}|u(x)|\dx\right)^{\theta\mu}.
    \end{align*}
    Using one more covering argument and replacing $\theta\mu$ by $\theta$, we arrive at the desired result.
\end{proof}
\begin{proof}[Proof of Theorem \ref{thmIntro:Hoelder}]
This is immediate from Corollary \ref{corHigherHoelder:Result}. 
\end{proof}

\section{Gradient regularity}\label{sec:Gradient}

In this section, we will use the Hölder regularity of solutions from the previous section in order to bootstrap the regularity further. We will not obtain uniform estimates in this section, but qualitative statements. Hence, it is possible to assume that $\varphi(1)=1$ for the moment. 

We maintain the assumption that $\varphi$ is a Young function with $\varphi^\prime(\infty)\leq\Lambda$ and assume that $\varphi\in\hold^2([0,\infty))$ satisfies $\varphi^\prime(0)=0$ and
\begin{align*}
    \frac{\lambda}{(1+t^2)^\frac{\mu}{2}}\leq\varphi^{\prime\prime}(t)\leq\Lambda \enspace\text{for all}\ t\geq 0
\end{align*}
for some $\mu\in(1,2)$. We also keep the assumptions on the kernel $k$, namely \eqref{eqPre:KernelAssumption} and the translation-invariance $k(x,y)=k(x-y)$.

In the previous section, we have proved $\hold_\loc^{0,s}$-regularity of local weak solutions to $\L u=0$. If we formally differentiate the Euler--Lagrange equation with respect to $x_i$, we obtain the equation
\begin{align}\label{eqGradient:FormallyDifferentiatedEquation}
    \pv\intd\varphi^{\prime\prime}\left(\frac{|u(x)-u(y)|}{|x-y|^s}\right)\frac{\partial_iu(x)-\partial_iu(y)}{|x-y|^{d+2s}}k(x-y)\dy=0\enspace\text{in}\ \Omega.
\end{align}
Assume that $u\in\hold^{0,s}(\Omega)\cap\lebe^\infty(\Rd)$ and fix any open set $\Omega^\prime\Subset\Omega$. Then, for $x\in\Omega^\prime$ and $y\in\Rd$, we have
\begin{align*}
    \frac{|u(x)-u(y)|}{|x-y|^s}\leq L
\end{align*}
with $L$ depending on $u$, $\Omega$, and $\Omega^\prime$. In particular, we found that the operator in \eqref{eqGradient:FormallyDifferentiatedEquation} is uniformly elliptic, i.e.,
\begin{align*}
    \frac{\lambda^2}{(1+L^2)^\frac{\mu}{2}}\leq\varphi^{\prime\prime}\left(\frac{|u(x)-u(y)|}{|x-y|^s}\right)k(x-y)\leq\Lambda^2.
\end{align*}
Hence, $\partial_iu$ solves a uniformly elliptic nonlocal, linearized equation in $\Omega^\prime$. Thus, we could deduce that $\nabla u\in\hold_\loc^{0,\alpha}(\Omega^\prime)$ and then $u\in\hold_\loc^{1,\alpha}(\Omega)$ using De Giorgi--Nash--Moser theory for nonlocal elliptic equations. However, knowing only $u\in\hold_\loc^{0,s}$, the differentiation of the equation is not justified because $\nabla u$ does not exist in a weak sense in general.

Let us define weak solutions for linear fractional Laplace-type equations.

\begin{defi}
    Given a measurable, symmetric, and bounded function $j\colon\Rd\times\Rd\to\R$, we say that a function $u\in\sobo^{s,2}(\Rd)$ \emph{solves the equation}
    \begin{align*}
        \pv\intd\frac{u(x)-u(y)}{|x-y|^{d+2s}}j(x,y)\dy=f(x) \enspace\text{for}\ x\in\Omega
    \end{align*}
    \emph{weakly} for some $f\in\lebe^2(\Omega)$ if, for any $\psi\in\sobo_0^{s,2}(\Omega)$, it holds
    \begin{align}\label{eqGradient:DefSol}
        \intd\intd\frac{(u(x)-u(y))(\psi(x)-\psi(y))}{|x-y|^{d+2s}}j(x,y)\dx\dy=2\int_\Omega f(x)\psi(x)\dx.
    \end{align}
\end{defi}

We will now present a rigorous argument to prove $\hold^{1,\alpha}$-regularity and even higher regularity. Let us first derive an equation for discrete differences $\delta_hu$ in a weak sense, using a similar approach as in \cite[Lemma 3.1]{DKLN25}.

\begin{lemma}\label{lemGradient:EquationDifference}
    Let $u\in\sobo_\loc^{s,\varphi}(\ball_{6R}(x_0))\cap\lebe^\infty(\Rd)$ be a local weak solution to $\L u=0$ in $\ball_{6R}(x_0)$. Assume that $k$ satisfies
    \begin{align}\label{eqGradient:AssumptionKernel}
        \int_{\Rd\setminus \ball_{2r}}\left|\frac{k(z+h)}{|z+h|^{d+s}}-\frac{k(z)}{|z|^{d+s}}\right|\dz\leq\C\frac{|h|^\alpha}{r^{s+\alpha}} \enspace\text{for all} \ 0<r\leq R\ \text{and}\ h\in \ball_r
    \end{align}
    for some $\alpha\in(0,1]$ and $\C>0$. Let $\eta\in\hold_c^\infty(\ball_{4R}(x_0))$ satisfy $0\leq\eta\leq 1$ in $\Rd$, $\eta\equiv 1$ on $\ball_{3R}(x_0)$, and $|\nabla\eta|\leq c/R$ for some $c=c(d)>0$. Fix some $h\in \ball_R$ and define
    \begin{align}\label{eqGradient:EquationDifferenceDefinitionKernel}
        j_h(x,y)=\eta(x)\eta(y)A_h(x,y)k(x-y),
    \end{align}
    where $A_h$ is given by \eqref{eqHigherHoelder:DefinitionAh}. Then the function $v_h=\eta\delta_hu$ solves the equation
    \begin{align}\label{eqGradient:EquationVh}
        \pv\intd\frac{v_h(x)-v_h(y)}{|x-y|^{d+2s}}j_h(x,y)\dy=f_h(x) \enspace\text{for all}\ x\in \ball_R(x_0)
    \end{align}
    weakly, where $f_h\in\lebe^\infty(\ball_R(x_0))$ is some function satisfying
    \begin{align}\label{eqGradient:EquationVhEstimateRHS}
        \|f_h\|_{\lebe^\infty(\ball_R(x_0))}\leq C\left(\frac{\|\delta_hu\|_{\lebe^\infty(\ball_{4R}(x_0))}}{R^{2s}}+\left(1+\frac{\|u\|_{\lebe^\infty(\Rd)}}{R^s}\right)\frac{|h|^\alpha}{R^{s+\alpha}}\right)
    \end{align}
    for some $C=C(d,s,\Lambda,\C)>0$.
\end{lemma}

\begin{proof}
    First, let us notice that $j_h(x,y)=j_h(y,x)$ and 
    \begin{align}\label{eqGradient:BoundKernel}
    0\leq j_h(x,y)\leq\Lambda^2 \enspace\text{for almost all}\ x,y\in\Rd.
    \end{align}

    By density, it suffices to use $\psi\in\hold_c^\infty(\ball_R(x_0))$ as a test function in \eqref{eqGradient:DefSol}. Let us use $\delta_{-h}\psi$ as a test function for the equation for $u$, which yields
    \begin{align}
        0&=\intd\intd A\left(\frac{u(x)-u(y)}{|x-y|^s}\right)\frac{\delta_{-h}\psi(x)-\delta_{-h}\psi(y)}{|x-y|^{d+s}}k(x-y)\dx\dy \nonumber \\
        &=\intd\intd\eta(x)\eta(y)A\left(\frac{u(x)-u(y)}{|x-y|^s}\right)\frac{\delta_{-h}\psi(x)-\delta_{-h}\psi(y)}{|x-y|^{d+s}}k(x-y)\dx\dy \nonumber \\
        &\quad +\intd\intd(1-\eta(x)\eta(y))A\left(\frac{u(x)-u(y)}{|x-y|^s}\right)\frac{\delta_{-h}\psi(x)-\delta_{-h}\psi(y)}{|x-y|^{d+s}}k(x-y)\dx\dy \nonumber \\
        &\eqqcolon I+II. \label{eqGradient:EquationVhTest}
    \end{align}
    Let us first consider the term $II$ and fix some $x,y\in\Rd$. If $x,y\in \ball_{3R}(x_0)$, then $1-\eta(x)\eta(y)=0$. If $x,y\notin \ball_{3R}(x_0)$, then $\delta_{-h}\psi(x)-\delta_{-h}\psi(y)=0$. Assume now that $x\in \ball_{3R}(x_0)$, but $y\notin \ball_{3R}(x_0)$, which means
    \begin{align*}
        (1-\eta(x)\eta(y))(\delta_{-h}\psi(x)-\delta_{-h}\psi(y))=(1-\eta(y))\delta_{-h}\psi(x).
    \end{align*}
    By symmetry, we observe that
    \begin{align}
        II&=2\intd\intd(1-\eta(y))A\left(\frac{u(x)-u(y)}{|x-y|^s}\right)\frac{k(x-y)}{|x-y|^{d+s}}\dy\delta_{-h}\psi(x)\dx \nonumber \\
        &=2\intd\intd(1-\eta(y))\left(A\left(\frac{u(x+h)-u(y)}{|x+h-y|^s}\right)\frac{k(x+h-y)}{|x+h-y|^{d+s}}\right. \nonumber \\
        &\qquad\qquad\qquad\qquad\qquad\qquad\qquad\left.-A\left(\frac{u(x)-u(y)}{|x-y|^s}\right)\frac{k(x-y)}{|x-y|^{d+s}}\right)\dy\,\psi(x)\dx \label{eqGradient:EquationVhTermII}
    \end{align}
    by using discrete integration by parts. For the term $I$, we use integration by parts in both variables, that is,
    \begin{align}
        I&=\intd\intd D_h\left(\eta(x)\eta(y)A\left(\frac{u(x)-u(y)}{|x-y|^s}\right)\right)\frac{\psi(x)-\psi(y)}{|x-y|^{d+s}}k(x-y)\dx\dy \nonumber \\
        &=\intd\intd D_h(\eta(x)\eta(y))A\left(\frac{u(x+h)-u(y+h)}{|x-y|^s}\right)\frac{\psi(x)-\psi(y)}{|x-y|^{d+s}}k(x-y)\dx\dy \nonumber \\
        &\quad +\intd\intd\eta(x)\eta(y)D_hA\left(\frac{u(x)-u(y)}{|x-y|^s}\right)\frac{\psi(x)-\psi(y)}{|x-y|^{d+s}}k(x-y)\dx\dy\eqqcolon I_1+I_2. \label{eqGradient:EquationVhTermI}
    \end{align}
    We can perform the same calculations as in the proof of Proposition \ref{propHigherHoelder:DiffCaccioppoli} to obtain, using also the definition of $j_h$, that
    \begin{align*}
        I_2&=\intd\intd\frac{(\delta_hu(x)-\delta_hu(y))(\psi(x)-\psi(y))}{|x-y|^{d+2s}}j_h(x,y)\dx\dy \\
        &=\intd\intd\frac{(\eta(x)\delta_hu(x)-\eta(y)\delta_hu(y))(\psi(x)-\psi(y))}{|x-y|^{d+2s}}j_h(x,y)\dx\dy \\
        &\quad +\intd\intd\frac{((1-\eta(x))\delta_hu(x)-(1-\eta(y))\delta_hu(y))(\psi(x)-\psi(y))}{|x-y|^{d+2s}}j_h(x,y)\dx\dy.
    \end{align*}
    The first term is exactly the term we are looking for. For the second term on the right-hand side, note that $(1-\eta)\delta_hu$ and $\psi$ have disjoint supports, which means that
    \begin{align}
        I_2&=\intd\intd\frac{(v_h(x)-v_h(y))(\psi(x)-\psi(y))}{|x-y|^{d+2s}}j_h(x,y)\dx\dy \nonumber \\
        &\quad -2\intd\intd (1-\eta(y))\delta_hu(y)\frac{j_h(x,y)}{|x-y|^{d+2s}}\dy\,\psi(x)\dx. \label{eqGradient:EquationVhTermI2}
    \end{align}
    It remains to treat the term $I_1$. Fix again $x,y\in\Rd$. It is clear that if $x,y\notin \ball_R(x_0)$, then $\psi(x)-\psi(y)=0$. On the other hand, if both $x,y\in \ball_R(x_0)$, we know that $D_h(\eta(x)\eta(y))=1-1=0$. By symmetry, it suffices to consider $x\in \ball_R(x_0)$ and $y\notin \ball_R(x_0)$, i.e., 
    \begin{align}\label{eqGradient:EquationVhTermI1}
        I_1=2\int_{\ball_R(x_0)}\int_{\Rd\setminus \ball_R(x_0)}\delta_h\eta(y)A\left(\frac{u(x+h)-u(y+h)}{|x-y|^s}\right)\frac{k(x-y)}{|x-y|^{d+s}}\dy\,\psi(x)\dx.
    \end{align}
    Since $v_h\in\sobo^{s,2}(\Rd)$, we can conclude from \eqref{eqGradient:EquationVhTest}, \eqref{eqGradient:EquationVhTermII}, \eqref{eqGradient:EquationVhTermI}, \eqref{eqGradient:EquationVhTermI2}, and \eqref{eqGradient:EquationVhTermI1} that $v_h$ solves \eqref{eqGradient:EquationVh} in the weak sense with right-hand side
    \begin{align}
        f_h(x)&=\intd(1-\eta(y))\delta_hu(y)\frac{j_h(x,y)}{|x-y|^{d+2s}}\dy \nonumber \\
        &\quad -\int_{\Rd\setminus \ball_R(x_0)}\delta_h\eta(y)A\left(\frac{u(x+h)-u(y+h)}{|x-y|^s}\right)\frac{k(x-y)}{|x-y|^{d+s}}\dy \nonumber  \\
        &\quad -\intd(1-\eta(y))\left(A\left(\frac{u(x+h)-u(y)}{|x+h-y|^s}\right)\frac{k(x+h-y)}{|x+h-y|^{d+s}}\right. \nonumber \\
        &\qquad\qquad\qquad\qquad\qquad\qquad\left.-A\left(\frac{u(x)-u(y)}{|x-y|^s}\right)\frac{k(x-y)}{|x-y|^{d+s}}\right)\dy \nonumber \\
        &\eqqcolon f_h^1(x)+f_h^2(x)+f_h^3(x). \label{eqGradient:RightHandSide}
    \end{align}
    Let us estimate $f_h$ in $\lebe^\infty(\ball_R(x_0))$. Fix $x\in \ball_R(x_0)$. By \eqref{eqGradient:BoundKernel} and the fact that $(1-\eta)j_h(x,\cdot)$ is supported in $\ball_{4R}(x_0)\setminus \ball_{3R}(x_0)$, we have
    \begin{align*}
        |f_h^1(x)|\leq C\int_{\ball_{4R}(x_0)\setminus \ball_{3R}(x_0)}|\delta_hu(y)|\frac{\dy}{|x-y|^{d+2s}}\leq C\frac{\|\delta_hu\|_{\lebe^\infty(\ball_{4R}(x_0))}}{R^{2s}}.
    \end{align*}
    Using the regularity of $\eta$, the upper bound on $k$, and the fact that $\varphi$ is Lipschitz continuous, we obtain
    \begin{align*}
        |f_h^2(x)|\leq C\int_{\Rd\setminus \ball_R(x_0)}|\delta_h\eta(y)|\frac{\dy}{|x-y|^{d+s}}\leq C\frac{|h|^\alpha}{R^{s+\alpha}}.
    \end{align*}
    Finally, we need to handle $f_h^3$. We split the integrand into two terms, namely,
    \begin{align*}
        &\left|A\left(\frac{u(x+h)-u(y)}{|x+h-y|^s}\right)\frac{k(x+h-y)}{|x+h-y|^{d+s}}-A\left(\frac{u(x)-u(y)}{|x-y|^s}\right)\frac{k(x-y)}{|x-y|^{d+s}}\right| \\
        &\quad\leq\varphi^\prime\left(\frac{|u(x+h)-u(y)|}{|x+h-y|^s}\right)\left|\frac{k(x+h-y)}{|x+h-y|^{d+s}}-\frac{k(x-y)}{|x-y|^{d+s}}\right| \\
        &\quad\quad +\left|A\left(\frac{u(x+h)-u(y)}{|x+h-y|^s}\right)-A\left(\frac{u(x)-u(y)}{|x-y|^s}\right)\right|\frac{k(x-y)}{|x-y|^{d+s}}.
    \end{align*}
    The first term can be controlled using \eqref{eqGradient:AssumptionKernel}. For the second term, note that $A$ is Lipschitz continuous with Lipschitz constant at most $\Lambda$ and thus,
    \begin{align*}
        |f_h^3(x)|\leq C\frac{|h|^\alpha}{R^{s+\alpha}}+C\int_{\Rd\setminus \ball_{3R}(x_0)}\left|\frac{u(x+h)-u(y)}{|x+h-y|^s}-\frac{u(x)-u(y)}{|x-y|^s}\right|\frac{\dy}{|x-y|^{d+s}}.
    \end{align*}
    Note that
    \begin{align*}
        &\left|\frac{u(x+h)-u(y)}{|x+h-y|^s}-\frac{u(x)-u(y)}{|x-y|^s}\right| \\
        &\quad\leq\frac{|u(x+h)-u(x)|}{|x+h-y|^s}+|u(x)-u(y)|\left|\frac{1}{|x+h-y|^s}-\frac{1}{|x-y|^s}\right| \\
        &\quad\leq\frac{\|\delta_hu\|_{\lebe^\infty(\ball_R(x_0))}}{|x+h-y|^s}+2\|u\|_{\lebe^\infty(\Rd)}\frac{|h|}{\min\{|x+h-y|^{1+s},|x-y|^{1+s}\}}
    \end{align*}
    for any $y\in\Rd\setminus \ball_{3R}(x_0)$, where we used that the kernel $|z|^{-s}$ is smooth away from the origin. Hence,
    \begin{align*}
        |f_h^3(x)|\leq C\frac{|h|^\alpha}{R^{s+\alpha}}+C\frac{\|\delta_hu\|_{\lebe^\infty(\ball_R(x_0))}}{R^{2s}}+C\|u\|_{\lebe^\infty(\Rd)}\frac{|h|}{R^{1+2s}}.
    \end{align*}
    Finally, by estimating $|h|^{1-\alpha}<R^{1-\alpha}$, we have established \eqref{eqGradient:EquationVhEstimateRHS} and the proof is complete.
\end{proof}

Let us state a theorem from \cite{Now21}, which we adjusted to our setting.

\begin{prop}\label{propGradient:NowakResult}
    Let $\Omega\subseteq\Rd$ be an open set and $j\colon\Rd\times\Rd\to[0,\infty)$ be a measurable function satisfying $j(x,y)=j(y,x)$ and
    \begin{align}\label{eqGradient:LocalEllipticity}
        \lambda\indicator_{\Omega\times\Omega}(x,y)\leq j(x,y)\leq\Lambda\quad\text{for almost all}\ x,y\in\Rd
    \end{align}
    for some $0<\lambda\leq\Lambda<\infty$. Assume also that
    \begin{align}\label{eqGradient:NowakResultAssumption}
        \lim_{h\to 0}\sup_{\substack{x,y\in K\\x\neq y}}|j(x+h,y+h)-j(x,y)|=0 \quad\text{for any compact set}\ K\subseteq\Omega.
    \end{align}
    Then any weak solution $u\in\sobo^{s,2}(\Rd)\cap\lebe^\infty(\Rd)$ of
    \begin{align*}
        \pv\intd\frac{u(x)-u(y)}{|x-y|^{d+2s}}j(x,y)\dy=f(x)\quad\text{for}\ x\in\Omega
    \end{align*}
    with $f\in\lebe^\infty(\Omega)$ satisfies $u\in\hold_\loc^{0,\alpha}(\Omega)$ for all $0<\alpha<\min\{2s,1\}$. Moreover, for any $x_0\in\Omega$ and $R>0$ such that $\ball_{3R}(x_0)\subseteq\Omega$, the estimate
    \begin{align*}
        [u]_{\hold^{0,\alpha}(\ball_R(x_0))}\leq\frac{C}{R^\alpha}\left(\|u\|_{\lebe^\infty(\Rd)}+R^{2s}\|f\|_{\lebe^\infty(\Omega)}\right)
    \end{align*}
    holds for some constant $C>0$ that only depends on $d$, $s$, $\alpha$, $\lambda$, $\Lambda$, and on the modulus of continuity of the expression in \eqref{eqGradient:NowakResultAssumption}.
\end{prop}

\begin{proof}
    If we had $j(x,y)\geq\lambda$ for almost all $x,y\in\Rd$, then the proposition would follow from \cite[Theorem 1.1]{Now21}. For general $j$, let us define
    \begin{align*}
        \tilde{j}(x,y)=\begin{cases}
            j(x,y), &\ (x,y)\in\Omega\times\Omega, \\
            \lambda, &\ (x,y)\notin\Omega\times\Omega.
        \end{cases}
    \end{align*}
    Then $\tilde{j}$ satisfies $\lambda\leq\tilde{j}\leq\Lambda$ globally and since $u$ satisfies
    \begin{align*}
        \pv\intd\frac{u(x)-u(y)}{|x-y|^{d+2s}}\tilde{j}(x,y)\dy=f(x)+g(x)\quad\text{for}\ x\in\ball_{2R}(x_0)
    \end{align*}
    with 
    \begin{align*}
        g(x)=\int_{\Rd\setminus\Omega}\frac{u(x)-u(y)}{|x-y|^{d+2s}}(\lambda-j(x,y))\dy
    \end{align*}
    in the weak sense, we can bound $g$ in $\lebe^\infty(\ball_{2R}(x_0))$ by
    \begin{align*}
        \|g\|_{\lebe^\infty(\ball_{2R}(x_0))}&\leq\sup_{x\in\ball_{2R}(x_0)}\int_{\Rd\setminus\ball_{3R}(x_0)}\frac{|u(x)-u(y)|}{|x-y|^{d+2s}}(\lambda+j(x,y))\dy \\
        &\leq\sup_{x\in\ball_{2R}(x_0)}\int_{\Rd\setminus\ball_R(x)}\frac{2\|u\|_{\lebe^\infty(\Rd)}}{|x-y|^{d+2s}}(\lambda+\Lambda)\dy\leq C\Lambda\frac{\|u\|_{\lebe^\infty(\Rd)}}{R^{2s}}<\infty.
    \end{align*}
    Hence, the result follows from an application of \cite[Theorem 1.1]{Now21} for the right-hand side $f+g$.
\end{proof}

We will also use the following standard result for Hölder spaces.

\begin{lemma}\label{lemGradient:HoelderSpacesGeneralResult}
    Let $\alpha,\beta\in(0,1]$ with $\alpha+\beta\neq 1$. Let $R>0$, $x_0\in\Rd$, and $u\in\lebe^\infty(\ball_{2R}(x_0))$. Assume that, for some $0<h_0<R$,
    \begin{align*}
        \sup_{0<|h|<h_0}\left\|\frac{\delta_hu}{|h|^\alpha}\right\|_{\hold^{0,\beta}(\ball_R(x_0))}<\infty.
    \end{align*}
    Then there exists some $C=C(d,\alpha,\beta)>0$ such that the following assertions hold true.
    \begin{enumerate}[label=(\alph*)]
        \item If $\alpha+\beta<1$, then $u\in\hold^{0,\alpha+\beta}(\ball_R(x_0))$ and
        \begin{align*}
            [u]_{\hold^{0,\alpha+\beta}(\ball_R(x_0))}\leq\frac{C}{h_0^{\alpha+\beta}}\|u\|_{\lebe^\infty(\ball_{2R}(x_0))}+C\sup_{0<|h|<h_0}\left\|\frac{\delta_hu}{|h|^\alpha}\right\|_{\hold^{0,\beta}(\ball_R(x_0))}.
        \end{align*} 
        \item If $\alpha+\beta>1$, then $u\in\hold^{1,\alpha+\beta-1}(\ball_R(x_0))$ and
        \begin{align*}
            [u]_{\hold^{1,\alpha+\beta-1}(\ball_R(x_0))}\leq\frac{C}{h_0^{\alpha+\beta}}\|u\|_{\lebe^\infty(\ball_{2R}(x_0))}+C\sup_{0<|h|<h_0}\left\|\frac{\delta_hu}{|h|^\alpha}\right\|_{\hold^{0,\beta}(\ball_R(x_0))}.
        \end{align*} 
    \end{enumerate}
\end{lemma}

\begin{proof}
    At unit scale, the proof is given in \cite[Appendix A]{FR22} and the above form can be obtained by scaling.
\end{proof}

Now, we are able to deduce higher gradient regularity of bounded local weak solutions.

\begin{thm}\label{thmGradient:FinalResult}
    Let $u\in\sobo_\loc^{s,\varphi}(\Omega)\cap\lebe^\infty(\Rd)$ be a local weak solution to $\L u=0$ in $\Omega$. Assume that, for some $R_0>0$, $k$ satisfies \eqref{eqGradient:AssumptionKernel} for $\alpha=1$ and $R=R_0$. Then, for any $0<\varepsilon<\min\{2s,1\}$, we have $u\in\hold_\loc^{1,\min\{2s,1\}-\varepsilon}(\Omega)$.
\end{thm}

\begin{proof}
    Fix $x_0\in\Omega$ and $0<R\leq R_0$ such that $\ball_{10R}(x_0)\Subset\Omega$. By Theorem \ref{thmHigherHoelder:CsRegularity}, we have $u\in\hold^{0,s}(\ball_{5R}(x_0))$ with
    \begin{align}\label{eqGradient:CsEstimate}
        [u]_{\hold^{0,s}(\ball_{5R}(x_0))}\leq C\left(1+R^{-s}\fint_{\ball_{10R}(x_0)}|u(x)|\dx\right)^\theta\leq C\left(1+\frac{\|u\|_{\lebe^\infty(\Rd)}}{R^s}\right)^\theta.
    \end{align}
    Given $r\in(0,R]$, let us choose a cutoff function $\eta_r\in\hold_c^\infty(\Rd)$ satisfying
    \begin{align*}
        \indicator_{\ball_{3r}(x_0)}\leq\eta_r\leq\indicator_{\ball_{4r}(x_0)} \and |\nabla\eta_r|\leq\frac{C}{r}
    \end{align*}
    for some dimensional constant $C>0$. Given $h\in \ball_r$, we know that, by Lemma \ref{lemGradient:EquationDifference}, the function $v_h^r=\eta_r\delta_hu$ solves \eqref{eqGradient:EquationVh} weakly in $\ball_r(x_0)$ with right-hand side $f_h^r$, where
    \begin{align*}
        \|f_h^r\|_{\lebe^\infty(\ball_r(x_0))}&\leq C\left(\frac{\|\delta_hu\|_{\lebe^\infty(\ball_{4r}(x_0))}}{r^{2s}}+\left(1+\frac{\|u\|_{\lebe^\infty(\Rd)}}{r^s}\right)\frac{|h|}{r^{1+s}}\right) \\
        &\leq C\left(1+\frac{\|u\|_{\lebe^\infty(\Rd)}}{r^s}\right)^\theta\frac{|h|^s}{r^{2s}}.
    \end{align*}
    The coefficients $j_h^r$, defined in \eqref{eqGradient:EquationDifferenceDefinitionKernel} for $R=r$, satisfy the following estimates. Recalling the definition of $A_h$ in \eqref{eqHigherHoelder:DefinitionAh}, we have, for $x,y\in \ball_r(x_0)$,
    \begin{align*}
        j_h^r(x,y)&=\eta_r(x)\eta_r(y)A_h(x,y)k(x-y) \\
        &=\int_0^1\varphi^{\prime\prime}\left(\left|t\frac{u(x+h)-u(y+h)}{|x-y|^s}+(1-t)\frac{u(x)-u(y)}{|x-y|^s}\right|\right)\dt\,k(x-y) \\
        &\geq\frac{\lambda}{\left(1+[u]_{\hold^{0,s}(\ball_{2r}(x_0))}^2\right)^\frac{\mu}{2}}\lambda\geq\frac{\lambda^2}{\left(1+[u]_{\hold^{0,s}(\ball_{5R}(x_0))}\right)^\mu}\geq\frac{c\lambda^2}{\left(1+R^{-s}\|u\|_{\lebe^\infty(\Rd)}\right)^{\theta\mu}}.
    \end{align*}
    On the other hand, for any $x,y\in\Rd$, it holds $j_h^r(x,y)\leq\Lambda^2$. Thus, the equation \eqref{eqGradient:EquationVh} is uniformly elliptic, with ellipticity constants depending on $d$, $s$, $\lambda$, $\Lambda$, $\mu$, $\C$, and the quantity $R^{-s}\|u\|_{\lebe^\infty(\Rd)}$. Quoting De Giorgi--Nash--Moser theory for linear nonlocal elliptic equations (see, e.g.,  \cite{Kas09,Coz17}), we have $v_h^R\in\hold^{0,\alpha}(\ball_{R/2}(x_0))$ for some $\alpha\in(0,s)$ and, by \eqref{eqGradient:CsEstimate},
    \begin{align*}
        [v_h^R]_{\hold^{0,\alpha}(\ball_{R/2}(x_0))}\leq\frac{C}{R^\alpha}\left(\|v_h^R\|_{\lebe^\infty(\Rd)}+R^{2s}\|f_h^R\|_{\lebe^\infty(\ball_R(x_0))}\right)\leq C|h|^s.
    \end{align*}
    Here, $\alpha$ and $C$ depend on structural constants, $R$, and $\|u\|_{\lebe^\infty(\Rd)}$. In particular, since they are independent of $|h|$, we can conclude that $u\in\hold^{0,s+\alpha}(\ball_{R/2}(x_0))$ by Lemma \ref{lemGradient:HoelderSpacesGeneralResult}. Next, we may use the equation for $v_h^{R/16}$, which holds on $\ball_{R/16}(x_0)$ if $h\in \ball_{R/16}$. Using the same arguments, we will obtain that $u\in\hold^{0,s+2\alpha}(\ball_{R/32}(x_0))$. Note that the Hölder exponent will not change as the ellipticity constants depend on $\|u\|_{\lebe^\infty(\Rd)}$ and $R$, which are fixed. We can iterate this process until we obtain Lipschitz regularity and then $u\in\hold^{1,\alpha}(\ball_{\sigma R}(x_0))$ for some portion $\sigma\in(0,1)$. The number of iteration steps is always finite and only depends on $\alpha$. In particular, we will obtain the estimates
    \begin{align*}
        \|\nabla u\|_{\lebe^\infty(\ball_{\sigma R}(x_0))}\leq C \and [\nabla u]_{\hold^{0,\alpha}(\ball_{\sigma R}(x_0))}\leq C,
    \end{align*}
    with $C$ again depending on $R$, $\|u\|_{\lebe^\infty(\Rd)}$, and structural constants.
    
    Define $\rho=\sigma R/16$. We want to make use of Proposition \ref{propGradient:NowakResult} to improve the regularity of $v_h^\rho$. To this end, we need to verify \eqref{eqGradient:NowakResultAssumption}. For $x,y\in \ball_\rho(x_0)$ and $l\in \ball_\rho$, we have
    \begin{align*}
        |j_h^\rho(x+l,y+l)-j_h^\rho(x,y)|=|A_h(x+l,y+l)\eta_\rho(x+l)\eta_\rho(y+l)-A_h(x,y)\eta_\rho(x)\eta_\rho(y)|k(x-y).
    \end{align*}
    Since $\varphi^{\prime\prime}$ is uniformly continuous on a bounded interval, we know that there exists a modulus of continuity $\omega\colon[0,\infty)\to[0,\infty)$ of $\varphi^{\prime\prime}$, depending on the $\hold^{0,1}$-norm of $u$, such that
    \begin{multline*}
        |A_h(x+l,y+l)-A_h(x,y)| \\
        \leq\int_0^1\omega\left(\left|t\left(\frac{u(x+h+l)-u(y+h+l)}{|x-y|^s}-\frac{u(x+h)-u(y+h)}{|x-y|^s}\right)\right.\right. \\
        \left.\left.+(1-t)\left(\frac{u(x+l)-u(y+l)}{|x-y|^s}-\frac{u(x)-u(y)}{|x-y|^s}\right)\right|\right)\dt.
    \end{multline*}
    By the fundamental theorem of calculus, we can rewrite
    \begin{align*}
        \left|\frac{u(x+l)-u(y+l)}{|x-y|^s}-\frac{u(x)-u(y)}{|x-y|^s}\right|&\leq\frac{|(u(x+l)-u(y+l))-(u(x)-u(y))|}{|x-y|^s} \\
        &\leq\frac{\int_0^1|x-y||\nabla u(x+\tau(y-x)+l)-\nabla u(x+\tau(y-x))|\d\tau}{|x-y|^s} \\
        &\leq[\nabla u]_{\hold^{0,\alpha}(\ball_{\sigma R}(x_0))}|x-y|^{1-s}|l|^\alpha\leq C|l|^\alpha,
    \end{align*}
    where we used that $u\in\hold^{1,\alpha}(\ball_{\sigma R}(x_0))$ in the last step. The same estimate holds true for the term including $h$, whence
    \begin{align*}
        |A_h(x+l,y+l)-A_h(x,y)|\leq C\omega(|l|^\alpha)\to 0 \enspace\text{as}\ l\to 0,
    \end{align*}
    uniformly in $h\in\ball_\rho$. We can conclude that \eqref{eqGradient:NowakResultAssumption} is satisfied uniformly in $h$. Using \eqref{eqGradient:EquationVhEstimateRHS}, we get from Proposition \ref{propGradient:NowakResult} that, for any $0<\varepsilon<\min\{2s,1\}$,
    \begin{align*}
        \sup_{0<|h|<\rho}\frac{[v_h^\rho]_{\hold^{0,\min\{2s,1\}-\varepsilon}(\ball_{\rho/4}(x_0))}}{|h|}\leq C\sup_{0<|h|<\rho}\left(\frac{\|v_h^\rho\|_{\lebe^\infty(\Rd)}}{|h|}+\frac{\|f_h^\rho\|_{\lebe^\infty(\ball_\rho(x_0))}}{|h|}\right)<\infty,
    \end{align*}
    since $u$ is Lipschitz continuous on $\ball_{5\rho}(x_0)$.

    Therefore, Lemma \ref{lemGradient:HoelderSpacesGeneralResult} and the usual covering procedure imply the desired result.
\end{proof}

\begin{rem}\label{remGradient:UpperBound}
    In fact, once we know that $u$ is locally $s$-Hölder continuous and globally bounded, $\varphi^{\prime\prime}$ is only evaluated on a bounded interval, i.e., it is bounded by a constant depending on $u$ and $\varphi$. Thus, one can run all calculations in this section without the additional assumption $\varphi^{\prime\prime}\leq\Lambda$, provided one changes the dependencies of the constants. However, Theorem \ref{thmGradient:FinalResult} and all following results remain true as they assert no quantitative estimates. We think that $\varphi^{\prime\prime}\leq\Lambda$ is not a critical restriction, so we included it for the sake of simplicity.
\end{rem}

\begin{proof}[Proof of Theorem \ref{thmIntro:Gradient}]
    If $u$ is a minimizer of $\Phi$ in $\Omega$ with exterior data $u_0\in\lebe^\infty(\Rd\setminus\Omega)$, then, using Proposition \ref{propPre:EulerLagrange}, it solves the Dirichlet problem
    \begin{align*}
        \begin{cases}
            \L u=0 &\enspace\text{in}\ \Omega, \\
            u=u_0 &\enspace\text{in}\ \Rd\setminus\Omega.
        \end{cases}
    \end{align*}
    By Lemma \ref{lemPre:MaximumPrinciple}, we obtain that $u\in\lebe^\infty(\Rd)$ and Theorem \ref{thmGradient:FinalResult}, together with Remark \ref{remGradient:UpperBound}, yields the desired result for minimizers, provided $k\in\hold^{0,1}(\Rd)$ satisfies \eqref{eqGradient:AssumptionKernel} for $\alpha=1$. In fact, setting $R_0=1$, we obtain that, for any $0<r\leq 1$ and $h\in\ball_r$,
    \begin{align*}
        \int_{\Rd\setminus \ball_{2r}}\left|\frac{k(z+h)}{|z+h|^{d+s}}-\frac{k(z)}{|z|^{d+s}}\right|\dz&\leq\int_{\Rd\setminus \ball_{2r}}\frac{|k(z+h)-k(z)|}{|z|^{d+s}}\dz \\
        &\quad +\int_{\Rd\setminus \ball_{2r}}k(z+h)\left|\frac{1}{|z+h|^{d+s}}-\frac{1}{|z|^{d+s}}\right|\dz \\
        &\leq[k]_{\hold^{0,1}(\Rd)}\int_{\Rd\setminus \ball_{2r}}\frac{|h|}{|z|^{d+s}}\dz+C\Lambda\int_{\Rd\setminus \ball_{2r}}\sup_{|y|\geq |z|-r}\frac{|h|}{|y|^{d+s+1}}\dz \\
        &\leq C[k]_{\hold^{0,1}(\Rd)}\frac{|h|}{r^s}+C\frac{|h|}{r^{s+1}}\leq\C\frac{|h|}{r^{s+1}}
    \end{align*}
    by the regularity of $y\mapsto|y|^{-d-s}$ away from the origin. In particular, we used that $|z+h|>|z|-r$.
\end{proof}

If we assume more regularity on the kernel $k$ and on the Young function $\varphi$, then we can deduce even higher regularity of solutions. For that, let us revisit the proof of Lemma \ref{lemGradient:EquationDifference}.

\begin{lemma}\label{lemGradient:EquationGradient}
    Let $i\in\{1,\ldots,d\}$ and let $u\in\sobo^{s,\varphi}(\ball_{6R}(x_0))\cap\lebe^\infty(\Rd)$ be a weak solution to $\L u=0$ in $\ball_{6R}(x_0)$. Assume that $k\in\hold_b^1(\Rd)$. Let $\eta\in\hold_c^\infty(\ball_{4R}(x_0))$ satisfy $0\leq\eta\leq 1$ in $\Rd$ and $\eta\equiv 1$ on $\ball_{3R}(x_0)$. Define
    \begin{align}\label{eqGradient:DefinitionKernel}
        j(x,y)=\eta(x)\eta(y)\varphi^{\prime\prime}\left(\frac{|u(x)-u(y)|}{|x-y|^s}\right)k(x-y).
    \end{align}
    Then, the function $v=\eta\partial_iu$ solves the equation
    \begin{align}\label{eqGradient:EquationV}
        \pv\intd\frac{v(x)-v(y)}{|x-y|^{d+2s}}j(x,y)\dy=f(x) \enspace\text{for all}\ x\in \ball_R(x_0)
    \end{align}
    weakly, where $f\in\lebe^\infty(\ball_R(x_0))$. Moreover, if the conditions $u\in\hold^{m+1,\alpha}(\ball_{2R}(x_0))$, $k\in\hold^{m+1,\alpha}(\Rd)$, and $A\in\hold_\loc^{m+1,\alpha}(\R)$ hold true for some integer $m\geq 0$ and $\alpha\in(0,1]$, then $f\in\hold^{m,\alpha}(\ball_R(x_0))$.
\end{lemma}

\begin{proof}
    First, it is easy to check that \eqref{eqGradient:AssumptionKernel} holds for $\alpha=1$ for any $R>0$, since $k\in\hold_b^1(\Rd)$. Theorem \ref{thmGradient:FinalResult} implies that $u\in\hold^{1,s+\varepsilon}(\ball_R(x_0))$ and therefore, $\partial_iu\in\sobo^{s,2}(\ball_R(x_0))$. Therefore, equation \eqref{eqGradient:EquationV} is well-defined. Recall that by Lemma \ref{lemGradient:EquationDifference}, for $h\in \ball_R\setminus\{0\}$, $v_h=\eta\delta_hu$ solves
    \begin{align*}
        \pv\intd\frac{v_h(x)-v_h(y)}{|h|}\frac{j_h(x,y)}{|x-y|^{d+2s}}\dy=\frac{f_h(x)}{|h|} \enspace\text{for}\ x\in \ball_R(x_0)
    \end{align*}
    weakly with $j_h$ and $f_h\in\lebe^\infty(\ball_R(x_0))$ as in \eqref{eqGradient:EquationDifferenceDefinitionKernel} and \eqref{eqGradient:RightHandSide}, respectively. Note that we divided both sides of \eqref{eqGradient:EquationVh} by $|h|$. We want to choose $h=te_i$ and let $t\searrow 0$, where $e_i$ is the unit vector in direction $i$. First, it is easy to see that $v_h/|h|$ converges to $v$ in $\sobo^{s,2}(\Rd)$. For the right-hand sides, the pointwise limit can be seen to be
    \begin{align*}
        f(x)=\lim_{t\searrow 0}\frac{f_h(x)}{|h|}=&\intd(1-\eta(y))\partial_iu(y)\frac{j(x,y)}{|x-y|^{d+2s}}\dy \\
        &-\int_{\Rd\setminus \ball_R(x_0)}\partial_i\eta(y)A\left(\frac{u(x)-u(y)}{|x-y|^s}\right)\frac{k(x-y)}{|x-y|^{d+s}}\dy \\
        &-\intd(1-\eta(y))\frac{\partial}{\partial x_i}\left(A\left(\frac{u(x)-u(y)}{|x-y|^s}\right)\frac{k(x-y)}{|x-y|^{d+s}}\right)\dy
    \end{align*}
    for $x\in \ball_R(x_0)$. By dominated convergence, we find that $f_h/|h|\to f$ also in $\lebe^2(\ball_R(x_0))$. Thus, \eqref{eqGradient:EquationV} holds in the weak sense. Furthermore, it can be seen from the explicit form of $f$ that it has the claimed regularity.
\end{proof}

In order to bootstrap the regularity, we will invoke the following Schauder theorem from \cite{Fal20} and adapt it to our setting.

\begin{prop}\label{propGradient:Schauder}
    Let $m\geq 0$ be an integer and $\alpha\in(0,1)$ with $2s+\alpha\in(0,2)\setminus\{1\}$. Let $\Omega\subseteq\Rd$ be a bounded open set and $j\colon\Rd\times\Rd\to[0,\infty)$ be a measurable function satisfying $j(x,y)=j(y,x)$ and \eqref{eqGradient:LocalEllipticity}. Define the function $\mathcal{K}\colon\Rd\times(0,\infty)\times\mathbb{S}^{d-1}\to[0,\infty)$ by
    \begin{align}\label{eqGradient:DefinitionNonDivergenceKernel}
        \mathcal{K}(x,r,\omega)=j(x,x+r\omega).
    \end{align}
    Assume that $\mathcal{K}$ extends to a function $\mathcal{K}\colon\Rd\times[0,\infty)\times\mathbb{S}^{d-1}\to[0,\infty)$ that satisfies the regularity conditions $\mathcal{K}(\cdot,\cdot,\omega)\in\hold^{0,\alpha}(\Rd\times[0,\infty))$, uniformly in $\omega\in\mathbb{S}^{d-1}$, and $\mathcal{K}(\cdot,r,\omega)\in\hold^{m,\alpha+(2s-1)_+}(\Rd)$, uniformly in $(r,\omega)\in[0,\infty)\times\mathbb{S}^{d-1}$. Let $u\in\sobo^{s,2}(\Rd)\cap\hold^{m,\alpha}(\Rd)$ be a local weak solution of
    \begin{align*}
        \pv\intd\frac{u(x)-u(y)}{|x-y|^{d+2s}}j(x,y)\dy=f(x)\quad\text{for}\ x\in\Omega
    \end{align*}
    with $f\in\hold_\loc^{m,\alpha}(\Omega)$.
    \begin{enumerate}[label=(\alph*)]
        \item If $2s+\alpha<1$, then $u\in\hold_\loc^{m,2s+\alpha}(\Omega)$.
        \item If $2s+\alpha>1$ and $2s\neq 1$, then $u\in\hold_\loc^{m+1,2s+\alpha-1}(\Omega)$.
        \item If $2s=1$, then $u\in\hold_\loc^{m+1,\beta}(\Omega)$ for any $\beta\in(0,\alpha)$.
    \end{enumerate}
\end{prop}

\begin{proof}
    For $m=0$, the given proposition is a special case of \cite[Theorem 5.3]{Fal20}. However, the latter theorem also requires that the odd part of $\mathcal{K}$, defined as
    \begin{align*}
        \mathcal{K}_{\text{o}}(x,r,\omega)=\frac{\mathcal{K}(x,r,\omega)-\mathcal{K}(x,r,-\omega)}{2},
    \end{align*}
    satisfies
    \begin{align}\label{eqGradient:RadialDifferentiabilityAssumption}
        \sup_{\omega\in\mathbb{S}^{d-1}}\sup_{x\in\Rd}\sup_{r>0}\;\frac{|\mathcal{K}_{\text{o}}(x,r,\omega)|}{r^{\alpha+(2s-1)_+}}+\sup_{\omega\in\mathbb{S}^{d-1}}\sup_{\substack{x,y\in\Rd\\x\neq y}}\sup_{r>0}\;\frac{|\mathcal{K}_{\text{o}}(x,r,\omega)-\mathcal{K}_{\text{o}}(y,r,\omega)|}{\min\{r,|x-y|\}^{\alpha+(2s-1)_+}}<\infty.
    \end{align}
    This is immediate under our spatial regularity assumption. Indeed, by symmetry of $j$, we have
    \begin{align*}
        \mathcal{K}(x,r,-\omega)=j(x,x-r\omega)=j(x-r\omega,x)=\mathcal{K}(x-r\omega,r,\omega).
    \end{align*}
    Therefore, we immediately obtain
    \begin{align*}
        |\mathcal{K}_{\text{o}}(x,r,\omega)|\leq\frac{|\mathcal{K}(x,r,\omega)-\mathcal{K}(x-r\omega,r,\omega)|}{2}\leq Cr^{\alpha+(2s-1)_+}
    \end{align*}
    and
    \begin{align*}
        |\mathcal{K}_{\text{o}}(x,r,\omega)-\mathcal{K}_{\text{o}}(y,r,\omega)|\leq C\min\{r,|x-y|\}^{\alpha+(2s-1)_+}
    \end{align*}
    with a uniform constant $C>0$. These estimates imply \eqref{eqGradient:RadialDifferentiabilityAssumption}.

    For $m\geq 1$, we follow the proof of \cite[Theorem 5.4]{Fal20}. Although the latter assumes joint $\hold^{m,\alpha}$-regularity of $\mathcal{K}$ in the spatial and radial variables, the differentiability in the radial variable is not necessary in our setting. Indeed, the localization argument in \cite[Lemma 2.3(ii)]{Fal20} only involves spatial derivatives and the proof of \cite[Lemma 5.1]{Fal20} only requires radial differentiability when $2s+\alpha>2$, which is excluded here. Finally, the application of \cite[Corollary 3.5]{Fal20} only requires boundedness of spatial difference quotients of $\mathcal{K}$. Since \eqref{eqGradient:RadialDifferentiabilityAssumption} clearly also holds true for spatial derivatives of $\mathcal{K}_{\text{o}}$ of order at most $m$, the proof of \cite[Theorem 5.4]{Fal20} can be performed without differentiability of $\mathcal{K}$ in $r$ in our setting.

    In the case $2s=1$, we apply the argument with $\beta\in(0,\alpha)$ in place of $\alpha$.
\end{proof}

We will need one additional lemma.

\begin{lemma}\label{lemGradient:QuadraticVanishing}
    Let $A$ be defined as in \eqref{eqHigherHoelder:DefinitionA}, $m\geq 1$ be some integer, and $T>0$. If $A\in\hold^{2m+1}(\R)$, then for any $a,b\in\R$ with $|a|,|b|\leq T$, it holds that
    \begin{align*}
        |A^{(2m-1)}(a)-A^{(2m-1)}(b)|\leq\frac{\sup_{t\in[0,T]}|A^{(2m+1)}(t)|}{2}|a^2-b^2|.
    \end{align*}
\end{lemma}

\begin{proof}
    Since $A$ is an odd function, we know that $A^{(2m)}$ is also odd, whence $A^{(2m)}(0)=0$. Moreover, $A^{(2m-1)}$ is even, so we may assume without loss of generality that $|a|\geq |b|$. Using local Lipschitz continuity of $A^{(2m)}$, we get
    \begin{align*}
        |A^{(2m)}(\tau)|=|A^{(2m)}(\tau)-A^{(2m)}(0)|\leq\sup_{t\in[0,T]}|A^{(2m+1)}(t)|\tau
    \end{align*}
    for $\tau\in[0,T]$. Hence, by the fundamental theorem of calculus, we arrive at
    \begin{align*}
        |A^{(2m-1)}(a)-A^{(2m-1)}(b)|&=|A^{(2m-1)}(|a|)-A^{(2m-1)}(|b|)|\leq\int_{|b|}^{|a|}|A^{(2m)}(\tau)|\d\tau \\
        &\leq\sup_{t\in[0,T]}|A^{(2m+1)}(t)|\int_{|b|}^{|a|}\tau\d\tau=\frac{\sup_{t\in[0,T]}|A^{(2m+1)}(t)|}{2}|a^2-b^2|.
    \end{align*}
This completes the proof. 
\end{proof}

Finally, we can derive smoothness of solutions under smooth configurations.

\begin{cor}\label{corGradient:Smoothness}
    Assume that $A\in\hold^\infty(\R)$ and $k\in\hold_b^\infty(\Rd)$. Then any bounded local weak solution $u\in\sobo_\loc^{s,\varphi}(\Omega)\cap\lebe^\infty(\Rd)$ to $\L u=0$ in $\Omega$ belongs to $\hold^\infty(\Omega)$.
\end{cor}

\begin{proof}
    Choose any $x_0\in\Omega$ and $R>0$ with $\ball_{6R}(x_0)\Subset\Omega$. By Theorem \ref{thmGradient:FinalResult}, we may choose some $s<\gamma_1<\min\{2s,1\}$ such that $u\in\hold^{1,\gamma_1}(\ball_{4R}(x_0))$. Let $\eta$ be a cutoff function as in Lemma \ref{lemGradient:EquationGradient}. Then the function $v=\eta\partial_iu$ belongs to $\sobo^{s,2}(\Rd)\cap\hold^{0,\gamma_1}(\Rd)$ and solves \eqref{eqGradient:EquationV} with $j$ as in \eqref{eqGradient:DefinitionKernel}. In order to apply Proposition \ref{propGradient:Schauder}, we note that $\mathcal{K}$ in \eqref{eqGradient:DefinitionNonDivergenceKernel} is given by
    \begin{align*}
        \mathcal{K}(x,r,\omega)=\eta(x)\eta(x+r\omega)\varphi^{\prime\prime}\left(\frac{|u(x)-u(x+r\omega)|}{r^s}\right)k(r\omega), \quad(x,r,\omega)\in\Rd\times(0,\infty)\times\mathbb{S}^{d-1}.
    \end{align*}
    Clearly, since $u$ has regularity on the support of $\eta$, we can extend $\mathcal{K}$ continuously to $r=0$ by setting $\mathcal{K}(x,0,\omega)=\eta^2(x)\varphi^{\prime\prime}(0)k(0)$. Let us choose
    \begin{align*}
        \alpha=\begin{cases}
            \gamma_1, &\ s<1/2, \\
            1-s+\frac{\gamma_1-s}{2}, &\ s\geq 1/2.
        \end{cases}
    \end{align*}
    We notice that $\alpha\in(0,\gamma_1]\cap(0,2(1-s))$. Let us first prove that $\mathcal{K}(\cdot,r,\omega)\in\hold^{0,\alpha+(2s-1)_+}(\Rd)$ uniformly in $(r,\omega)\in[0,\infty)\times\mathbb{S}^{d-1}$. For $r=0$, the regularity is immediate. Let us now fix some $(r,\omega)\in(0,\infty)\times\mathbb{S}^{d-1}$ and $x,y\in\Rd$. If $y\notin\supp\eta$, then
    \begin{align*}
        \frac{|\mathcal{K}(x,r,\omega)-\mathcal{K}(y,r,\omega)|}{|x-y|^{\alpha+(2s-1)_+}}&=\frac{\eta(x)\eta(x+r\omega)\varphi^{\prime\prime}\left(\frac{|u(x)-u(x+r\omega)|}{r^s}\right)k(r\omega)}{|x-y|^{\alpha+(2s-1)_+}} \\
        &\lesssim\frac{\eta(x)}{|x-y|^{\alpha+(2s-1)_+}}\lesssim\frac{|\eta(x)-\eta(y)|}{|x-y|^{\alpha+(2s-1)_+}}\lesssim 1,
    \end{align*}
    since $\alpha+(2s-1)_+<1$, where $\lesssim$ denotes an estimate up to a constant, independent of the considered points $x$, $y$, $r$, and $\omega$. Analogous estimates hold true when $y+r\omega\notin\supp\eta$, $x\notin\supp\eta$, or $x+r\omega\notin\supp\eta$. Now assume that all four points $x,x+r\omega,y,y+r\omega\in\supp\eta$, i.e.,  $u$ is $\hold^{1,s}$ at these points. By using that $\varphi^{\prime\prime}\circ|\cdot|=A^\prime$, we can calculate
    \begin{align*}
        |\mathcal{K}(x,r,\omega)-\mathcal{K}(y,r,\omega)|&\leq|\eta(x)\eta(x+r\omega)-\eta(y)\eta(y+r\omega)|\varphi^{\prime\prime}\left(\frac{|u(y)-u(y+r\omega)|}{r^s}\right)k(r\omega) \\
        &\enspace +\eta(x)\eta(x+r\omega)\!\left|A^\prime\left(\frac{u(x)-u(x+r\omega)}{r^s}\right)-A^\prime\left(\frac{u(y)-u(y+r\omega)}{r^s}\right)\!\right|k(r\omega) \\
        &\lesssim |x-y|+\left|\frac{(u(x)-u(x+r\omega))-(u(y)-u(y+r\omega))}{r^s}\right| \\
        &\lesssim |x-y|+\frac{\int_0^1|x-y||\nabla u(x+t(y-x))-\nabla u(x+t(y-x)+r\omega)|\dt}{r^s} \\
        &\lesssim |x-y|,
    \end{align*}
    which proves even Lipschitz regularity of $\mathcal{K}$ in the spatial variable. Next, let us prove that $\mathcal{K}(\cdot,\cdot,\omega)\in\hold^{0,\alpha}(\Rd\times[0,\infty))$, uniformly in $\omega\in\mathbb{S}^{d-1}$. For that, fix $(x,r),(y,t)\in\Rd\times(0,\infty)$ with $r\geq t$ and write
    \begin{align*}
        \frac{|\mathcal{K}(x,r,\omega)-\mathcal{K}(y,t,\omega)|}{(|x-y|+|r-t|)^\alpha}\leq\frac{|\mathcal{K}(x,r,\omega)-\mathcal{K}(x,t,\omega)|}{|r-t|^\alpha}+\frac{|\mathcal{K}(x,t,\omega)-\mathcal{K}(y,t,\omega)|}{|x-y|^\alpha}.
    \end{align*}
    The second part is clearly bounded by the spatial regularity we have just obtained. For the first summand, it again suffices to consider points with $x,x+r\omega,x+t\omega\in\supp\eta$. We use Lemma \ref{lemGradient:QuadraticVanishing} to write
    \begin{align*}
        &\left|A^\prime\left(\frac{u(x)-u(x+r\omega)}{r^s}\right)-A^\prime\left(\frac{u(x)-u(x+t\omega)}{t^s}\right)\right| \\
        &\quad\lesssim\left|\left(\frac{u(x)-u(x+r\omega)}{r^s}\right)^2-\left(\frac{u(x)-u(x+t\omega)}{t^s}\right)^2\right| \\
        &\quad =\left|r^{2(1-s)}\left(\frac{u(x)-u(x+r\omega)}{r}\right)^2-t^{2(1-s)}\left(\frac{u(x)-u(x+t\omega)}{t}\right)^2\right|.
    \end{align*}
    Note that we used implicitly that $|u(x)-u(z)|/|x-z|^s$ is uniformly bounded when $x,z\in\supp\eta$. Next, since $u$ is Lipschitz continuous on the support of $\eta$, the inequality $|a^2-b^2|\leq|a-b|(|a|+|b|)$ implies
    \begin{multline*}
        \left|A^\prime\left(\frac{u(x)-u(x+r\omega)}{r^s}\right)-A^\prime\left(\frac{u(x)-u(x+t\omega)}{t^s}\right)\right| \\
        \lesssim|r^{2(1-s)}-t^{2(1-s)}|+r^{2(1-s)}\left|\frac{u(x)-u(x+r\omega)}{r}-\frac{u(x)-u(x+t\omega)}{t}\right|.
    \end{multline*}
    By one more triangle inequality, we can estimate
    \begin{align*}
        \left|\frac{u(x)-u(x+r\omega)}{r}-\frac{u(x)-u(x+t\omega)}{t}\right|&\leq|u(x)-u(x+t\omega)|\left|\frac{1}{r}-\frac{1}{t}\right|+\frac{|u(x+r\omega)-u(x+t\omega)|}{r} \\
        &\lesssim t\frac{|r-t|}{rt}+\frac{|r-t|}{r}\lesssim\frac{|r-t|}{r}.
    \end{align*}
    Since $|r^{2(1-s)}-t^{2(1-s)}|\lesssim|r-t|^{\min\{2(1-s),1\}}$ for $r,t\in(0,1)$, we obtain
    \begin{multline*}
        \left|A^\prime\left(\frac{u(x)-u(x+r\omega)}{r^s}\right)-A^\prime\left(\frac{u(x)-u(x+t\omega)}{t^s}\right)\right| \\
        \lesssim |r-t|^{\min\{2(1-s),1\}}+r^{2(1-s)}\frac{|r-t|}{r}\leq|r-t|^{\min\{2(1-s),1\}}+r^{1-2s}|r-t|\lesssim |r-t|^{\min\{2(1-s),1\}},
    \end{multline*}
    where we used that $1\geq r\geq t>0$ and therefore,
    \begin{align*}
        r^{1-2s}|r-t|\leq\begin{cases}
            |r-t|, &\ s\leq 1/2 \\
            |r-t|^{1-2s}|r-t|, &\ s>1/2.
        \end{cases}
    \end{align*}
    We arrive at
    \begin{align*}
        \frac{|\mathcal{K}(x,r,\omega)-\mathcal{K}(y,t,\omega)|}{(|x-y|+|r-t|)^\alpha}\lesssim 1+|r-t|^{-\alpha}|r-t|^{\min\{2(1-s),1\}}=1+|r-t|^{\min\{2(1-s)-\alpha,1-\alpha\}}\lesssim 1
    \end{align*}
    as $\alpha\leq 2(1-s)$. When $r>1$ or $t>1$, the regularity follows directly from the regularity of $u$, $k$, and $\eta$.

    \medskip 
    
    Therefore, we can use Proposition \ref{propGradient:Schauder} for $m=0$. If $s\geq 1/2$, we obtain $v\in\hold^{1,\gamma_2}(\ball_{R/2}(x_0))$ for some $s<\gamma_2<\gamma_1$. In fact, if $s>1/2$, we have $\gamma_2=2s+\alpha-1=(\gamma_1+s)/2$, and if $s=1/2$, then $\gamma_2=\alpha-\varepsilon=(\gamma_1+s)/2-\varepsilon$ for some sufficiently small $\varepsilon>0$. Since $i\in\{1,\ldots,d\}$ was arbitrary, we get $u\in\hold^{2,\gamma_2}(\ball_{R/2}(x_0))$. Next, assume that $s<1/2$ and first use Proposition \ref{propGradient:Schauder} for $\alpha=\gamma_1$, which yields $v\in\hold^{0,2s+\gamma_1}(\ball_{R/2}(x_0))$ if $2s+\gamma_1<1$ or Lipschitz regularity of $v$ if $2s+\gamma_1>1$. Note that by shrinking $\alpha$ slightly, we can always avoid critical cases, where $2s+\alpha=1$, at every application. As long as we do not get Lipschitz regularity, we apply Proposition \ref{propGradient:Schauder} finitely many times with new cutoff functions until we eventually obtain $v\in\hold^{0,1-s/2}$ in some small ball around $x_0$. In fact, we can apply the proposition for the new $\alpha$ because when $s<1/2$, we have seen that kernel regularity is correct for all $\alpha\in(0,1)$. Moreover, applying Lemma \ref{lemGradient:EquationGradient} with the improved regularity of $u$ yields the corresponding regularity of the new right-hand side. Using Proposition \ref{propGradient:Schauder} once more for $\alpha=1-s/2$ and invoking a covering procedure, we get $v\in\hold^{1,3s/2}(\ball_{R/2}(x_0))$. Thus, for all $s\in(0,1)$, we have obtained that $u\in\hold^{2,\gamma_2}(\ball_{R/2}(x_0))$ for some $s<\gamma_2<\gamma_1$.

    Finally, we need to iterate this argument to obtain arbitrarily high derivatives. Assume that we have already found an integer $m\geq 2$ and some $s<\gamma_m<\gamma_1$ such that $u\in\hold^{m,\gamma_m}(\ball_{4r}(x_0))$ with $r\in(0,R/8]$. We need to find $s<\gamma_{m+1}<\gamma_m$ such that $u\in\hold^{m+1,\gamma_{m+1}}(\ball_{r/2}(x_0))$. Let us choose a new cutoff function $\eta\in\hold_c^\infty(\ball_{4r}(x_0))$ with $0\leq\eta\leq 1$ in $\Rd$ and $\eta\equiv 1$ on $\ball_{3r}(x_0)$. By Lemma \ref{lemGradient:EquationGradient}, $v=\eta\partial_iu$ satisfies
    \begin{align*}
        \pv\intd\frac{v(x)-v(y)}{|x-y|^{d+2s}}j(x,y)\dy=f(x) \enspace\text{for all}\ x\in \ball_r(x_0)
    \end{align*}
    for some $f\in\hold^{m-1,\gamma_m}(\ball_r(x_0))$ and with $j$ as in \eqref{eqGradient:DefinitionKernel}. Using the same procedure as for $m=0$ above, it suffices to prove that $\mathcal{K}(\cdot,r,\omega)\in\hold^{m-1,\alpha+(2s-1)_+}(\Rd)$, uniformly in $(r,\omega)\in[0,\infty)\times\mathbb{S}^{d-1}$, and $\mathcal{K}(\cdot,\cdot,\omega)\in\hold^{0,\alpha}(\Rd\times[0,\infty))$, uniformly in $\omega\in\mathbb{S}^{d-1}$, where $\alpha$ is chosen as above, i.e., 
    \begin{align*}
        \alpha=\begin{cases}
            \gamma_m, &\ s<1/2, \\
            1-s+\frac{\gamma_m-s}{2}, &\ s\geq 1/2.
        \end{cases}
    \end{align*}
    The second statement was already proved in the case $m=0$. For the first statement, let $\beta$ be any multi-index of order $|\beta|\leq m-1$. Then, by chain and product rules, $\partial_x^\beta\mathcal{K}(x,r,\omega)$ will be a linear combination of terms of the form
    \begin{align*}
        \partial^{\beta_1}\eta(x)\partial^{\beta_2}\eta(x+r\omega)A^{(l+1)}\left(\frac{u(x)-u(x+r\omega)}{r^s}\right)\prod_{j=1}^l\frac{\partial^{\nu_j}u(x)-\partial^{\nu_j}u(x+r\omega)}{r^s}k(r\omega)
    \end{align*}
    for some integer $l\in\{0,\ldots,|\beta|\}$ and
    \begin{align*}
        \beta_1+\beta_2+\nu_1+\ldots+\nu_l=\beta.
    \end{align*}
    Using the same computations as before and exploiting the fact that all appearing partial derivatives are at least $\hold^{1,s}$-regular on the support of $\eta$, one can again prove that $\partial_x^\beta\mathcal{K}$ is Lipschitz continuous in $x$, uniformly in $r$ and $\omega$. This completes the proof. 
\end{proof}

It is clear that dividing $\varphi$ by a constant does not affect the weak solutions, so Theorem \ref{thmGradient:FinalResult} and Corollary \ref{corGradient:Smoothness} remain true without the restriction $\varphi(1)=1$.

\begin{proof}[Proof of Theorem \ref{thmIntro:Smoothness}]
    By the same application of Lemma \ref{lemPre:MaximumPrinciple} and Remark \ref{remGradient:UpperBound}, we deduce the smoothness result for minimizers from Corollary \ref{corGradient:Smoothness}. We only need to make sure that $A\in\hold^\infty(\R)$. The even extension of $\varphi$ to $\R$ is defined as $\bar{\varphi}(t)=\varphi(|t|)$ for $t\in\R$. Recall that we assume that $\bar{\varphi}\in\hold^\infty(\R)$. Since $\bar{\varphi}^\prime(t)=\varphi^\prime(|t|)t/|t|$ for $t\neq 0$ and $\bar{\varphi}^\prime(0)=0$ necessarily, we see that $\bar{\varphi}^\prime=A$, i.e., $A$ is smooth and we can apply Corollary \ref{corGradient:Smoothness}. This completes the proof. 
\end{proof}

\section{On \texorpdfstring{$\mu$}{mu}-ellipticity and thresholds} \label{sec:muellipticity}
We conclude the paper by returning to Remark \ref{rem:BBMasymp}. In particular, we argue that, even though we do not pursue estimates uniform in $s<1$, any  potential comparison of the results displayed in the main part with those of the local case is only reasonable for $\mu<2$, i.e., the range governed by Theorems \ref{thmIntro:Hoelder}--\ref{thmIntro:Smoothness}. As explained in Remark \ref{rem:master}, this is a special feature of the linear growth case considered here. 

In the following, let $1<\mu<\infty$ and let $\varphi\in\hold^{2}([0,\infty))$ be a $\mu$-elliptic integrand of linear growth with $\varphi(0)=0$. By this and in comparison with \ref{ass:muellipticity}, we understand that the associated radial integrand $F(z)\coloneqq \varphi(|z|)$ is a convex $\hold^{2}$-function of linear growth on $\R$, whereby $\varphi^\prime(0)=0$,  together with 
\begin{align}\label{eq:muellipticitymain}
\lambda(1+|\xi|^{2})^{-\frac{\mu}{2}}\leq \varphi^{\prime\prime}(\xi)\leq \Lambda(1+|\xi|^{2})^{-\frac{1}{2}}\qquad\text{for all}\;\xi>0, 
\end{align}
where $0<\lambda\leq\Lambda<\infty$ are constants. In the sequel, we shall largely confine ourselves to \eqref{eq:muellipticitymain}, but comment on the slightly more flexible situation of \ref{ass:muellipticity} in Remark \ref{rem:master} below.

We now define for $z\in\R^{d}$
\begin{align}\label{eq:laguerta}
\widetilde{F}(z)\coloneqq \int_{\mathbb{S}^{d-1}}\int_{0}^{1}\frac{\varphi(t|z\cdot\omega|)}{t}\,\dif t \,\dif \mathscr{H}^{d-1}(\omega) = \int_{\mathbb{S}^{d-1}}\int_{0}^{1}\frac{\varphi(t|z|\,|\omega_{1}|)}{t}\,\dif t \,\dif \mathscr{H}^{d-1}(\omega), 
\end{align}
where $\omega=(\omega_{1},\ldots,\omega_{d})$. In the sense of BBM asymptotics, see \cite{AlbericoCianchiPickSlavikova2020}, this is the limiting integrand of the renormalized functional $(1-s)\Phi$ as $s\nearrow 1$, where $k\equiv 1$; here, $\Phi=\Phi_{s}$ is as in \eqref{eq:nonlocalmainfunctional}, and $\mathbb{S}^{d-1}$ is the unit sphere in $\R^{d}$. As asserted by the next result, the passage from $\varphi$ to $\widetilde{F}$ not only preserves $\mu$-ellipticity, but also restores ellipticity in the very degenerate elliptic regime. 
\begin{prop}\label{prop:BBMmuelliptic}
Let $\varphi\in\hold^{2}([0,\infty))$ be a $\mu$-elliptic integrand of linear growth with $1<\mu<\infty$. Then the integrand $\widetilde{F}$ is \emph{$\min\{2,\mu\}$-elliptic and of linear growth}. This is \emph{optimal} in the sense that 
\begin{enumerate}
\item\label{item:optimal1} if $1<\mu<2$, there exists a $\mu$-elliptic integrand $\varphi\in\hold^{2}([0,\infty))$ of linear growth such that $\widetilde{F}$ is $\mu$-elliptic, but not $\widetilde{\mu}$-elliptic for any $1<\widetilde{\mu}<\mu$, 
\item\label{item:optimal2} if $\mu>2$, there exists a $\mu$-elliptic integrand $\varphi\in\hold^{2}([0,\infty))$ of linear growth such that $\widetilde{F}$ is $2$-elliptic but not $\widetilde{\mu}$-elliptic for any $1<\widetilde{\mu}<2$. 
\end{enumerate}
\end{prop}
\begin{proof}
We divide the proof into four steps. 

\emph{Step 1. Linear growth.} We first establish the linear growth of $\widetilde{F}$. For $z\in\R^{d}\setminus\{0\}$, we estimate 
\begin{align}\label{eq:chicago1}
\begin{split}
\widetilde{F}(z) & \geq \int_{\mathbb{S}^{d-1}}\int_{\frac{1}{2}}^{1}\frac{c_{1}|t||z||\omega_{1}|-c_{2}}{t}\,\dif t\,\dif\mathscr{H}^{d-1}(\omega) \\ & \geq \Big(\int_{\mathbb{S}^{d-1}}\int_{\frac{1}{2}}^{1}c_{1}|\omega_{1}|\,\dif t\,\dif\mathscr{H}^{d-1}(\omega)\Big)|z| - \int_{\mathbb{S}^{d-1}}\int_{\frac{1}{2}}^{1}\frac{c_{2}}{t}\,\dif t\,\dif\mathscr{H}^{d-1}(\omega) \eqqcolon \widetilde{c}_{1}|z|-\widetilde{c}_{2}, 
\end{split}
\end{align}
from where the linear growth from below follows. On the other hand, the convexity and the linear growth of $\varphi$ imply that $\varphi$ is Lipschitz with constant $L>0$. Since $\varphi(0)=0$, this gives us 
\begin{align}\label{eq:chicago2}
\widetilde{F}(z) \leq L\int_{\mathbb{S}^{d-1}}|\omega|\,\dif\mathscr{H}^{d-1}(\omega)|z| \eqqcolon \widetilde{c}_{3}|z|. 
\end{align}
Since $\varphi(0)=0$, \eqref{eq:chicago1} and \eqref{eq:chicago2} entail that $\widetilde{F}$ has linear growth. 

\medskip

\emph{Step 2. $\min\{2,\mu\}$-ellipticity: Lower bound.} 
Next, we address the $\min\{2,\mu\}$-ellipticity of $\widetilde{F}$. To this  end, let $z\in\Rd\setminus\{0\}$. We compute 
\begin{align}\label{eq:firstderiv}
D\widetilde{F}(z) = \int_{\mathbb{S}^{d-1}}\int_{0}^{1}|\omega_{1}|\varphi^\prime(t|z|\,|\omega_{1}|)\,\dif t\,\dif\mathscr{H}^{d-1}(\omega)\frac{z}{|z|},
\end{align}
and therefore 
\begin{align}\label{eq:derivcompute}
\begin{split}
D^{2}\widetilde{F}(z) & = \int_{\mathbb{S}^{d-1}}\int_{0}^{1}t|\omega_{1}|^{2}\varphi^{\prime\prime}(t|z|\,|\omega_{1}|)\,\dif t \,\dif\mathscr{H}^{d-1}(\omega)\Big(\frac{z}{|z|}\otimes\frac{z}{|z|}\Big)\\ 
& + \int_{\mathbb{S}^{d-1}}\int_{0}^{1}|\omega_{1}|\varphi^\prime(t|z|\,|\omega_{1}|)\,\dif t\,\dif\mathscr{H}^{d-1}(\omega)\frac{1}{|z|}\Big(\mathrm{Id}-\frac{z}{|z|}\otimes\frac{z}{|z|} \Big). 
\end{split}
\end{align}
By routine means, it follows from \eqref{eq:firstderiv} and \eqref{eq:derivcompute} that $\widetilde{F}\in\hold^{2}(\Rd)$. Since $\varphi$ is $\mu$-elliptic and so, in particular, $\varphi^\prime(0)=0$, we have for all $s>0$ that 
\begin{align}\label{eq:cheapcompute}
\frac{\varphi^\prime(s)}{s} \stackrel{\varphi^\prime(0)=0}{=} \frac{1}{s}\int_{0}^{s}\varphi^{\prime\prime}(t)\,\dif t \stackrel{\eqref{eq:muellipticitymain}}{\geq}  \frac{\lambda}{s}\int_{0}^{s}(1+t^{2})^{-\frac{\mu}{2}}\,\dif t \geq \lambda (1+s^{2})^{-\frac{\mu}{2}}.  
\end{align}
Now let $v\in\Rd$. Going back to \eqref{eq:derivcompute} and using \eqref{eq:cheapcompute}, we arrive at 
\begin{align}\label{eq:secondo}
\begin{split}
\langle D^{2}\widetilde{F}(z)v,v\rangle & \geq \lambda\int_{\mathbb{S}^{d-1}}\int_{0}^{1}\frac{t|\omega_{1}|^{2}}{(1+t^{2}|\omega_{1}|^{2}|z|^{2})^{\frac{\mu}{2}}}\,\dif t\,\dif\mathscr{H}^{d-1}(\omega)|v|^{2} \\ & \eqqcolon \lambda \int_{\mathbb{S}^{d-1}}\mathrm{I}(z,\omega_{1})\,\dif\mathscr{H}^{d-1}(\omega)|v|^{2}.
\end{split}
\end{align}
Now, fixing a sufficiently small $\varepsilon>0$, we have for all $\omega\in\mathbb{S}^{d-1}$ with $|\omega_{1}|>\varepsilon$ that 
\begin{align*}
1+t^{2}\omega_{1}^{2}|z|^{2}\leq 1+|z|^{2}
\end{align*}
and therefore 
\begin{align}\label{eq:bonzo1}
\begin{split}
\mathrm{I}(z,\omega_{1}) &=\int_{0}^{1}\frac{t^{2}\omega_{1}^{2}}{(1+t^{2}\omega_{1}^{2}|z|^{2})^{\frac{\mu}{2}}}\,\frac{\dif t}{t}  \geq  \omega_{1}^{2}(1+|z|^{2})^{-\frac{\mu}{2}}\int_{0}^{1}s\,\dif s = \frac{1}{2}\omega_{1}^{2}(1+|z|^{2})^{-\frac{\mu}{2}}.
\end{split}
\end{align}
Hence, we arrive at 
\begin{align*}
\langle D^{2}\widetilde{F}(z)v,v\rangle  \geq \frac{1}{2}\lambda\varepsilon^{2}\mathscr{H}^{d-1}(\mathbb{S}^{d-1}\cap\{|\omega_{1}|>\varepsilon\})(1+|z|^{2})^{-\frac{\mu}{2}}|v|^{2}, 
\end{align*}
from where it follows that $\widetilde{F}$ satisfies the $\mu$-ellipticity bound from below, see \eqref{eq:muellipticitymain}.

Now suppose specifically that $\mu>2$. We replace the estimate \eqref{eq:bonzo1} by
\begin{align}\label{eq:lieutenantcolumbo}
\begin{split}
    \mathrm{I}(z,\omega_{1}) & \geq \int_{0}^{\frac{1}{1+|\omega_{1}|\,|z|}}\frac{t^{2}\omega_{1}^{2}}{(1+t^{2}\omega_{1}^{2}|z|^{2})^{\frac{\mu}{2}}}\,\frac{\dif t}{t} \geq \frac{1}{2^{\frac{\mu}{2}}}\omega_{1}^{2}\int_{0}^{\frac{1}{1+|\omega_{1}|\,|z|}}t\,\dif t \\ & = \frac{\omega_{1}^{2}}{2^{\frac{\mu}{2}+1}}\frac{1}{(1+|\omega_{1}|\,|z|)^{2}} \geq c(\varepsilon,\mu)\frac{1}{1+|z|^{2}}
    \end{split}
\end{align}
provided that $|\omega_{1}|>\varepsilon$. Here, we have used that $t|\omega_{1}||z|\leq 1$ if $0<t<(1+|\omega_{1}|\,|z|)^{-1}$. Hence, returning to \eqref{eq:secondo} and using \eqref{eq:lieutenantcolumbo} instead of \eqref{eq:bonzo1}, it follows that $\widetilde{F}$ in fact satisfies the lower bound of \eqref{eq:muellipticitymain} with $\min\{2,\mu\}$.

\medskip

\emph{Step 3. $\min\{2,\mu\}$-ellipticity: Upper  bound.} We now come to the upper bound. To this end, we replace \eqref{eq:cheapcompute} by 
\begin{align}\label{eq:cheapcompute11}
\frac{\varphi^\prime(s)}{s}\leq c(d,\Lambda,\mu,L)(1+s^{2})^{-\frac{1}{2}}\qquad\text{for all}\;s> 0, 
\end{align}
which can be seen by 
\begin{align*}
\frac{\varphi^\prime(s)}{s}\stackrel{\varphi^\prime(0)=0}{\leq} \|\varphi^{\prime\prime}\|_{\lebe^{\infty}([0,1])} \stackrel{\eqref{eq:muellipticitymain}}{\leq} c(1+s^{2})^{-\frac{1}{2}}\qquad\text{for}\;0<s\leq 1 
\end{align*}
and, recalling that $|\varphi^\prime|\leq L$, 
\begin{align*}
\frac{\varphi^\prime(s)}{s}\leq \frac{L}{s} \leq c(L)(1+s^{2})^{-\frac{1}{2}}\qquad\text{for}\;s\geq 1.
\end{align*}
Going back to \eqref{eq:derivcompute}, we thus find for $z\in\Rd\setminus\{0\}$ by virtue of \eqref{eq:muellipticitymain} and \eqref{eq:cheapcompute11} that
\begin{align*}
|D^{2}\widetilde{F}(z)| & \leq c(d,\Lambda,\mu,L) \int_{\mathbb{S}^{d-1}}\int_{0}^{1}t|\omega_{1}|^{2}(1+t^{2}|z|^{2}|\omega_{1}|^{2})^{-\frac{1}{2}}\dif t \dif\mathscr{H}^{d-1}(\omega). 
\end{align*}
If $|z|\leq 1$, then we employ the estimate $t|\omega_{1}|^{2}(1+t^{2}|z|^{2}|\omega_{1}|^{2})^{-\frac{1}{2}}\leq 1$. Conversely, if $|z|>1$, then the change of variables $\theta=|z|\,|\omega_{1}|t$ gives us 
\begin{align*}
|D^{2}\widetilde{F}(z)| \leq \frac{c(d,\Lambda,\mu,L)}{|z|^{2}}\int_{\mathbb{S}^{d-1}\cap\{\omega_{1}\neq 0\}}\int_{0}^{|z|}\frac{\theta}{(1+\theta^{2})^{\frac{1}{2}}}\,\dif \theta\,\dif\mathscr{H}^{d-1}(\omega) \leq c(d,\Lambda,\mu,L)|z|^{-1}, 
\end{align*}
where we used that $\mathscr{H}^{d-1}(\mathbb{S}^{d-1}\cap\{\omega_{1}=0\})=0$. 
In particular, we arrive at $|D^{2}\widetilde{F}(z)|\leq c(d,\Lambda,\mu,L)(1+|z|^{2})^{-\frac{1}{2}}$, and so the upper bound asserted by \eqref{eq:muellipticitymain} follows. At this stage, we have established that $\mu$-ellipticity is preserved by passing to $\widetilde{F}$. Summarizing, we have thus shown  that $\widetilde{F}$ is $\min\{2,\mu\}$-elliptic and of linear growth. It thus remains to prove the sharpness assertions from \ref{item:optimal1} and \ref{item:optimal2}. 

\medskip

\emph{Step 4. Assertions \ref{item:optimal1} and \ref{item:optimal2}.} Let $\mu\neq 2$. We define a $\mu$-elliptic integrand $\varphi_{\mu}$ with linear growth by 
\begin{align}
\varphi_{\mu}(t)\coloneqq \int_{0}^{t}\int_{0}^{s}\frac{\dif\theta\,\dif s}{(1+\theta^{2})^{\frac{\mu}{2}}},\qquad t\geq 0. 
\end{align}
This is indeed the standard example of such integrands, see \cite[Example 3.9]{Bildhauer2003} or \cite[Section 3]{Gmeineder2020}. Recalling \eqref{eq:derivcompute}, we then compute for $z\in\R^{d}\setminus\{0\}$ 
\begin{align}\label{eq:kahn}
\left\langle D^{2}\widetilde{F}(z)\frac{z}{|z|},\frac{z}{|z|}\right\rangle & = \int_{\mathbb{S}^{d-1}\cap\{\omega_{1}\neq 0\}}\mathrm{I}(z,\omega_{1})\,\dif\mathscr{H}^{d-1}(\omega), 
\end{align}
where $\mathrm{I}(z,\omega_{1})$ is as in \eqref{eq:secondo}. Now, the change of variables $s=1+|z|^{2}|\omega_{1}|^{2}t^{2}$ gives us 
\begin{align}\label{eq:redbull}
\mathrm{I}(z,\omega_{1}) & = \frac{1}{2|z|^{2}}\int_{1}^{1+|z|^{2}|\omega_{1}|^{2}}s^{-\frac{\mu}{2}}\,\dif s = \frac{1}{(2-\mu)|z|^{2}}\Big((1+|z|^{2}|\omega_{1}|^{2})^{1-\frac{\mu}{2}}-1 \Big). 
\end{align}
If $1<\mu<2$, then $t\mapsto t^{1-\frac{\mu}{2}}$ is increasing and $(a+b)^{1-\frac{\mu}{2}}\leq a^{1-\frac{\mu}{2}}+b^{1-\frac{\mu}{2}}$ for $a,b\geq 0$. Therefore, in this case,
\begin{align*}
\mathrm{I}(z,\omega_{1}) \leq \frac{1}{(2-\mu)|z|^{2}}(|z|^{2}|\omega_{1}|^{2})^{1-\frac{\mu}{2}} \leq \frac{|\omega_{1}|^{2-\mu}}{(2-\mu)|z|^{\mu}}.
\end{align*}
The preceding inequality, \eqref{eq:kahn} and \eqref{eq:redbull} then establish that $\widetilde{F}$ is $\mu$-elliptic, but not $\widetilde{\mu}$-elliptic with any $1<\widetilde{\mu}<\mu$. This is \ref{item:optimal1}. 

Now, if $\mu>2$, then $t\mapsto t^{1-\frac{\mu}{2}}$ is decreasing and so, in particular, $(2-\mu)^{-1}((1+|z|^{2}|\omega_{1}|^{2})^{1-\frac{\mu}{2}}-1)\leq c$ for some constant $c=c(\mu)>0$ and so $\mathrm{I}(z,\omega_{1})\leq c|z|^{-2}$. In this case, \eqref{eq:kahn} and \eqref{eq:redbull} establish that $\widetilde{F}$ is $2$-elliptic, but not $\widetilde{\mu}$-elliptic with any $\widetilde{\mu}<2$. The proof is complete. 
\end{proof}
\begin{rem}\label{rem:master}
We note that the key point in the previous proof is displayed in \eqref{eq:lieutenantcolumbo}. More precisely, even if $\varphi^{\prime\prime}$ is very degenerate (i.e., $\mu>2$), the corresponding integral in \eqref{eq:laguerta} has an averaging effect that restores ellipticity. For instance, if $\varphi(t)=\sqrt{1+t^{2}}-1$ is the $\mu=3$-elliptic \emph{reduced area integrand}, then the BBM limit \eqref{eq:laguerta} is $2$-elliptic. In conclusion, even if our estimates were uniform in $s<1$, the BBM limiting procedure does not allow us to recover integrands that fail to be $2$-elliptic. 

Moreover, Proposition \ref{prop:BBMmuelliptic} is formulated for the classical $\mu$-ellipticity \eqref{eq:muellipticitymain}, but an analogous argument also applies to the slightly more general condition from \ref{ass:muellipticity}. In this situation, an inspection of the above argument yields that the linear growth of $\varphi$ and \ref{ass:muellipticity} even combine to yield the upper growth bound, where we assume \eqref{eq:LambdissimoChoose} without loss of generality:
\begin{align*}
\langle D^{2}\widetilde{F}(z)v,v\rangle \leq {c(d,\Lambda,\mu,L)}\frac{|v|^{2}}{(1+|z|^{2})^{\frac{1}{2}}}\qquad\text{for all}\;z,v\in\R^{d}. 
\end{align*}
\end{rem}
To proceed, we explicitly note that the improvement of ellipticity is special to the linear growth case. As established in Example \ref{ex:compapgrowth} below for standard $p$-growth integrands, an analogous improvement cannot be expected in the superlinear growth regime, that is, \eqref{eq:pgrowth} with $1<p<\infty$. For this, it is convenient to single out the following auxiliary result:
\begin{lemma}\label{lem:pgrowthlemma}
Let $1<p<\infty$. Then there exists a constant $c=c(p)\geq 1$ such that 
\begin{align}\label{eq:pboundend}
\frac{1}{c} s(1+s^{2})^{\frac{p-2}{2}}\leq \int_{0}^{s}(1+t^{2})^{\frac{p-2}{2}}\,\dif t \leq c s(1+s^{2})^{\frac{p-2}{2}}\qquad\text{for all}\;s\geq 0. 
\end{align}
\end{lemma}
\begin{proof}
The result is certainly clear to the experts, and we give the proof for the reader's convenience. We have for all $t\geq 0$ 
\begin{align}\label{eq:augsburg}
\frac{\dif}{\dif t}\Big(t(1+t^{2})^{\frac{p-2}{2}}\Big)=(1+t^{2})^{\frac{p-2}{2}}+(p-2)t^{2}(1+t^{2})^{\frac{p-4}{2}}=(1+t^{2})^{\frac{p-2}{2}}\Big(1+(p-2)\frac{t^{2}}{1+t^{2}}\Big).
\end{align}
Next, an elementary case distinction yields 
\begin{align}\label{eq:darmstadt}
\min\{1,p-1\} \leq 1+(p-2)\frac{t^{2}}{1+t^{2}}\leq \max\{1,p-1\}.
\end{align}
Integrating \eqref{eq:augsburg} from $t=0$ to $t=s$ then yields \eqref{eq:pboundend} in view of \eqref{eq:darmstadt}. The proof is complete. 
\end{proof}
\begin{ex}[Comparison with $p$-growth, $p>1$]\label{ex:compapgrowth} Let $1<p<\infty$ and suppose that the integrand $\varphi\in\hold^{2}([0,\infty))$ satisfies $\varphi(0)=\varphi^\prime(0)=0$ together with 
\begin{align}\label{eq:langschleefer}
\varphi^{\prime\prime}(t)=(1+t^{2})^{\frac{p-2}{2}},\qquad t\geq 0. 
\end{align}
Based on \eqref{eq:derivcompute} and Lemma \ref{lem:pgrowthlemma}, there exists $c=c(p,d)\geq 1$ such that 
\begin{align}\label{eq:kasso}
\frac{1}{c}\langle D^{2}\widetilde{F}(z)v,v\rangle \leq \int_{\mathbb{S}^{d-1}}\int_{0}^{1}t|\omega_{1}|^{2}(1+t^{2}|z|^{2}|\omega_{1}|^{2})^{\frac{p-2}{2}}\,\dif t\,\dif\mathscr{H}^{d-1}(\omega) |v|^{2}\leq c\,\langle D^{2}\widetilde{F}(z)v,v\rangle
\end{align}
for all $z,v\in\R^{d}$. For $0<a\leq 1$, we then have $a^{2}(1+|z|^{2})\leq 1+a^{2}|z|^{2}\leq 1+|z|^{2}$ and so 
\begin{align*}
a^{\max\{p-2,0\}}(1+|z|^{2})^{\frac{p-2}{2}}\leq (1+a^{2}|z|^{2})^{\frac{p-2}{2}} \leq a^{\min\{p-2,0\}}(1+|z|^{2})^{\frac{p-2}{2}}. 
\end{align*}
Inserting $a=|\omega_{1}|t$ into the preceding inequality then gives us 
\begin{align*}
t^{\max\{p,2\}-1}|\omega_{1}|^{\max\{p,2\}}(1+|z|^{2})^{\frac{p-2}{2}} & \leq t|\omega_{1}|^{2}(1+|\omega_{1}|^{2}|z|^{2}t^{2})^{\frac{p-2}{2}} \\ & \leq t^{\min\{p,2\}-1}|\omega_{1}|^{\min\{p,2\}}(1+|z|^{2})^{\frac{p-2}{2}}. 
\end{align*}
We then note that both prefactors $t^{\max\{p,2\}-1}|\omega_{1}|^{\max\{p,2\}}$ and $t^{\min\{p,2\}-1}|\omega_{1}|^{\min\{p,2\}}$ have a finite and strictly positive integral over $\mathbb{S}^{d-1}\times (0,1)$. Hence, $\langle D^{2}\widetilde{F}(z)v,v\rangle$ is uniformly comparable to $(1+|z|^{2})^{\frac{p-2}{2}}|v|^{2}$ by \eqref{eq:kasso}, with underlying constants only depending on $d$ and $p$. 

This equally establishes that the passage to $\widetilde{F}$ does not improve ellipticity in the presence of \eqref{eq:langschleefer} with $1<p<\infty$. In comparison with the linear growth case, this is due to the fact that the latter typically comes with different bounds in radial and tangential directions (as is the case, e.g., for the reduced area integrand), while integrands obeying \eqref{eq:langschleefer} with $1<p<\infty$ enjoy uniform second order bounds in  \emph{all} directions.
\end{ex}

\subsection*{Acknowledgments}
This project originated in summer 2025 as part of the last author's PhD dissertation. The authors gratefully acknowledge Bielefeld University and TU Darmstadt for their hospitality and financial support during the second author's research visit to Bielefeld and the last author's visit to Darmstadt. They also thank Simon Nowak for helpful discussions on critical regularity issues in nonlocal variational problems.

\subsection*{Use of generative AI}
The mathematical content of this paper is due to the authors, with the following two exceptions:
\begin{itemize}
  \item \emph{Proposition \ref{propHigherHoelder:DiffCaccioppoli}.} The authors proved the case $p=1$. ChatGPT-5.6 Sol was used to extend the proof to $p>1$; the additional ingredients are Lemma \ref{lemHigherHoelder:ElementaryInequality} and Equality \eqref{eqHigherHoelder:FTC}, both of which are well known.
  \item \emph{Examples \ref{exHigherHoelder:FailureThetaOne} and \ref{exHigherHoelder:FailureAdditiveOne}.} ChatGPT-6 Astra was used to construct local analogues of these examples, which the authors then adapted to the nonlocal setting. The authors are not aware of a reference for these local analogues.
\end{itemize}
In addition, ChatGPT-6.2 Sol and Claude Opus 5.5 were used for proofreading. No other use of generative AI was made, and the authors take full responsibility for the content of the paper.

\renewcommand*{\bibfont}{\fontsize{8}{9.5}\selectfont}
\printbibliography

\end{document}